\documentclass[11pt,leqno]{article}
\usepackage{bbm}
\usepackage{mathrsfs}
\usepackage{amsfonts}
\usepackage{amssymb}
\usepackage{amsmath}
\usepackage{amsthm}
\usepackage{amstext}
\usepackage{amsopn}
\usepackage{texdraw}
\usepackage{graphicx}
\usepackage{yhmath}
\usepackage{indentfirst}
\usepackage{mathtools}
\usepackage{enumitem}
\usepackage{pgfplots}
\usepackage{chngpage}
\usepackage{tikz}
\usepackage{epsfig}
\usepackage{verbatim}
\usepackage{subfig}
\usepackage{cases}
\usepackage{graphicx}
\usepackage{booktabs}
\usepackage{tabularx}
\usepackage{xcolor}
\usepackage{amsfonts,amsmath,amssymb,exscale}
\usepackage{amsmath,amssymb,xltabular}
\usepackage{epsf, epsfig}
\usepackage{tikz}

\usepackage{enumitem}

\newcommand{\R}{{\mathbf R}}
\newcommand{\Om}{\Omega}

\newcommand{\la}{\lambda}
\newcommand{\ep}{\epsilon}

\usetikzlibrary{arrows}
\newtheorem{theorem}{Theorem}[section]
\newtheorem{lemma}[theorem]{Lemma}

\newtheorem{proposition}[theorem]{Proposition}
\newtheorem{corollary}[theorem]{Corollary}

\theoremstyle{definition}
\newtheorem{definition}[theorem]{Definition}
\newtheorem{example}[theorem]{Example}

\theoremstyle{remark}
\newtheorem{remark}[theorem]{Remark}

\numberwithin{equation}{section}

\begin{document}

\title{\text\bf Global bifurcation of periodic solutions and propagation dynamics in a time-periodic reaction–diffusion population–toxicant system}
	\author{Xiaotong Wu, Fengqi Yi\footnote{Corresponding Author (F. Yi). Email: yi@dlut.edu.cn}\footnote{X. Wu and F. Yi were partially supported by National Key R\;$\&$\;D Program of China (2023YFA1009200), the National Natural Science Foundation of China (12371160, 11971088, 12271144) and the Fundamental Research Funds for the Central Universities (DUT25LAB303, DUT23LAB304). } \\
		\\
		{\small School of Mathematical Sciences, Dalian University of Technology, Dalian,\hfill{\ }}\\
		{\small Liaoning Province, 116024, China.\hfill{\ }}
		\\
	}
	
	\date{}
	\maketitle
	
	
	\newcommand{\cOm}{\overline{\Omega}}
	\newcommand{\ola}{\overline{\la}}
	\newcommand{\ula}{\underline{\la}}
	\newcommand{\lam}{\lambda^M}
	\newcommand{\omu}{\overline{\mu}}
	\newcommand{\umu}{\underline{\mu}}
	\newcommand{\mum}{\mu^M}
	\newcommand{\C}{{\mathbf C}}
	\newcommand{\Rp}{{\mathbf R}^+}
	\newcommand{\rn}{{\mathbf R}^n}
	\newcommand{\po}{\partial \Omega}
	\newcommand{\pa}{\partial}
	\newcommand{\io}{\int_{\Om}}
	\newcommand{\rnp}{{\bf R}$^n_+$}
	\newcommand{\mb}{\mbox}
	\newcommand{\lbl}{\label}
	\newcommand{\ulb}{\overline{u}_{\la}}
	\newcommand{\uld}{\overline{u}_{\la_d}}
	\newcommand{\noi}{\noindent}
	\newcommand\bu{{\mathbf u}}
	\newcommand\bL{{\mathbf L}}
	\newcommand\bB{{\mathbf B}}
	\newcommand\bc{{\mathbf c}}
	\newcommand\bA{{\mathbf A}}
	\newcommand\bH{{\mathbf H}}
	\newcommand\bI{{\mathbf I}}
	\newcommand\bQ{{\mathbf Q}}
	\newcommand\bG{{\mathbf G}}
	\newcommand\bX{{\mathbf X}}
	\newcommand\bR{{\mathbb{R}}}
	\newcommand\bU{{\mathbf U}}
	\newcommand\bF{{\mathbf F}}
	\newcommand\bV{{\mathbf V}}
	\newcommand\bv{{\mathbf v}}
	\newcommand\bY{{\mathbf Y}}
	\newcommand\bZ{{\mathbf Z}}
	\newcommand\bC{{\mathbf C}}
	\newcommand\bP{{\mathbf P}}

	\begin{abstract}
We study monostable and bistable dynamics and time-periodic traveling waves in a reaction–diffusion population–toxicant system with periodic coefficients. For the associated spatially homogeneous ODE system, under a structural condition relating toxicant uptake to density-dependent regulation, we establish a sharp upper bound of two positive periodic solutions and determine their ordering and stability. Global bifurcation
analysis in the averaged toxicant mortality separates the dynamics into
monostable and bistable regimes. In the monostable regime, the unique positive periodic solution attracts all nonnegative solutions with positive initial population, while the toxicant-only periodic state is unstable. In the bistable regime, a stable positive periodic solution coexists with the stable toxicant-only periodic state and an intermediate unstable positive periodic solution. The two positive branches meet at a nondegenerate saddle-node threshold beyond the linear invasion threshold. Building on this classification, we establish monotone time-periodic traveling waves connecting the toxicant-only state to the stable positive periodic state in both regimes. Under additional coefficient restrictions and ordered constant diffusivities, monostable waves exist at and above a linearly determined minimal speed magnitude, and, within the invariant order interval, the profile at each
admissible speed is unique up to spatial translation. Waves with strictly larger speed magnitudes attract solutions satisfying prescribed spatial tail conditions. In the bistable regime, we allow positive time-periodic diffusivities
and prove the existence of a front connecting the two stable periodic states.
Within the invariant order interval, fronts with these ordered end states
have a unique speed and a profile unique up to spatial translation.
Solutions with suitable front-like initial data converge uniformly
to a translate of this front.
    \\
		
	\end{abstract}

\section{Introduction}
The study of population and toxicant interactions in polluted ecosystems has drawn increasing attention in the past 40 years. It not only has important theoretical value, providing mathematical tools and conceptual frameworks for understanding pollution ecology mechanisms, but also has urgent practical significance, providing scientific support and decision-making basis for addressing the global water pollution crisis, protecting aquatic biodiversity, and maintaining ecosystem health. 
Differential equation models provide a framework for understanding population persistence, extinction, and spatial dynamics in polluted ecosystems \cite{Chu, DHW-1, LH, LW, XHN, ZH}. Deng, Huang and Wang \cite{DHW-1} introduced the following population--toxicant model with negative toxicant-taxis:
\begin{equation*}
\begin{cases}
\dfrac{\partial u}{\partial t}=d_1\Delta u+\chi\nabla\cdot(u\nabla w)+u(r-mw)-au^2,
&x\in\Omega,\ t>0,\\
\dfrac{\partial w}{\partial t}=d_2\Delta w+h(x)-gw-buw,
&x\in\Omega,\ t>0,\\
\partial_\nu u=\partial_\nu w=0,
&x\in\partial\Omega,\ t>0,
\end{cases}
\end{equation*}
with nonnegative initial data, where $\Omega\subset\R^2$ is a smooth bounded domain, and $u$ and $w$ denote the population density and toxicant concentration, respectively. The positive parameters $d_1,d_2$ are diffusion coefficients, while $\chi$ measures movement toward regions of lower toxicant concentration. The coefficients $r,a,m$ describe population growth, density-dependent regulation, and toxicant-induced mortality, respectively; $h(x),g,b$ describe toxicant input, natural decay, and population-mediated uptake. The Neumann conditions impose zero flux across the boundary. Under suitable conditions, Deng, Huang and Wang \cite{DHW-1} established global well-posedness and global stability results for the toxicant-only and positive steady states for constant toxicant input. Chu \cite{Chu} established existence and nonexistence results for positive nonconstant steady states. Deng, Huang and Wang \cite{DHW-2} further studied a model involving two competing populations and one toxicant. For river environments, Zhou and Huang \cite{ZH} incorporated advection and Danckwerts boundary conditions and derived sufficient conditions for population persistence and extinction through eigenvalue analysis. Xing, Huang and Nie \cite{XHN} investigated a related model combining these boundary conditions with toxicant taxis. Related models without taxis and without advection have been studied from several perspectives. Liu and Huang \cite{LH} introduced delayed density-dependent regulation and obtained periodic solutions through Hopf bifurcation. Li and Wang \cite{LW} studied a bounded-domain model with spatially heterogeneous, time-periodic toxicant input. For the associated spatially homogeneous system, they identified an explicit parameter interval in which at least two positive periodic solutions coexist. This raises two questions for the homogeneous dynamics. Can further positive periodic states occur, and how do the coexisting branches terminate as toxicity increases? These questions also matter for spatial propagation, since a bistable front construction requires information about the periodic states lying between its two stable end states. 

To study how seasonal variation affects population persistence and spatial spread, we consider a spatially homogeneous environment with $T$-periodic coefficients. We retain population-mediated toxicant uptake, omit directed movement, and pose the diffusion system on the real line so that fronts can connect distinct periodic states at spatial infinity.
This leads to considering the following temporally periodic reaction–diffusion population-toxicant system
	 \begin{equation}\label{RD-0}
		\begin{cases}
			\dfrac{\partial u}{\partial t}=d_1(t)\Delta u+u(r(t)-m(t)w)-a(t)u^2, &x\in\R, t>0,\\
			\dfrac{\partial w}{\partial t}=d_2(t)\Delta w+h(t)-g(t)w-b(t)uw, &x\in\R, t>0,\\
            u(x,0)=u_\mathrm{in}(x)\geq(\not\equiv)0, w(x,0)=w_{\mathrm{in}}(x)\geq0,&x\in\R,
		\end{cases}
	\end{equation}
where all the coefficients $d_{1}(t)$, $d_{2}(t)$, $r(t), m(t), a(t), h(t), g(t)$ and $b(t)$ are positive, continuous and $T$-periodic functions carrying the same ecological meanings as their constant counterparts, where $T>0$. For a $T$-periodic function $f$, write
$f_{\mathrm{avg}}=T^{-1}\int_0^T f(t)\,dt$.
Setting $\lambda=m_{\mathrm{avg}}$, $\mu=a_{\mathrm{avg}}$,
$m_0=m/\lambda$, and $a_0=a/\mu$ transforms \eqref{RD-0} into
 \begin{equation}\label{1-1}
		\begin{cases}
			\dfrac{\partial u}{\partial t}=d_1(t)\Delta u+u(r(t)-\la m_0(t)w)-\mu a_0(t)u^2, &x\in\R, t>0,\\
			\dfrac{\partial w}{\partial t}=d_2(t)\Delta w+h(t)-g(t)w-b(t)uw, &x\in\R, t>0,\\
            u(x,0)=u_\mathrm{in}(x)\geq(\not\equiv)0, w(x,0)=w_\mathrm{in}(x)\geq0,&x\in\R,
		\end{cases}
	\end{equation}
where $(m_0)_{\mathrm{avg}}=(a_0)_{\mathrm{avg}}=1$.
We fix the coefficient profiles and regard $\lambda,\mu>0$ as two main bifurcation parameters. For the PDE results in the forthcoming Sections~2 and~4, we additionally assume that
$d_1,d_2,r,m_0,a_0,h,g,b$ are H\"older continuous in $t$ with
exponent $\alpha/2$ for some $\alpha\in(0,1)$.

A distinctive feature of system \eqref{1-1} is the positive feedback generated by the interaction between the population and the toxicant. An increase in population density enhances toxicant uptake, which in turn reduces toxicant-induced mortality and favors population growth. This positive feedback competes with density-dependent population regulation and may give rise to multiple positive periodic states. Consequently, the long-term population dynamics cannot, in general, be fully characterized by the linear stability of the toxicant-only periodic state.

To understand this mechanism, we first investigate the spatially homogeneous dynamics of system (1.2), governed by the following time-periodic ODE system
\begin{equation}\label{2.1}
		\begin{cases}
			\dfrac{du}{dt}=u(r(t)-\lambda m_0(t)w)-\mu a_0(t)u^2,&\\
			\dfrac{dw}{dt}=h(t)-g(t)w-b(t)uw.&
		\end{cases}
	\end{equation}

    As we will see later in Section 3, system \eqref{2.1} always admits a toxicant-only periodic state $(0,\theta_{[h,g]}(t))$, whose linear stability changes at a critical value $\lambda_0$ of the averaged toxicant-induced mortality parameter. However, the loss of linear invasibility\footnote{Loss of linear invasibility
means that a population introduced at an arbitrarily low density no
longer has a positive long-term growth rate near the population-free
periodic state. Here, ``linear'' indicates that this growth rate is
determined by the linearized equation.} does not necessarily imply the disappearance of positive periodic states. It is therefore essential to determine not only whether positive periodic solutions exist, but also how many such solutions can coexist, how they are organized along global bifurcation branches, and what their stability properties are. A complete understanding of these questions provides a precise characterization of the monostable and bistable regimes of the spatially homogeneous system. 

The classification of spatially homogeneous periodic states naturally leads to the question of spatial propagation. When diffusion is taken into account, these periodic states provide potential end states for time-periodic traveling waves, while their ordering and stability determine the underlying propagation mechanism. In a monostable regime, a traveling wave may describe the invasion of a population into an environment in which the toxicant-only periodic state is unstable. In a bistable regime, spatial propagation is instead governed by the interaction between two stable periodic states separated by an unstable positive periodic state. The two regimes differ fundamentally in their mechanisms of propagation and wave-speed selection. This motivates a systematic investigation of time-periodic traveling waves connecting the toxicant-only periodic state to a stable positive periodic state.

    In light of the above considerations, this paper addresses two intrinsically related problems. 
    \begin{enumerate}
    
    \item {\bf Periodic solutions and their global dynamics}. Under what conditions do positive $T$-periodic solutions exist, and what is their exact number? How do their global bifurcation structure, ordering, and stability depend on the averaged toxicant-induced mortality and density-dependent regulation? In particular, how do monostable and bistable regimes arise from the underlying population–toxicant interactions?
    
\item {\bf Spatial propagation and periodic traveling waves}. How does the configuration of spatially homogeneous periodic states govern spatial propagation? In the monostable and bistable regimes identified above, can one establish the existence of time-periodic traveling waves connecting the toxicant-only periodic state to a stable positive periodic state, and characterize their propagation speeds, uniqueness, and stability?
\end{enumerate}

With regard to the second problem, time-periodic traveling waves have been extensively investigated in both concrete reaction–diffusion models and abstract monotone evolution systems. 
For time-periodic Lotka--Volterra competition--diffusion systems,
Zhao and Ruan~\cite{ZR} established the existence of monostable
periodic traveling fronts and proved that the front profile is unique up to translation at each admissible speed. They also proved the asymptotic stability of noncritical fronts under suitable conditions on the initial data. In the bistable case, Bao and Wang~\cite{BW} established the existence of a periodic front connecting the two stable semitrivial periodic states and proved its uniqueness up to translation and its asymptotic stability for front-like initial data.
Zhao and Ruan~\cite{ZR2} subsequently obtained related results
for a class of time-periodic advection--reaction--diffusion systems. In the monostable setting, general theories of propagation for monotone semiflows identify conditions under which the asymptotic spreading speed coincides with the minimal speed of monotone traveling waves. Liang and Zhao \cite{LZ} established this relation for a class of monotone semiflows, and Liang, Yi and Zhao \cite{LYZ} treated time-periodic evolution systems. Fang, Yu and Zhao \cite{FYZ} developed the corresponding theory for systems periodic in both time and space.  In the general bistable setting, Fang and Zhao \cite{FZ} proved the existence of traveling waves under hypotheses that include a counter-propagation condition at each intermediate equilibrium. Zhang and Zhao \cite{ZZ} gave sufficient conditions for the wave profile to be unique up to translation and asymptotically stable. 

Although these works provide important theoretical foundations for the study of periodic traveling waves, system \eqref{1-1} exhibits a different configuration of periodic states from that arising in classical Lotka–Volterra competition systems. In particular, the toxicant equation contains an input–decay term rather than a logistic growth term, so that the axis $w=0$ is not invariant. As a result, the relevant monostable and bistable configurations involve a toxicant-only periodic state and one or two positive periodic states. The existence, exact multiplicity, ordering, and stability of these periodic states must first be established through a separate nonlinear analysis. Moreover, the application of abstract propagation theories (\cite{BW, FZ, ZR}) requires model-specific verification, particularly in connection with linear determinacy in the monostable regime and the counter-propagation condition in the bistable regime.

We now summarize our main results. We first trace the global branches of positive periodic states of \eqref{2.1} as the mortality parameter $\lambda$ varies and determine how the number and stability of these states distinguish the monostable and bistable regimes. This classification identifies the end states to be connected in each regime. We then establish the existence of time-periodic fronts for (1.2) and describe their speeds, uniqueness, and stability under the corresponding hypotheses.
\begin{enumerate}
\item {\bf Periodic solutions and global bifurcation}. Let $E_0(t)=(0,\theta_{[h,g]}(t))$ denote the toxicant-only periodic state, and let $\lambda_0$ be the value of $\lambda$ at which the population invasion exponent $\kappa(\lambda)=\bigl(r-\lambda m_0\theta_{[h,g]}\bigr)_{\mathrm{avg}}$
vanishes. Under the structural condition $b(t)\geq\mu a_0(t)$, the spatially homogeneous system admits at most two positive $T$-periodic solutions for each $\lambda>0$, and this bound is sharp. For $0<\lambda<\lambda_0$, there is exactly one positive periodic solution. It attracts every solution of the homogeneous system with $u(0)>0$ and $w(0)\geq0$, while $E_0$ is unstable. The direction in which the positive branch leaves $E_0$ determines whether a stable positive state can persist beyond the invasion threshold. If $\mu>\mu_0$, the branch bifurcates toward smaller values of $\lambda$, and \(E_0\) attracts every nonnegative solution for $\lambda\geq\lambda_0$. If $0<\mu<\mu_0$, the branch bifurcates toward larger values of $\lambda$. At $\lambda=\lambda_0$, there is still a unique positive periodic solution attracting all solutions with positive initial population. For $\lambda_0<\lambda<\lambda_*$, exactly two positive periodic solutions coexist with the locally exponentially stable state $E_0$. The solution with the smaller population component is a hyperbolic saddle, whereas the one with the larger population component is locally exponentially stable. The two positive branches meet in a nondegenerate saddle-node at $\lambda=\lambda_*$, leaving a single positive periodic solution there. For $\lambda>\lambda_*$, $E_0$ attracts every nonnegative solution. Thus, in the bistable case, the interval $(\lambda_0,\lambda_*)$ measures the range of toxicant-induced mortality over which an established population can persist even though a population introduced at low density declines (Theorem \ref{thmUni}–\ref{th3.13} and Corollary \ref{cor:lambda0-dynamics}).

\item {\bf Time-periodic traveling fronts}. In both regimes, we seek a front with $E_0$ at $z=-\infty$ and the stable positive periodic state at $z=+\infty$, where $z=x-ct$. In the monostable case, assume the coefficient restriction \eqref{xbjcanshu}, take $d_1$ constant, and allow $d_2(t)$ to be $T$-periodic with $0<d_2(t)\leq d_1$. Within the invariant order interval between the two end states, a front exists precisely for $c\leq c^*=-2\sqrt{d_1\kappa(\lambda)}$.
Its population component increases and its toxicant component decreases along the profile. If $d_2$ is also constant, the profile at each admissible speed is unique up to spatial translation. For $c<c^*$, solutions with initial data satisfying the tail conditions of Theorem \ref{thm:monostable-stability}  converge uniformly to the translate selected by their leading behavior at $z=-\infty$ (Theorems \ref{thm:monostable-front-existence}, \ref{cor:uni-model} and \ref{thm:monostable-stability}). In the bistable interval $\lambda_0<\lambda<\lambda_*$, assume $0<\mu<\mu_0$ and $b(t)>\mu a_0(t)$. Both diffusivities may now be positive $T$-periodic functions. There is a monotone periodic front connecting $E_0$ to the positive periodic state with the larger population component. Among fronts in the invariant order interval with these ordered end states, the speed is unique and the profile is unique up to translation. The front is Lyapunov stable in its moving frame, and solutions with suitable front-like initial data converge uniformly to a translate (Theorems \ref{thm:bistable-existence} and \ref{thm:bistable-stability}).
\end{enumerate}

To see how the two sets of results are connected, consider the role of the multiplicity bound in the construction of the fronts. In the monostable regime, uniqueness identifies the positive periodic state approached by the front, while a separate estimate is needed to show that its critical speed is determined by the linearization at \(E_0\). In the bistable regime, the exact count leaves a single intermediate positive periodic state, whose instability is used to verify the counter-propagation condition.
\begin{itemize}
    \item {\bf Main difficulties and proof strategy}. To continue the local branch from $\lambda_0$, we extend $\lambda$ to the real line and apply unilateral global bifurcation theory \cite{Lop}. A priori bounds give compactness on bounded parameter intervals. Together with an upper bound on the parameter projection of the continuum, this shows that the branch reaches every $0<\lambda<\lambda_0$. The exact count rests on a comparison of Floquet exponents. Any two distinct positive periodic states are strictly ordered in the competitive order. For each such pair, the principal Floquet exponent is positive at the state with the smaller population component and negative at the other. If three positive states existed, comparison with its two neighbors would give opposite signs for the exponent of the middle state.
This classification enters the two front constructions in different ways. In the monostable case, uniqueness of the positive periodic state identifies the far-field limit of the constructed profile. To determine the speed, we use distinct periodic weights for the population and the toxicant deficit $\theta_{[h,g]}-w$. A rescaled ratio of these weights satisfies a scalar equation independent of the unknown positive state. This gives the comparison estimate needed to attain the speed predicted by linearization at $E_0$. In the bistable case, the multiplicity bound leaves exactly one intermediate spatially homogeneous fixed point of the period map. Its unstable Floquet mode yields a moving subsolution on each side of that state, verifying the counter-propagation condition of Fang and Zhao \cite{FZ}. For stability, we construct positive periodic comparison functions by solving forced linear systems at the two stable end states. This construction also applies at $E_0$, where the linearization is triangular, and provides the upper and lower solutions used to control spatial shifts of the front.
\end{itemize}

Finally, we ought to remark that our analysis is really based on the local and global bifurcation theory \cite{CR1, Shi, Lop}, the wave frameworks for monostable regime (\cite{ZR}) and bistable regime (\cite{BW, FZ}).

Section 2 establishes global existence and boundedness for the Cauchy problem. Section 3 develops the bifurcation and stability theory for spatially homogeneous periodic solutions. Section 4 uses this classification to construct the monostable and bistable periodic fronts and to prove their uniqueness and stability properties. Sections 5 includes some concluding remarks.

\newpage
\paragraph{Notations.}
All function spaces are real unless otherwise stated.
Inequalities in $\R^2$ are understood componentwise,
and inequalities between functions are understood pointwise.

\begingroup
\setlength{\LTleft}{3em}
\setlength{\LTright}{0pt}
\setlength{\LTpre}{0.3\baselineskip}
\setlength{\LTpost}{0.3\baselineskip}
\renewcommand{\LTcaptype}{}

\begin{xltabular}{\dimexpr\linewidth-3em\relax}
                 {@{}lX@{}}

$C_T^k(\R)$ &
For $k=0,1$, the space of $T$-periodic functions
$v\in C^k(\R;\R)$ with norm
$\lVert v\rVert_{C_T^k}:=
 \sum_{j=0}^k\max_{t\in[0,T]}|v^{(j)}(t)|$. \\[1mm]

$X,\ Y$ &
$X:=C_T^1(\R)$ and
$Y:=C_T^0(\R)=C_T(\R)$. \\[1mm]

$C_b(\R^N)$ &
The space of bounded continuous functions $v:\R^N\to\R$
with norm $\lVert v\rVert_\infty:=\sup_{x\in\R^N}|v(x)|$.
\\[1mm]

$C_b^{k,p}(\R^2;\R^2)$ &
For integers $k,p\ge0$, bounded continuous maps $\mathbf V(t,z)$
with bounded continuous derivatives $\partial_t^i\mathbf V$
$(1\le i\le k)$ and $\partial_z^j\mathbf V$ $(1\le j\le p)$.
Only these pure derivatives are required. The norm is
$\lVert\mathbf V\rVert_{C_b^{k,p}}:=
 \lVert\mathbf V\rVert_\infty
 +\sum_{i=1}^k\lVert\partial_t^i\mathbf V\rVert_\infty
 +\sum_{j=1}^p\lVert\partial_z^j\mathbf V\rVert_\infty$,
where $\lVert\cdot\rVert_\infty$ is the supremum of the Euclidean
norm over $(t,z)\in\R^2$. \\[1mm]

$C_{\mathrm{loc}}^{k+\alpha,\,(k+\alpha)/2}(Q)$ &
The local parabolic H\"older space on an open cylinder
$Q\subset\R_x^N\times\R_t$.
Its elements satisfy
$v|_{\overline{Q'}}\in C^{k+\alpha,\,(k+\alpha)/2}(\overline{Q'})$
for every subcylinder $Q'\Subset Q$. The exponents refer to space
and time, respectively, with $k=0,1,\ldots$ and $0<\alpha<1$.
\\[1mm]

$\mathbf 0,\ \mathbf 1$ &
$\mathbf 0:=\begin{pmatrix}0\\0\end{pmatrix}$ and
$\mathbf 1:=\begin{pmatrix}1\\1\end{pmatrix}$ in $\R^2$.
We also use these symbols for the corresponding constant functions.
\\[1mm]

$C$ &
For a Banach lattice $\mathcal X$, $C:=C_b(\R;\mathcal X)$
is the space of bounded continuous profiles. In the semiflow setting,
$C$ carries the compact-open topology (uniform convergence on compact
intervals). For the population--toxicant system, $\mathcal X=\R^2$.
\\[1mm]

$C_{[p,q]}$ &
For $p,q\in\mathcal X$ with $p\le q$,
$C_{[p,q]}:=\{\phi\in C:p\le\phi(x)\le q
 \text{ for all }x\in\R\}$.
We write $C_q:=C_{[0,q]}$ for $q\ge0$.
In particular, $C_{\mathbf 1}=C_{[\mathbf 0,\mathbf 1]}$.
\\[1mm]

$\lVert\cdot\rVert_C$ &
For $\phi=(\phi_1,\phi_2)^{\mathsf T}\in C_b(\R;\R^2)$,
the norm used for wave stability is
$\lVert\phi\rVert_C:=\lVert\phi_1\rVert_\infty+
                       \lVert\phi_2\rVert_\infty$. \\[1mm]

$f_{\mathrm{avg}}$ &
$f_{\mathrm{avg}}:=T^{-1}\int_0^T f(t)\,\mathrm dt$
whenever the integral exists. \\[1mm]

$f_{\mathrm{min}}$, $f_{\mathrm{max}}$ &
For $f\in C_T(\R)$, $f_{\mathrm{min}}:=\min_{t\in[0,T]}f(t)$ and
$f_{\mathrm{max}}:=\max_{t\in[0,T]}f(t)$. \\[1mm]

$P_E$ &
The nonnegative cone $P_E:=\{v\in E:v\ge0\}$ in a Banach space
$E$ of functions ordered pointwise. For $E=C_T^k(\R)$
or $E=C_b(\R^N)$, this cone is closed, convex, and pointed,
and its norm interior is
$\operatorname{Int}_E P_E=\{v\in E:\inf v>0\}$,
where the infimum is over the domain of $v$. \\[1mm]

$E^2,\ P_E^2$ &
$E^2:=E\times E$ with norm
$\lVert(u,w)^{\mathsf T}\rVert_{E^2}:=\lVert u\rVert_E+\lVert w\rVert_E$.
The product cone $P_E^2:=P_E\times P_E$ has interior
$\operatorname{Int}_{E^2}P_E^2=(\operatorname{Int}_E P_E)^2$.
\\[1mm]

$\theta_{[f,g]}$ &
For $f,g\in C_T(\R)$ with $g(t)>0$ for all $t$, the unique
$T$-periodic solution of $\theta'=f(t)-g(t)\theta$.
For $f\not\equiv0$, it is strictly positive if $f\ge0$ and strictly
negative if $f\le0$. Formula~\eqref{thetat} applies with $h$
replaced by $f$. \\[1mm]

$a_n\downarrow a,\ a_n\uparrow a$ &
Nonincreasing and nondecreasing convergence to $a$, respectively.
For a real parameter $s$, $s\downarrow a$ means $s\to a^+$ and
$s\uparrow a$ means $s\to a^-$. \\[1mm]

$[s]_+$ &
$[s]_+:=\max\{s,0\}$ for $s\in\R$. \\[1mm]

$[f]$ &
At an interface $z=s(t)$, whenever both one-sided limits exist,
$[f](t):=f(t,s(t)+)-f(t,s(t)-)$, where
$f(t,s(t)\pm):=\lim_{\varepsilon\downarrow0}
 f(t,s(t)\pm\varepsilon)$. \\

\end{xltabular}
\endgroup

\section{Global existence and boundedness of the solutions of the Cauchy problem}

\begin{theorem}[Global existence and boundedness in the whole space]
\label{lem:whole-space-boundedness}
Let $N\ge1$, $\lambda\ge0$, and $\mu>0$.
Assume that $d_1,d_2,r,m_0,a_0,h,g,b$ are positive, $T$-periodic,
and H\"older continuous in $t$ with exponent $\alpha/2$ for some
$\alpha\in(0,1)$.
For every pair of nonnegative initial functions
$(u_\mathrm{in},w_\mathrm{in})\in C_b(\R^N)^2$, the Cauchy problem
\begin{equation}\label{eq:whole-space-cauchy}
\begin{cases}
\dfrac{\partial u}{\partial t}=d_1(t)\Delta u
    +u\bigl(r(t)-\lambda m_0(t)w\bigr)-\mu a_0(t)u^2,
    &x\in\R^N,\ t>0,\\
\dfrac{\partial w}{\partial t}=d_2(t)\Delta w
    +h(t)-g(t)w-b(t)uw,
    &x\in\R^N,\ t>0,\\
u(x,0)=u_\mathrm{in}(x),\quad w(x,0)=w_\mathrm{in}(x),
    &x\in\R^N,
\end{cases}
\end{equation}
admits a unique global bounded classical solution satisfying
\begin{equation*}
(u,w)\in
\bigl[
C(\R^N\times[0,\infty))
\cap C^{2,1}(\R^N\times(0,\infty))
\bigr]^2.
\end{equation*}
Moreover,
\begin{equation}\label{eq:whole-space-bounds}
0\le u(t,x)\le M_u,\;
0\le w(t,x)\le M_w,
\; t\ge0,\;x\in\R^N,
\end{equation}
where
\begin{equation*}
M_u:=\max\left\{
\|u_\mathrm{in}\|_{L^\infty(\R^N)},
\frac{r_{\mathrm{max}}}{\mu(a_0)_{\mathrm{min}}}
\right\},\;
M_w:=\max\left\{
\|w_\mathrm{in}\|_{L^\infty(\R^N)},
\frac{h_{\mathrm{max}}}{g_{\mathrm{min}}}
\right\}.
\end{equation*}
For every $t>0$ and $x\in\R^N$, one has $w(t,x)>0$.
If $u_\mathrm{in}\not\equiv0$, then $u(t,x)>0$ for every every $t>0$ and $x\in\R^N$.
\end{theorem}

\begin{proof}
Let $S_i(t,s)$ be the Gaussian convolution operator with
diffusion time $\int_s^t d_i(\xi)\,d\xi$, and set $S_i(s,s)=I$.
These operators preserve positivity and constants, are
contractions in the supremum norm, and satisfy
\begin{equation}\label{eq:whole-space-evolution}
S_i(t,s)S_i(s,\sigma)=S_i(t,\sigma),
\; 0\le\sigma\le s\le t.
\end{equation}

For $f\in C_b(\R^N)$, the approximate-identity property gives
$S_i(t,0)f\to f$ locally uniformly as $t\downarrow0$.
This yields joint continuity at $t=0$; convergence in the
spatial supremum norm is not required.

Let $\Phi=(\Phi_1,\Phi_2)$ denote the reaction vector in
\eqref{eq:whole-space-cauchy}, and set
$\mathcal R=[0,M_u]\times[0,M_w]$.
By the definitions of $M_u$ and $M_w$,
\begin{equation*}
\begin{aligned}
\Phi_1(t,0,q)&=0,
&\Phi_1(t,M_u,q)&\le0
&& (0\le q\le M_w),\\
\Phi_2(t,p,0)&=h(t)>0,
&\Phi_2(t,p,M_w)&\le0
&& (0\le p\le M_u).
\end{aligned}
\end{equation*}

Choose $L>0$ sufficiently large that
$F_1(t,p,q):=\Phi_1(t,p,q)+Lp$ is nondecreasing in $p$
and $F_2(t,p,q):=\Phi_2(t,p,q)+Lq$ is nondecreasing in $q$
on $\mathcal R$, uniformly in $t$.
The preceding boundary inequalities then give
\begin{equation}\label{eq:whole-space-reaction-bounds}
0\le F_1(t,p,q)\le LM_u,\;
h(t)\le F_2(t,p,q)\le LM_w,
\; (p,q)\in\mathcal R.
\end{equation}

Write $S(t,s)=\operatorname{diag}(S_1(t,s),S_2(t,s))$,
$F=(F_1,F_2)^\mathsf{T}$, and $U_\mathrm{in}=(u_\mathrm{in},w_\mathrm{in})^\mathsf{T}$.
For $\tau>0$, consider the closed subset
\begin{equation*}
\mathcal K_\tau
:=\left\{
V\in C_b(\R^N\times[0,\tau];\R^2):
V(x,t)\in\mathcal R
\right\},
\end{equation*}
equipped with
$\|V\|_\tau=\sup_{x,\,0\le t\le\tau}|V(x,t)|_\infty$.
Here continuity is joint in $(x,t)$.
Define
\begin{equation}\label{eq:whole-space-fixed-point}
(\mathcal TV)(t)
=e^{-Lt}S(t,0)U_\mathrm{in}
+\int_0^t e^{-L(t-s)}S(t,s)F(s,V(s))\,ds,
\end{equation}
with the integral understood pointwise in $x$.
Gaussian-kernel continuity and boundedness show that the integral
term is jointly continuous and tends to zero uniformly as
$t\downarrow0$.
Together with the local uniform convergence of the initial term,
this ensures that $\mathcal TV$ attains the prescribed initial data.

By \eqref{eq:whole-space-reaction-bounds} and preservation of
constants, $\mathcal T$ maps $\mathcal K_\tau$ into itself.
Since $F$ has a uniform Lipschitz constant $K$ on $\mathcal R$, $\|\mathcal TV-\mathcal T\widetilde V\|_\tau
\le K\tau\|V-\widetilde V\|_\tau$.
Thus, for $K\tau<1$, the contraction mapping theorem gives
a unique integral solution in $\mathcal K_\tau$.
In particular, the rectangle $\mathcal R$ is preserved.

All constants are independent of the initial time.
Repeating this construction on successive intervals of length
$\tau$ therefore produces a global bounded integral solution
satisfying \eqref{eq:whole-space-bounds}.
The evolution property implies that
\eqref{eq:whole-space-fixed-point}, with $\mathcal TU=U$,
holds for every $t\ge0$.
For positive times, the Gaussian kernel estimates applied to the
integral equation with bounded source give
$U\in C_{\mathrm{loc}}^{\alpha,\alpha/2}$.
Since $\Phi$ is locally Lipschitz in the state variables and
$\alpha/2$-H\"older continuous in $t$ uniformly on $\mathcal R$,
the reaction term $\Phi(t,U)$ has the same local regularity.
Interior parabolic Schauder estimates applied to each component
then yield $U\in C_{\mathrm{loc}}^{2+\alpha,1+\alpha/2}$ on
$(0,\infty)\times\R^N$, including at the joining times.

Every bounded classical solution satisfies the same integral
identity. Indeed, the identity holds first with initial time
$\varepsilon>0$; boundedness and local uniform convergence to
the initial data justify passage to $\varepsilon\downarrow0$
by dominated convergence.
For two bounded classical solutions $U,\widetilde U$ with the
same initial data, the local Lipschitz property of $F$ and the
contraction property of $S(t,s)$ give, on every finite interval
$[0,R]$,
\begin{equation*}
E(t)\le C_R\int_0^t E(s)\,ds,\;
E(t):=\max\left\{
\|u(t)-\widetilde u(t)\|_\infty,\,
\|w(t)-\widetilde w(t)\|_\infty
\right\}.
\end{equation*}

Gronwall's inequality proves uniqueness. Finally, the global integral identity and
\eqref{eq:whole-space-reaction-bounds} imply
\begin{equation*}
\begin{aligned}
u(t,x)&\ge e^{-Lt}(S_1(t,0)u_\mathrm{in})(x),\\
w(t,x)&\ge\int_0^t e^{-L(t-s)}h(s)\,ds
       \ge\frac{h_{\mathrm{min}}}{L}(1-e^{-Lt})>0
       \qquad(t>0).
\end{aligned}
\end{equation*}

If $u_\mathrm{in}\not\equiv0$, its nonnegativity and continuity imply
positivity on a nonempty open ball. The strictly positive
Gaussian kernel then gives $u(t,x)>0$ for every $t>0$ and $x\in\R^N$.
\end{proof}

\section{The dynamics of the ODE system: global bifurcation structure}
	In this section, we are interested in studying the existence, exact multiplicity and stability of the non-negative spatially homogeneous $T$-periodic solutions of system \eqref{1-1}. This leads to considering the following ODE system:
	
	Since $h(t)>0,\;g(t)>0$, and they are all $T$-periodic,
    the following periodic single equation
\begin{equation}\label{Aux1}
		\dfrac{d\theta}{dt}=h(t)-g(t)\theta,
	\end{equation}
	always admits a unique positive $T$-periodic solution $\theta=\theta_{[h,g]}(t)$ which is precisely given by
	\begin{equation}\label{thetat}
\theta_{[h,g]}(t):=e^{-G(t)}\cdot\bigg(\int_0^t h(s)e^{G(s)}\,ds+
\dfrac{e^{-G(T)}}{1-e^{-G(T)}}\int_0^T h(s)e^{G(s)}\,ds\bigg),
\end{equation}
    where $G(t):=\int_0^tg(s)ds$. Then, $(0, \theta_{[h,g]}(t))$ is the unique semi-trivial non-negative $T$-periodic solution of system \eqref{2.1}.  
	
	First, we have the following results on stability of $(0, \theta_{[h,g]}(t))$ with respect to system \eqref{2.1}.
	\begin{theorem}[Stability of semitrivial periodic solution]\label{3.1a} Let $\theta_{[h,g]}(t)$ be defined in \eqref{thetat}. Then, $(0, \theta_{[h,g]}(t))$ is unstable with respect to system \eqref{2.1} if  $0<\lambda <\la_0$, while locally exponentially asymptotically stable if $\lambda >\la_0$, where
	\begin{equation}\label{la0}
		\la_0:=\dfrac{\int_0^T r(t)dt}{\int_0^Tm_0(t)\theta_{[h,g]}(t)dt}>0.
		\end{equation} 
	\end{theorem}
	\begin{proof}
		The linearized system of system \eqref{2.1} evaluated at $(0, \theta_{[h,g]}(t))$ is given by
		\begin{equation}\label{e1}
\dfrac{d}{dt}\begin{pmatrix}
				\phi\\
				\psi
			\end{pmatrix}=\begin{pmatrix}
				r(t)-\lambda m_0(t)\theta_{[h,g]}(t)&0\\
				-b(t)\theta_{[h,g]}(t)&-g(t)
			\end{pmatrix}\begin{pmatrix}
				\phi\\
				\psi
			\end{pmatrix}.
		\end{equation}
		
After direct calculations (by decoupling system \eqref{e1}), we can obtain the following fundamental solution matrix of \eqref{e1}:
\begin{equation*}
\Phi(t)=
\begin{pmatrix}
e^{A(t)} & 0 \\[4pt]
-\displaystyle e^{-G(t)}
\int_0^t b(s)\theta_{[h,g]}(s)e^{A(s)+G(s)}\,ds&\;\;e^{-G(t)}
\end{pmatrix},
\end{equation*}
where $A(t):=\int_0^t(r(s)-\la m_0(s)\theta_{[h,g]}(s))ds$. Clearly, $\Phi(0)=I$.
	
In particular, the eigenvalues (Floquet multipliers) of\/ $\Phi(T)$ are given by
\begin{equation}\label{LZX}
\begin{split}
\rho_{1}:=&e^{A(T)},\;\rho_{2}:=e^{-G(T)},
\end{split}
\end{equation}
where $\rho_2<1$ since $g(t)>0$. When $0<\la<\la_0$, we have $\rho_1>1$ so that $(0,\theta_{[h,g]}(t))$ is unstable, while when $\lambda>\lambda_0$, we have $\rho_1<1$ so that $(0,\theta_{[h,g]}(t))$ is locally exponentially asymptotically stable (See Theorem 8.2 of \cite{Si}). We thus complete the proof.
	\end{proof}
	
	Next, we shall study the existence and multiplicity of the positive $T$-periodic solutions of system \eqref{2.1}. To that end, we define $F:\R\times X^2 \to Y^2$ by
	\begin{equation}\label{F}
		F(\lambda, u, w):=
		\begin{pmatrix}
		\dfrac{du}{dt}-u(r(t)-\lambda m_0(t) w)+\mu a_0(t)u^2\\
		\dfrac{dw}{dt}- h(t)+g(t)w+b(t)uw
		\end{pmatrix}
	\end{equation}
	where $X$ and $Y$ are ordered by their cones of nonnegative functions $P_X$ and $P_Y$ respectively. Then, the $T$-periodic solutions of system \eqref{2.1} correspond precisely to the zeros of $F(\lambda, u, w)$.
	
	The following results capture the main features of local bifurcation from $(0, \theta_{[h,g]}(t))$.
	\begin{theorem}[Local bifurcation of positive periodic solution]\label{3.2a} Let $\theta_{[h,g]}(t)$, $\la_0$ and $F$ be defined in \eqref{thetat}, \eqref{la0} and \eqref{F} respectively. Define
		\begin{equation}\label{n1} 
					\phi_0(t):= \exp\left( \int_0^t \left(r(s)-\lambda_0 m_0(s)\theta_{[h,g]}(s)\right) ds\right)>0, \;\;
					\psi_0(t):=\theta_{[-b\theta_{[h,g]}\phi_0,g]}(t)<0,
		\end{equation}
		where $\theta_{[-b\theta_{[h,g]}\phi_0,g]}(t)$ is defined in the way of \eqref{thetat} although $-b\theta_{[h,g]}\phi_0$ is negative.
		Assume that $Z$ is a closed complement of $\operatorname{span}\bigg\{\begin{pmatrix}
			\phi_0(t)\\
			\psi_0(t)
			\end{pmatrix}
			\bigg\}$ in $X^2$.
		Then, the following results hold true:
	\begin{enumerate}
	\item There exist an $\varepsilon>0$ and continuously differentiable functions 
			\begin{equation*}
			\la: (-\varepsilon, \varepsilon)\rightarrow \R,\;\begin{pmatrix}
			\phi_1\\
			\psi_1
			\end{pmatrix}: (-\varepsilon, \varepsilon)\rightarrow Z,\;
			\la(0)=\la_0,\;\begin{pmatrix}
			\phi_1(0)\\
			\psi_1(0)
			\end{pmatrix}={\bf 0},
			\end{equation*}
			 such that for any $s\in (-\varepsilon, \varepsilon)$ and $t\in\R$, if $u(t,s)=s\phi_0(t)+s\phi_1(s)(t)$ and $w(t,s)=\theta_{[h,g]}(t)+s\psi_0(t)+s\psi_1(s)(t)$,
			 then $F(\la(s), u(\cdot,s), w(\cdot,s))\equiv{\bf 0}$. Moreover, near $(\la_0, 0, \theta_{[h,g]})$, $F^{-1}({\bf 0})$ consists precisely of the curve $(\la, u,w)=(\la, 0,\theta_{[h,g]})$ and $(\la, u,w)=(\la(s), u(\cdot,s), w(\cdot,s))$ for $s\in (-\varepsilon, \varepsilon)$. In particular, after reducing $\varepsilon>0$ if necessary,
$(u(\cdot,s),w(\cdot,s))$ is a positive $T$-periodic solution for every
$s\in(0,\varepsilon)$.
			\item The local bifurcation is backward $($$\lambda'(0)<0$$)$ when $\mu>\mu_0$, while is forward $($$\lambda'(0)>0$$)$ when $\mu<\mu_0$, where
			\begin{equation}\label{mu0}
	    \mu_0:=-\dfrac{\lambda_0\int_{0}^{T}m_0(t)\psi_0(t)dt}{\int_{0}^{T}a_0(t)\phi_0(t)dt}>0.
	\end{equation}
	\end{enumerate}
	\end{theorem} 
	\begin{proof} 
    
	{\bf \underline{Step 1}}. We establish the existence of local bifurcation from $(\lambda_0,0,\theta_{[h,g]})$.

   Define
\begin{equation*}
\mathcal G_1(\tau,V)
:=
F(\lambda_0+\tau,V_1,\theta_{[h,g]}+V_2),
\; V=(V_1,V_2)^{\mathsf T}\in X^2.
\end{equation*}

Then $\mathcal G_1(\tau,\mathbf0)=\mathbf0$ for any $\tau\in\R$.
Moreover, $\mathcal G_1:\R\times X^2\to Y^2$ is smooth.
We shall apply the Crandall--Rabinowitz local bifurcation theorem (Theorem 1.7 of \cite{CR1}) to $\mathcal G_1$
at $(0,\mathbf0)$. Clearly, $D_V\mathcal G_1(0,\mathbf0)=D_{U}F(\lambda_0,0,\theta_{[h,g]})$, $D_{VV}\mathcal G_1(0,\mathbf0)=D_{UU}F(\lambda_0,0,\theta_{[h,g]})$ and $D_{\tau V}\mathcal G_1(0,\mathbf0)=D_{\la U}F(\lambda_0,0,\theta_{[h,g]})$.
	
Let $U:=\begin{pmatrix}u\\w
	\end{pmatrix}$.	By \eqref{F}, one can check that the kernel of\/ $D_{U}F(\lambda_0,0,\theta_{[h,g]})$ is given by
\begin{equation}\label{HCX}
\ker\bigl(D_{U}F(\lambda_0,0,\theta_{[h,g]})\bigr)
=\operatorname{span}\left\{\begin{pmatrix}\phi_0(t)\\[2pt]\psi_0(t)\end{pmatrix}\right\}\subset X^2,
\end{equation}
where $\phi_0(t)$ and $\psi_0(t)$ are precisely defined in \eqref{n1}, satisfying $\phi_0(0)=1$.

To characterize the range of $D_{U} F\big(\lambda_0, 0, \theta_{[h,g]}\big)$, we study the linear system
\begin{equation}\label{s1}
\frac{d\phi}{dt}+\bigl(\lambda_0 m_0(t)\theta_{[h,g]}(t)-r(t)\bigr)\phi=k,\;
\frac{d\psi}{dt}+b(t)\theta_{[h,g]}(t)\phi+g(t)\psi=q,
\end{equation}
with $\phi, \psi\in X$ and $k,q\in Y$.

The homogeneous adjoint equation of the first component of \eqref{s1} is
\begin{equation}\label{t1}
\frac{d\varphi_0}{dt}=\bigl(\lambda_0 m_0(t)\theta_{[h,g]}(t)-r(t)\bigr)\varphi_0,
\end{equation}
whose positive $T$-periodic solution is (satisfying $\varphi_0(0)=1$)
\begin{equation}\label{a2}
\varphi_0(t)=\exp\biggl(\int_0^t\bigl(\lambda_0 m_0(s)\theta_{[h,g]}(s)-r(s)\bigr)ds\biggr)=\dfrac{1}{\phi_0(t)}.
\end{equation}

Multiplying the first equation of \eqref{s1} by $\varphi_0$ and \eqref{t1} by $\phi$, adding and integrating over $[0,T]$, yields
\begin{equation*}
\int_0^T k(t)\varphi_0(t)\,dt=\int_0^T \dfrac{k(t)}{\phi_0(t)}\,dt=0.
\end{equation*}

Then, for the range of $D_{U}F(\lambda_0,0,\theta_{[h,g]})$,
\begin{equation}\label{qfy-1}
\operatorname{Ran}\bigl(D_{U}F(\lambda_0,0,\theta_{[h,g]})\bigr)
\subset\left\{\begin{pmatrix}k\\q\end{pmatrix}\in Y^{2}:\int_0^T \dfrac{k(t)}{\phi_0(t)}\;dt=0\right\}.
\end{equation}

Next, we shall show that
\begin{equation}\label{qfy-2}
\left\{\begin{pmatrix}k\\q\end{pmatrix}\in Y^{2}:\int_0^T \dfrac{k(t)}{\phi_0(t)}\;dt=0\right\}\subset\operatorname{Ran}\bigl(D_{U}F(\lambda_0,0,\theta_{[h,g]})\bigr).
\end{equation}

Suppose that $\begin{pmatrix}k\\q\end{pmatrix}\in Y^{2}$ such that $\int_0^Tk(t)/\phi_0(t)dt=0$. By $\phi_0'=(r-\la_0m_0\theta_{[h,g]})\phi_0$ and the first equation of \eqref{s1}, we have
\begin{equation*}
\dfrac{d}{dt}\bigg(\dfrac{\phi}{\phi_0} \bigg)=\dfrac{k}{\phi_0},
\end{equation*}
from which we can see that $\widehat\phi(t):=\phi_0(t)(c+\int_0^tk(s)/\phi_0(s)ds)$ is a $T$-periodic solution of the first equation of \eqref{s1}, where $c=\widehat\phi(0)$. Fix such $\widehat\phi$. Then, for any $q\in Y$, the second equation of \eqref{s1} reads $\psi'+g\psi=q-b\theta_{[h,g]}\widehat\phi$, whose unique $T$-periodic solution is\footnote{Again, the function $\theta_{[q-b\theta_{[h,g]}\widehat\phi,g]}(t)$ is defined in the way of \eqref{thetat} although $q-b\theta_{[h,g]}\widehat\phi$ may not be positive.} $\widehat\psi:=\theta_{[q-b\theta_{[h,g]}\widehat\phi,g]}(t)$
which shows that $\begin{pmatrix}k\\q\end{pmatrix}\in \operatorname{Ran}\bigl(D_{U}F(\lambda_0,0,\theta_{[h,g]})\bigr)$. This proves \eqref{qfy-2}.

So far, \eqref{qfy-1} and \eqref{qfy-2} imply that
\begin{equation}\label{qfy-3}
\operatorname{Ran}\bigl(D_{U}F(\lambda_0,0,\theta_{[h,g]})\bigr)
=\left\{\begin{pmatrix}k\\q\end{pmatrix}\in Y^{2}:\int_0^T \dfrac{k(t)}{\phi_0(t)}\,dt=0\right\},
\end{equation}
with no restriction on $q$. Let $\Phi_0(t):=\begin{pmatrix}\phi_0(t)\\\psi_0(t)
	\end{pmatrix}$. Then, one can check that
		\begin{equation}\label{b2}
		(D_{\la U} F\big(\lambda_0, 0, \theta_{[h,g]}\big)[\Phi_0])(t)=\begin{pmatrix}m_0(t)\theta_{[h,g]}\phi_0(t)\\0
		\end{pmatrix},
		\end{equation}
indicating (from \eqref{qfy-3}) that
		\begin{equation*}
		D_{\la U} F\big(\lambda_0, 0, \theta_{[h,g]}\big)[\Phi_0]
		\notin \operatorname{Ran}\big(D_{U} F\big(\lambda_0, 0, \theta_{[h,g]}\big)\big).
			\end{equation*}

            Define $\ell\in(Y^2)^*$ by
\begin{equation}\label{ell}
\bigg\langle\ell, \begin{pmatrix}k\\q\end{pmatrix}\bigg\rangle:=\int_0^T \dfrac{k(t)}{\phi_0(t)}\,dt,
\end{equation}
for $(k,q)^T\in Y^2$.

Since $\big\langle\ell, \begin{pmatrix}
 \phi_0\\
 0
\end{pmatrix}\big\rangle=T>0$, the functional $\ell$
is nonzero. Hence, by \eqref{qfy-3}, it follows that
$\ker\ell=\operatorname{Ran}(D_{U}F(\lambda_0,0,\theta_{[h,g]}))$. 

For any \(y\in Y^2\), we have 
\begin{equation*}
y=
\underbrace{\left(y-\frac{\ell(y)}T
\begin{pmatrix}\phi_0\\0\end{pmatrix}\right)}_{\in\ker\ell}
+
\underbrace{\frac{\ell(y)}T
\begin{pmatrix}\phi_0\\0\end{pmatrix}}_{\in\operatorname{span}\{(\phi_0,0)^{\mathsf T}\}}\;=\;\underbrace{\left(y-\frac{\ell(y)}T
\begin{pmatrix}\phi_0\\0\end{pmatrix}\right)}_{\in\operatorname{Ran}D_{U}F(\lambda_0,0,\theta_{[h,g]})}
+
\underbrace{\frac{\ell(y)}T
\begin{pmatrix}\phi_0\\0\end{pmatrix}}_{\in\operatorname{span}\{(\phi_0,0)^{\mathsf T}\}},
\end{equation*}
where we use the fact that
\begin{equation*}
\bigg\langle\ell, \dfrac{1}{T}\begin{pmatrix}
\phi_0\\0
\end{pmatrix}\bigg\rangle=1,\;\;
\bigg\langle\ell, \left(y-\frac{\ell(y)}T
\begin{pmatrix}\phi_0\\0\end{pmatrix}\right)\bigg\rangle=0.
\end{equation*}

Then, 
\begin{equation*}
Y^2=\operatorname{Ran}(D_{U}F(\lambda_0,0,\theta_{[h,g]}))
\oplus\operatorname{span}\left\{
\begin{pmatrix}\phi_0\\0\end{pmatrix}
\right\}.
\end{equation*}

Thus, $\operatorname{Ran}(D_{U}F(\lambda_0,0,\theta_{[h,g]}))$
is a closed subspace
of codimension one in $Y^2$.
Together with $\dim\ker D_{U}F(\lambda_0,0,\theta_{[h,g]})=1$, this shows that
$D_{U}F(\lambda_0,0,\theta_{[h,g]})$ is a Fredholm operator of index zero.
			
		So far, by Theorem 1.7 of \cite{CR1}, the assertions of the first part now follow. Since $(\phi_0)_{\mathrm{min}}>0$ and
$\phi_1(s)\to0$ in $X$ as $s\to0$, we have
$\phi_0+\phi_1(s)>0$ for sufficiently small $|s|$.
Hence $u(t,s)>0$ for sufficiently small $s>0$.
Moreover, $w(t,s)\to\theta_{[h,g]}$ uniformly on $[0,T]$,
and $(\theta_{[h,g]})_{\mathrm{min}}>0$, so $w(t,s)>0$
for sufficiently small $|s|$.
Thus $(u(t,s),w(t,s))$ is positive for $0<s<\varepsilon$,
after reducing $\varepsilon$ if necessary.
    
{\bf \underline{Step 2}}. We shall determine the direction of the local bifurcation from $\big(\lambda_0, 0, \theta_{[h,g]}\big)$. To that end, we need to calculate $\la'(0)$. Indeed, on the one hand, by \cite{Shi}, we have
	\begin{equation}\label{qqq}
		\lambda'(0) = - \frac{\bigg\langle \ell, D_{UU}F(\lambda_0, 0, \theta_{[h,g]})[\Phi_0, \Phi_0] \bigg\rangle}{2 \bigg\langle \ell, D_{\lambda U}F(\lambda_0, 0, \theta_{[h,g]})[\Phi_0] \bigg\rangle},
	\end{equation}
	where $\ell$ is defined in \eqref{ell}. By \eqref{b2} and \eqref{ell}, we have
    \begin{equation*}
	\bigg\langle \ell, D_{\lambda U}F(\lambda_0, 0, \theta_{[h,g]})[\Phi_0]\bigg\rangle=\int_0^Tm_0(t)\theta_{[h,g]}(t)dt> 0.
	\end{equation*}

    On the other hand, since
	\begin{equation*}
	\begin{split}
		\bigg(D_{UU}F(\lambda_0, 0, \theta_{[h,g]})[\Phi_0, \Phi_0]\bigg)(t)=\begin{pmatrix}
2\la_0 m_0(t)\phi_0(t)\psi_0(t)+2\mu a_0(t)\phi_0^2(t)\\
2b(t)\phi_0(t)\psi_0(t)
\end{pmatrix},	\end{split}
	\end{equation*}
by \eqref{ell}, we have
\begin{equation}\label{FUU}
	\bigg\langle \ell, D_{UU}F(\lambda_0, 0, \theta_{[h,g]})[\Phi_0, \Phi_0]\bigg\rangle = 2\int_0^T (\mu a_0(t)\phi_0(t) + \lambda_0 m_0(t)\psi_0(t))dt.
	\end{equation}
	
	Consequently, by \eqref{qqq} and \eqref{FUU}, we have 
    \begin{equation*}
    \lambda'(0)
=
\frac{\displaystyle\int_0^Ta_0(t)\phi_0(t)\,dt}
{\displaystyle\int_0^Tm_0(t)\theta_{[h,g]}(t)\,dt}
(\mu_0-\mu),  
    \end{equation*}
which implies that $\lambda'(0)<0$ when $\mu>\mu_0$; $\lambda'(0)=0$ when $\mu=\mu_0$; while $\lambda'(0)>0$ when $\mu<\mu_0$. This completes the proof.
\end{proof}

The following theorem shows that nontrivial $T$-periodic solutions can accumulate on the semi-trivial branch only at $(\lambda_0,0,\theta_{[h,g]})$. Together with the preceding local bifurcation theorem, this establishes the uniqueness of the bifurcation parameter along the semi-trivial branch.
\begin{theorem}[Uniqueness of the bifurcation parameter along the semi-trivial branch]\label{3.3a}
		Suppose that there exists a sequence $\left\{(\lambda_n, u_n, w_n)\right\}_{n=1}^{\infty}$ with $u_n \not\equiv 0\;\text{for all}\;n\ge1$, such that $F(\lambda_n, u_n, w_n)={\bf 0}$ and that $\lim\limits_{n \to \infty} \lVert(\lambda_n, u_n, w_n) -(\lambda, 0, \theta_{[h,g]})\rVert_{\R\times X^2}=0$ for some $\lambda\in \R$.
		Then, $\la=\la_0$, where $\la_0$ is defined in \eqref{la0}.
	\end{theorem}
\begin{proof}
Since $F(\lambda_n,u_n,w_n)=\mathbf{0}$, the
component $u_n$ satisfies
\begin{equation}\label{LJ}
\dfrac{du_n}{dt}
=
u_n(t)\bigl[r(t)-\lambda_n m_0(t)w_n(t)
-\mu a_0(t)u_n(t)\bigr].
\end{equation}

For each fixed $n$, set $q_n(t):=r(t)-\lambda_n m_0(t)w_n(t)
-\mu a_0(t)u_n(t)$.
Define $Q_n(t):=\int_0^t q_n(s)\,ds$. Consequently, we have
\begin{equation*}
\begin{aligned} \frac{d}{dt}\left(e^{-Q_n(t)}u_n(t)\right) &=e^{-Q_n(t)} \left[u_n'(t)-q_n(t)u_n(t)\right]=0. \end{aligned} 
\end{equation*} 

Thus, $e^{-Q_n(t)}u_n(t)$ is constant. Evaluating this expression at \(t=0\) and using $Q_n(0)=0$, we obtain
$e^{-Q_n(t)}u_n(t)=u_n(0)$,
and hence
$u_n(t)=u_n(0)\exp\left(\int_0^t q_n(s)\,ds\right)$. Since $u_n\not\equiv0$, we have $u_n(0)\ne0$ so that $u_n(t)\neq0$ for every $t\in\R$.

Dividing \eqref{LJ} by $u_n(t)$ and integrating
over one period, we obtain, by the periodicity of $u_n$,
\begin{equation*}
\begin{aligned}
0
&=\log|u_n(T)|-\log|u_n(0)|\\
&=\int_0^T r(t)\,dt
-\lambda_n\int_0^T m_0(t)w_n(t)\,dt
-\mu\int_0^T a_0(t)u_n(t)\,dt.
\end{aligned}
\end{equation*}

Passing to the limit as $n\to\infty$, using
$\lambda_n\to\lambda$ and the uniform convergence
$u_n\to0$ and $w_n\to\theta$ on $[0,T]$, yields
\[
\int_0^T r(t)\,dt
=
\lambda\int_0^T m_0(t)\theta_{[h,g]}(t)\,dt,
\]
indicating that $\la=\la_0$.
This completes the proof.
\end{proof}

	The following result shows that positive $T$-periodic solutions of system \eqref{2.1} exist when $\la$ is below a critical threshold, and cease to exist once $\la$ is sufficiently large.

    \begin{theorem}[Global bifurcation of positive periodic solutions]\label{WY-P}
Fix $\mu>0$, and let $\lambda_0$ be
defined by~\eqref{la0}. Then the following assertions hold.
\begin{enumerate}
\item After extending the parameter $\lambda$ to $\mathbb R$,
there exists a closed, connected, noncompact set
$\mathcal C^+\subset\mathbb R\times X^2$ of $T$-periodic
solutions of~\eqref{2.1} emanating from $(\lambda_0,0,\theta_{[h,g]})$.
In a neighborhood of this point, $\mathcal C^+$ consists of
the bifurcation point and the positive local branch given by
Theorem~\ref{3.2a}. Every other point
$(\lambda,u,w)\in\mathcal C^+\setminus\{(\lambda_0,0,\theta_{[h,g]})\}$
satisfies $u(t)>0$ and $w(t)>0$ for every $t\in\mathbb R$.
Moreover, for every $\lambda\in(0,\lambda_0)$, the continuum $\mathcal C^+$
contains at least one point $(\lambda,u,w)$.
\item Let $E_\mu
    :=
    \bigl\{\lambda>0 :
    \text{system~(3.1) admits a positive $T$-periodic solution}
    \bigr\}$.
Then $\lambda_*=\lambda_*(\mu):=\sup E_\mu$ satisfies
$\lambda_0\leq\lambda_*<\infty$, and $(0,\lambda_*)\subseteq E_\mu\subseteq(0,\lambda_*]$.
Thus, system~\eqref{2.1} admits at least one positive $T$-periodic
solution for every $0<\lambda<\lambda_*$ and has no positive
$T$-periodic solution for $\lambda>\lambda_*$.
\end{enumerate}
\end{theorem}

\begin{proof}
Our proof combines unilateral global bifurcation, a priori estimates for positive periodic solutions, and the downward closure of the set of admissible parameter values. Fix $\mu>0$.

{\bf \underline{Step 1}}. Verification of the hypotheses of the unilateral global bifurcation theorem \cite[Theorem~1.2]{Lop}.

To transform the semitrivial solution branch into the zero solution branch, we set
\begin{equation*}
v=w-\theta,\;\; V=(u,v)^{\mathsf T},\;\;
\mathcal G(\lambda,u,v):=F(\lambda,u,\theta+v).
\end{equation*}

Since $\dfrac{d}{dt}\theta_{[h,g]}+g\theta_{[h,g]}=h$, we have
\begin{equation}\label{GLAUV}
\mathcal G(\lambda,u,v)=
\begin{pmatrix}
u'+(\lambda m_0\theta_{[h,g]}-r)u+\lambda m_0uv+\mu a_0u^2\\
v'+gv+b\theta_{[h,g]} u+buv
\end{pmatrix}.
\end{equation}

Thus, $\mathcal G:\R\times X^2\longrightarrow Y^2$
is a $C^\infty$ mapping satisfying $\mathcal G(\lambda,0,0)=\mathbf0$ for every $\lambda\in\R$.

Here we temporarily allow $\lambda$ to range over $\R$ in order to apply the global bifurcation theorem. The final conclusion concerns only $\lambda>0$.

For every $(\lambda,V)$, the operator $D_V\mathcal G(\lambda,V)$ is a compact perturbation of
\begin{equation*}
\mathcal A:=\operatorname{diag}\bigg(\dfrac{d}{dt}+1,\;\dfrac{d}{dt}+1\bigg):X^2\longrightarrow Y^2.
\end{equation*}

Indeed, $\mathcal A$ is an isomorphism on the periodic function spaces, whereas $D_V\mathcal G(\lambda,V)-\mathcal A$ is a multiplication operator with continuous coefficients. By the compact embedding $X^2\hookrightarrow Y^2$, this difference is compact as an operator from $X^2$ to $Y^2$. Consequently, $D_V\mathcal G(\lambda,V)$ is a Fredholm operator of index zero.

The linearization along the zero solution branch is
\begin{equation*}
L_\lambda:=D_V\mathcal G(\lambda,0,0)
=
\begin{pmatrix}
\dfrac{d}{dt}+\lambda m_0\theta_{[h,g]}-r&0\\
b\theta_{[h,g]}&\dfrac{d}{dt}+g
\end{pmatrix}.
\end{equation*}

By the preceding local bifurcation analysis, we have $\ker L_{\lambda_0}
=\operatorname{span}\{\Phi_0\}$, $\Phi_0=(\phi_0,\psi_0)^{\mathsf T}$, where $\phi_0(0)=1$, and
\begin{equation*}
\operatorname{Ran}L_{\lambda_0}
=
\left\{
(k,q)^{\mathsf T}\in Y^2:
\int_0^T\frac{k(t)}{\phi_0(t)}\,dt=0
\right\}.
\end{equation*}

Moreover, the transversality condition holds:
\begin{equation*}
D_{\lambda V}\mathcal G(\lambda_0,0,0)[\Phi_0]
=
\begin{pmatrix}
m_0\theta\phi_0\\0
\end{pmatrix}
\notin\operatorname{Ran}L_{\lambda_0},
\end{equation*}
since $\int_0^T m_0(t)\theta(t)\,dt>0$.
Define the following nonlinear remainder
\begin{equation*}
\mathcal N(\lambda,V)
:=\mathcal G(\lambda,V)-L_\lambda V
=
\begin{pmatrix}
\lambda m_0uv+\mu a_0u^2\\
buv
\end{pmatrix}
\end{equation*}
which also admits a continuous extension to $\R\times Y^2$.

We may therefore apply the unilateral global bifurcation theorem \cite[Theorem~1.2]{Lop}, which provides three alternatives: (i). it is noncompact, or (ii). it meets another bifurcation point on the zero solution branch, or (iii). it contains a nontrivial solution whose state belongs to the chosen complementary subspace. 

{\bf \underline{Step 2}}. Exclusion of the alternatives (ii) and (iii) of \cite[Theorem~1.2]{Lop} and non-compactness of the positive continuum.

Let $\mathcal C^+$ denote the unilateral global continuum emanating from $(\lambda_0,\mathbf0)$ in the direction of $\Phi_0$. 

Choose the closed complementary subspace $Z:=\left\{
(\phi,\psi)^{\mathsf T}\in X^2:\phi(0)=0
\right\}$.
Since $\phi_0(0)=1$, we have $X^2=\operatorname{span}\{\Phi_0\}\oplus Z$.

We first exclude (iii) by showing that there is no nontrivial solution with its state in $Z$. Suppose that $\mathcal G(\lambda,u,v)=\mathbf0$ and $u(0)=0$. Then, the first equation of \eqref{2.1} and the integrating factor formula imply that $u(t)\equiv0$. The second equation then reduces to $v'+gv=0$.
Since $\int_0^Tg(t)\,dt>0$, its only $T$-periodic solution is $v\equiv0$. Thus, if $\mathcal G(\lambda,V)=\mathbf0$ and $V\in Z$, we have $V=\mathbf0$.
This excludes the alternative involving a nonzero state in $Z$.

We then exclude (ii). Indeed, the preceding Theorem \ref{3.3a} shows that there is no other bifurcation point on the zero solution branch of $\mathcal G$.

Then, $\mathcal C^+$ is non-compact in $\R\times X^2$.

We argue that, except at the bifurcation point, $\mathcal C^+$ satisfies $u(t)>0$ for every $t\in\R$.
Indeed, the local positive branch has $u(0)>0$, and the first component of any nontrivial solution is nowhere zero. By the preceding argument \lq\lq if $\mathcal G(\lambda,V)=\mathbf0$ and $V\in Z$, we have $V=\mathbf0$\rq\rq, the continuation cannot pass through a nontrivial solution with $u(0)=0$. Together with the local orientation of the unilateral continuum, this preserves the positive sign of $u$.
For any such solution, the original variable $w=\theta_{[h,g]}+v$ satisfies $w'=h-(g+bu)w$.
Since $g+bu>0$ and $h>0$, its unique $T$-periodic solution satisfies $w=\theta_{[h,g+bu]}>0$.
Thus, apart from its bifurcation point, $\mathcal C^+$ consists of positive periodic solutions of the original system.

{\bf \underline{Step 3}}. Uniform estimates for positive periodic solutions with $\lambda\ge0$.

Let $(u,w)$ be a positive $T$-periodic solution corresponding to $\lambda\ge0$. Assume that at a point $t_u$ where $u$ attains its maximum, that is, $0=r(t_u)-\lambda m_0(t_u)w(t_u)
-\mu a_0(t_u)u(t_u)$.
Therefore, for every $t\in\R$, $0<u(t)\le M_\mu$. Similarly, by using the second equation of \eqref{2.1}, one can check that, for every $t\in\R$, $c_\mu\le w(t)\le h_{\mathrm{max}}/g_{\mathrm{min}}$, where
\begin{equation}\label{LH}
M_\mu:=\frac{r_{\mathrm{max}}}{\mu(a_0)_{\mathrm{min}}}>0,
\;\;
c_\mu:=\frac{h_{\mathrm{min}}}{g_{\mathrm{max}}+b_{\mathrm{max}}M_\mu}>0.
\end{equation}

Dividing the first equation of \eqref{2.1} by $u$ and integrating over one period gives
\begin{equation*}
\int_0^T r(t)\,dt
=
\lambda\int_0^T m_0(t)w(t)\,dt
+\mu\int_0^T a_0(t)u(t)\,dt,
\end{equation*}
which indicates that
\begin{equation*}
\lambda<
\overline\Lambda_\mu
:=
\frac{\displaystyle\int_0^T r(t)\,dt}
{\displaystyle c_\mu\int_0^T m_0(t)\,dt}
<\infty.
\end{equation*}

Clearly, the preceding analysis also gives uniform bounds for $u,w,u',w'$. Hence any sequence of such solutions admits a subsequence for which the parameters converge and the state functions converge uniformly on $[0,T]$. The continuity of the right-hand sides then implies uniform convergence of the derivatives. Consequently, this subsequence converges in $X^2$.

Suppose now that $\mathcal C^+$ were entirely contained in the region $\lambda\ge0$. The preceding estimates would imply that $\mathcal C^+$ is relatively compact. Since it is closed, it would be compact, which is a contradiction. Therefore, $\mathcal C^+$ contains a point with a negative parameter value. Its projection onto the parameter axis is connected and contains $\lambda_0$. Hence, that projection contains $(0,\lambda_0)$. Every point of $\mathcal C^+$ with a parameter in this interval is nontrivial and therefore corresponds to a positive periodic solution. 
Returning to the original variables, set $\mathcal C^+
    :=
    \bigl\{(\lambda,u,\theta+v):
           (\lambda,u,v)\in\mathcal C^+\bigr\}$.
The change of variables is a homeomorphism of
$\mathbb R\times X^2$ that preserves the parameter projection.
Hence the preceding arguments prove the first assertion.

{\bf \underline{Step 4}}. Downward closure of the set of admissible parameter values.

Suppose that system \eqref{2.1} admits a positive $T$-periodic solution $(\widehat u,\widehat w)$
when $\la=\widehat\lambda$ for some $\widehat\lambda>0$. We shall show that it also admits a positive $T$-periodic solution for every $0<\lambda<\widehat\lambda$.

One can check that $(\theta_{[h,g]}-\widehat w)'
+g(\theta_{[h,g]}-\widehat w)
=b\widehat u\widehat w>0$.
Clearly, $0<\widehat w<\theta_{[h,g]}$ which can be obtained by using \eqref{thetat} since $g>0$ and $b\widehat u\widehat w>0$.
By introducing $z=\theta_{[h,g]}-w$, we can reduce system \eqref{2.1} to
\begin{equation}\label{YMB}
\begin{cases}
u'=u(r-\lambda m_0\theta_{[h,g]}+\lambda m_0z)-\mu a_0u^2
=:f_\lambda(t,u,z),\\
z'=-gz+bu(\theta_{[h,g]}-z)
=:j(t,u,z).
\end{cases}
\end{equation}

In case of $u\ge0$ and $0\le z\le\theta_{[h,g]}(t)$, we have 
\begin{equation*}
\frac{\partial f_\lambda}{\partial z}
=\lambda m_0u\ge0,
\;\;
\frac{\partial j}{\partial u}
=b(\theta_{[h,g]}-z)\ge0.
\end{equation*}

Thus, system \eqref{YMB} is cooperative in case of $u\ge0$ and $0\le z\le\theta_{[h,g]}(t)$.

Set $\widehat z:=\theta_{[h,g]}-\widehat w$.
Since $(\widehat u,\widehat z)$ is a periodic solution at the parameter $\widehat\lambda$, we have 
\begin{equation*}
\begin{aligned}
f_\lambda(t,\widehat u,\widehat z)-\widehat u'
&=
f_\lambda(t,\widehat u,\widehat z)
-f_{\widehat\lambda}(t,\widehat u,\widehat z)=(\widehat\lambda-\lambda)m_0\widehat u\widehat w>0,
\end{aligned}
\end{equation*}
while $\widehat z'=j(t,\widehat u,\widehat z)$.
Therefore, $(\widehat u,\widehat z)$ is a periodic sub-solution of \eqref{YMB} at the parameter $\lambda$.

As a periodic super-solution, take
$(\overline u,\overline z):=(M_\mu,\theta)$. Indeed,
\begin{equation*}
\overline u'=0
\ge M_\mu(r-\mu a_0M_\mu)
=f_\lambda(t,M_\mu,\theta_{[h,g]}),\;\overline z'=\theta'=h-g\theta_{[h,g]}
\ge-g\theta_{[h,g]}=j(t,M_\mu,\theta_{[h,g]}).
\end{equation*}

Moreover, $(\widehat u,\widehat z)\le(M_\mu,\theta_{[h,g]})$.

Let $P_\lambda$ denote the period map associated with \eqref{YMB}. The comparison principle shows that $P_\lambda$ is continuous and order-preserving on the order interval $I=
\bigl[
(\widehat u(0),\widehat z(0)),
(M_\mu,\theta_{[h,g]}(0))
\bigr]$.
Furthermore, $P_\lambda(\widehat u(0),\widehat z(0))
\ge(\widehat u(0),\widehat z(0))$ and $P_\lambda(M_\mu,\theta_{[h,g]}(0))
\le(M_\mu,\theta_{[h,g]}(0))$.

Starting from the lower endpoint, define $x_0:=(\widehat u(0),\widehat z(0))$ and $
x_{n+1}:=P_\lambda(x_n)$.
This sequence is non-decreasing and bounded above by $(M_\mu,\theta_{[h,g]}(0))$. Hence $x_n\to x_*$, and continuity gives $P_\lambda(x_*)=x_*$.
The corresponding solution is $T$-periodic and satisfies $u(t)\ge\widehat u(t)>0$ and $\widehat z(t)\le z(t)\le\theta_{[h,g]}(t)$.

Returning to $w=\theta_{[h,g]}-z$, we have $w\ge0$ and $w'+(g+bu)w=h$. 
The unique periodic solution of this scalar linear equation is strictly positive. Thus $w>0$, and $(u,w)$ is a positive $T$-periodic solution of the original system at the parameter $\lambda$.

We have therefore established that if $\la=\widehat\la$, system \eqref{2.1} admits a positive periodic solution, then it admits one as well for every $\la\in(0,\widehat\la)$.

{\bf \underline{Step 5}}. Definition and characterization of the threshold.
By the definitions of $E_\mu$ and $\la_*$, we have $(0,\lambda_0)\subset E_\mu
\subset(0,\overline\Lambda_\mu)$.
Consequently, $\lambda_0\le\lambda_*
\le\overline\Lambda_\mu<\infty$.
Let $0<\lambda<\lambda_*$. By the definition of the supremum, there exists $\widehat\lambda\in E_\mu$ such that $\widehat\lambda>\lambda$.
The downward closure established in Step 4 implies that $\lambda\in E_\mu$.
On the other hand, if $\lambda>\lambda_*$, then $\lambda\notin E_\mu$ by the definition of $\lambda_*$. Therefore, system \eqref{2.1} admits at least one positive $T$-periodic solution whenever $0<\lambda<\lambda_*$
and admits no positive $T$-periodic solution whenever $\lambda>\lambda_*$.
This completes the proof.
\end{proof}

\begin{proposition}\label{Proorder}
Any two distinct positive $T$-periodic solutions, whenever they both exist, are strictly ordered, and the ordering directions of $u$ and $w$ are opposite.
\end{proposition}
\begin{proof}
Let $(u_1,w_1)$ and $(u_2,w_2)$ be any two distinct positive periodic solutions of system \eqref{2.1} provided that they exist. Set $x:= \ln u_2 - \ln u_1,\;y:= w_1 - w_2$.
One can check that
\begin{equation}\label{gsj}
\begin{aligned}
\frac{d}{ds}\left(u_1^{1-s}u_2^{s}\right) &=\dfrac{d}{ds}\bigg(e^{(1-s)\ln u_1+s\ln u_2}\bigg)= u_1^{1-s}u_2^{s}\left(\ln u_2-\ln u_1\right)=x\,u_1^{1-s}u_2^{s}.
\end{aligned}
\end{equation}

Integrating both sides of \eqref{gsj} with respect to $s$ from $0$ to $1$, we have
\begin{equation}\label{gsj2}
u_2- u_1 = x\int_0^1 u_1^{1-s}u_2^s \,ds.
\end{equation}

Define
\begin{equation*}
L(t)=\int_0^1 u_1(t)^{1-s}u_2(t)^s \,ds.
\end{equation*}

Then, \eqref{gsj2} yields $u_2(t) - u_1(t) = L(t)x$. By $x:= \ln u_2 - \ln u_1$, we have
\begin{equation*}
\dfrac{dx}{dt}= \frac{1}{u_2}\dfrac{du_2}{dt}-\frac{1}{u_1}\dfrac{du_1}{dt}.
\end{equation*} 

Since $u_1,u_2$ satisfy the first equation of \eqref{2.1}, one can check that
\begin{equation*}
\begin{aligned}
\dfrac{dx}{dt}
&=-\mu a_0(t)(u_2-u_1)+\lambda m_0(t)(w_1-w_2)=-\mu a_0(t)L(t)x+\lambda m_0(t)y.
\end{aligned}
\end{equation*}

Similarly, we have
\begin{equation*}
\dfrac{dy}{dt}=b(t)w_2L(t)x - (g(t) + b(t)u_1)y.
\end{equation*}

Therefore,
\begin{equation}\label{geshu1}
{
\dfrac{d}{dt}\begin{pmatrix} x \\ y \end{pmatrix}
=
\begin{pmatrix}
-\mu a_0(t)L(t) & \lambda m_0(t) \\
b(t)w_2L(t) & -(g(t)+b(t)u_1)
\end{pmatrix}
\begin{pmatrix} x \\ y \end{pmatrix}.
}
\end{equation}

Let $\Phi(t)$ be the fundamental solution matrix of \eqref{geshu1} satisfying $\Phi(0)=I$, the identity matrix. Since system \eqref{geshu1} is strongly cooperative, for every $t>0$, we have $\Phi(t)>0$, where the inequality means that all entries of $\Phi(t)$ are strictly positive. 

On the other hand, by Liouville's formula, we have
\begin{equation*}
0<\det\Phi(T)=\exp\left(-\int_0^T \bigg[\mu a_0(t)L(t)+g(t)+b(t)u_1(t)\bigg]dt\right)<1.
\end{equation*}

Since $(x,y)$ is a nonzero periodic solution of \eqref{geshu1}, we have $\Phi(T)(x(0),y(0))^{\mathsf T}=(x(0),y(0))^{\mathsf T}$.
Thus, $1$ is an eigenvalue of $\Phi(T)$. The other eigenvalue equals its determinant and lies in $(0,1)$. Hence $1$ is the Perron eigenvalue (spectral radius) of this positive matrix $\Phi(T)$.

Rewrite $\Phi(T)$ as $\Phi(T)=[m_{ij}]_{2\times2}$, where $m_{ij}>0$ for $i,j=1,2$. The eigenvalues of $\Phi(T)$ are
\begin{equation*}
\rho_{\pm}:= \frac{ m_{11}+m_{22} \pm\sqrt{(m_{11}-m_{22})^2+4m_{12}m_{21}} }{2},\;\rho_+>\rho_-.
\end{equation*}

Since $m_{12}m_{21}>0$, it follows that $\rho_{\pm}$ are real. Moreover, it holds true that
\begin{equation*}
\sqrt{(m_{11}-m_{22})^2+4m_{12}m_{21}} > |m_{11}-m_{22}|.
\end{equation*}

Consequently, $\rho_+> \max\{m_{11},m_{22}\}$. Therefore, $1-m_{11}>0$ and $1-m_{22}>0$. Moreover, by \eqref{geshu1}, we have $m_{11}x(0)+m_{12}y(0)=x(0)$ or equivalently $m_{12}y(0)=(1-m_{11})x(0)$. Since $m_{12}>0, 1-m_{11}>0$, $x(0)$ and $y(0)$ must have the same sign. 
Combining the strong positivity and periodicity of $(x,y)$, we obtain that either $u_1(t)<u_2(t)$ and $w_1(t)>w_2(t)$ for all $t$, or all the above inequalities are reversed. This completes the proof of the ordering result.    
\end{proof}

\begin{lemma}\label{le3.6}
Suppose that for any $t\in[0,T]$, $b(t)\ge \mu a_0(t)$. Then, the following conclusions hold true:
\begin{enumerate}
\item System \eqref{2.1}
has at most two positive $T$-periodic solutions.
\item Suppose that system \eqref{2.1} has two distinct positive $T$-periodic solutions $(u_1, w_1)$ and $(u_2,w_2)$, with $u_1<u_2$. Then, $(u_1,w_1)$ is a hyperbolic saddle (unstable), while $(u_2,w_2)$ is locally exponentially asymptotically stable.
\item Suppose that system \eqref{2.1} has a positive $T$-periodic solution when $0<\la<\la_0$. Then, this solution is locally exponentially asymptotically stable. Moreover, it is the unique positive periodic solution.
\end{enumerate}
\end{lemma}

\begin{proof} We shall first prove part 2, and then use part 2 to prove part 1 and part 3.

{\bf \underline{Step 1}}: To prove part 2.

Denote $(u_i(t),w_i(t))$ by two
positive $T$-periodic solutions of system~\eqref{2.1} for $i=1,2$.
Let $(\xi,\eta)$ denote the perturbation in the
original variables $(u,w)$. To write the linearized
system in cooperative form, we introduce $\phi(t):=\xi(t),
\;
\psi(t):=-\eta(t)$. Then, the transformed variational system is
\begin{equation}\label{WJJ}
\frac{d}{dt}
\begin{pmatrix}
\phi\\
\psi
\end{pmatrix}
=
B_i(t)
\begin{pmatrix}
\phi\\
\psi
\end{pmatrix},
\end{equation}
where
\begin{equation*}
B_i(t):=
\begin{pmatrix}
r(t)-2\mu a_0(t)u_i(t)-\lambda m_0(t)w_i(t)
&
\lambda m_0(t)u_i(t)
\\
b(t)w_i(t)
&
-\bigl(g(t)+b(t)u_i(t)\bigr)
\end{pmatrix}.
\end{equation*}

Clearly, both off-diagonal entries of $B_i(t)$ are strictly
positive. Hence the fundamental matrix $\Psi_i(t)$
of \eqref{WJJ}, normalized by $\Psi_i(0)=I$,
has strictly positive entries for every $t>0$.
By the Perron--Frobenius theorem, the spectral
radius $\rho_i$ of $\Psi_i(T)$ is an algebraically
simple positive eigenvalue with a strictly positive
eigenvector, and all other eigenvalues have
modulus strictly smaller than $\rho_i$.
Define the principal Floquet exponent by
$\sigma_i:=T^{-1}\log\rho_i$.
Since the change of variables
$(\xi,\eta)\mapsto(\phi,\psi)=(\xi,-\eta)$
is constant and invertible, the original and
transformed variational systems have the same
Floquet multipliers.

By Liouville's formula, we have
\begin{equation}\label{ZHDL}
\begin{aligned}
\det \Psi_i(T)= \exp\left( -\int_0^T \bigg[\mu a_0(t) u_i(t)  + g(t)  + b(t) u_i(t) \bigg] dt \right) \in \bigg(0,1\bigg),
\end{aligned}
\end{equation}
where we use the fact that
\begin{equation}\label{xn-1}
0=\int_0^T\bigg(\dfrac{1}{u_i}\dfrac{du_i}{dt}\bigg)dt=\int_0^T\bigg(r(t)-\la m_0(t)w_i(t)-\mu a_0(t)u_i(t)\bigg)dt.  
\end{equation}

By uniqueness of the solutions of the Cauchy problem associated with linear periodic system \eqref{WJJ}, we have $\Psi_i(t+T)=\Psi_i(t)\Psi_i(T)$.

Let $(c_{0,i},d_{0,i})^{\mathsf T}\in\R^2$ be the positive principal eigenvector of $\Psi_i(T)$ associated with the principal eigenvalue $\rho_i$. Define $(\phi_i(t),\psi_i(t))^{\mathsf T}:=\Psi_i(t)(c_{0,i},d_{0,i})^{\mathsf T}$. Then, 
\begin{equation*}
\begin{pmatrix}
\phi_i(t+T)\\
\psi_i(t+T)
\end{pmatrix}
=\Psi_i(t+T)
\begin{pmatrix}
c_{0,i}\\
d_{0,i}
\end{pmatrix}=\Psi_i(t)\Psi_i(T)
\begin{pmatrix}
c_{0,i}\\
d_{0,i}
\end{pmatrix}=\Psi_i(t)\rho_i
\begin{pmatrix}
c_{0,i}\\
d_{0,i}
\end{pmatrix}=\rho_i
\begin{pmatrix}
\phi_i(t)\\
\psi_i(t)
\end{pmatrix}.
\end{equation*}

Then, we have
\begin{equation}\label{xn-2}
\sigma_i=\frac1T\ln\rho_i=\frac1T\ln\frac{\phi_i(t+T)}{\phi_i(t)}=\frac1T(\ln\phi_i(t+T)-\ln\phi_i(t))=\frac1T\int_t^{t+T} \frac{\phi_i'(s)}{\phi_i(s)}\,ds.
\end{equation}

Define $Q_i(t):=\psi_i(t)(\phi_i(t))^{-1}$, which is a strictly positive $T$-periodic function. Then, we have
\begin{equation*}
\dfrac{dQ_i}{dt}= b(t)w_i(t) - \bigg[r(t) + g(t) + (b(t) - 2\mu a_0(t))u_i(t) - \la m_0(t) w_i(t)\bigg] Q_i(t) - \la m_0(t) u_i(t) Q_i^2.
\end{equation*}

By \eqref{WJJ}, we have
\begin{equation}\label{xn-3}
\dfrac{d\phi_i}{dt}=\big[r(t)-2\mu a_0(t)u_i(t)-\lambda m_0(t)w_i(t)\big]\phi_i(t)+\lambda m_0(t)u_i(t)\psi_i(t).
\end{equation}

Therefore, by \eqref{xn-1}, \eqref{xn-2} and \eqref{xn-3}, taking $t=0$, we have
\begin{equation}\label{LHF}
\begin{aligned}
\sigma_i &= \frac1T\int_0^T \frac{\phi_i'(t)}{\phi_i(t)}\,dt= \frac1T\int_0^T \big[r(t)- 2\mu a_0(t)u_i(t)- \la m_0(t)w_i(t) + \la m_0(t)u_i(t)Q_i(t)\big]\,dt \\
&=\frac1T\int_0^T u_i(t)\bigg(\la m_0(t)Q_i(t) -\mu a_0(t)\bigg)\,dt.
\end{aligned}
\end{equation} 

Define
\begin{equation*}
P(t):=\frac{w_1(t)-w_2(t)}{u_2(t)-u_1(t)}>0.
\end{equation*} 

Then, one can check that, for $i=1,2$ and $j=3-i$,
\begin{equation*}
\begin{aligned}
\dfrac{d}{dt}\left(\ln\frac{u_2(t)-u_1(t)}{u_i(t)}\right)&= u_j(t)\bigg(\la m_0(t)P(t) - \mu a_0(t)\bigg).
\end{aligned}
\end{equation*} 

Since both logarithmic expressions are continuously differentiable and $T$-periodic, integrating their derivatives over $[0,T]$ yields
\begin{equation}\label{CX}
\int_0^T u_1(t)(\la m_0(t)P(t) - \mu a_0(t))\,dt = \int_0^T u_2(t)(\la m_0(t)P(t) - \mu a_0(t))\,dt = 0.
\end{equation} 

{\bf Claim}. We claim that for all $t$, $Q_1(t)>P(t)>Q_2(t)$.

To prove the claim, let
\begin{equation*}
Z_1(t)=\frac{Q_1(t)}{P(t)}-1,\;Z_2(t)=\frac{P(t)}{Q_2(t)}-1.
\end{equation*} 

As what is computed above, one can check that
\begin{equation*}
\begin{aligned}
\dfrac{dZ_1}{dt} +\bigg(\frac{b(t) w_1(t)}{P(t)} +& \la m_0(t) u_2(t) Q_1(t)\bigg) Z_1(t) \\
&= (u_2(t) - u_1(t))\frac{Q_1(t)}{P(t)}(b(t) - \mu a_0(t) + \la m_0(t) Q_1(t)),\\
\dfrac{dZ_2}{dt}+ \bigg(\frac{b(t) w_2(t)}{Q_2(t)} +& \la m_0(t) u_2(t) P(t)\bigg)Z_2(t) \\&= (u_2(t) - u_1(t))\frac{P(t)}{Q_2(t)}(b(t) - \mu a_0(t) +\la m_0(t) P(t)).
\end{aligned}
\end{equation*}

Since $b(t)-\mu a_0(t)\geq0$, we have $Z_i>0$ for $i=1,2$. We then prove the claim.

Then, by \eqref{LHF}, we can obtain
\begin{equation*}
\begin{aligned}
\sigma_1 &= \frac{1}{T}\int_0^T u_1(t)(\la m_0(t) Q_1(t) - \mu a_0(t))\,dt= \frac{1}{T}\int_0^T \la m_0(t) u_1(t)(Q_1(t) - P(t))\,dt > 0,\\
\sigma_2 &= \frac{1}{T}\int_0^T u_2(t)(\la m_0(t) Q_2(t) - \mu a_0(t))\,dt= \frac{1}{T}\int_0^T \la m_0(t) u_2(t)(Q_2(t) - P(t))\,dt < 0,
\end{aligned}
\end{equation*}
where \eqref{CX} and $Q_1(t)>P(t)>Q_2(t)$ are used. Note that $\rho_i=e^{T\sigma_i}$. Denote the other Floquet multiplier by $\widehat\rho_i$. Then,
$\widehat\rho_i=\frac{\det\Psi_i(T)}{\rho_i}>0$. Moreover, $\rho_1>1$ and $0<\widehat\rho_1
=\frac{\det\Psi_1(T)}{\rho_1}<1$, while 
$0<\widehat\rho_2<\rho_2<1$. Consequently, $(u_1,w_1)$ is unstable. In contrast, $(u_2,w_2)$ is locally exponentially asymptotically stable.

{\bf \underline{Step 2}}: To prove part 1.

Suppose that three distinct positive $T$-periodic solutions exist. By their strict ordering (see Proposition \ref{Proorder}), they can be labeled so that $u_1(t)<u_2(t)<u_3(t)$ and $w_1(t)>w_2(t)>w_3(t)$
for every $t\in\R$. Applying the preceding result to the pair $(u_1,w_1)$, $(u_2,w_2)$, we obtain $\sigma_2<0$. However, applying the same result to the pair $(u_2,w_2)$, $(u_3,w_3)$ yields $\sigma_2>0$, a contradiction. Therefore, the system admits at most two distinct positive $T$-periodic solutions.

{\bf \underline{Step 3}}: To prove part 3.

Let $(u^0(t), w^0(t))$ be the positive periodic solution of system \eqref{2.1} when $0<\la<\la_0$.
In this case, by Theorem \ref{3.1a}, $(0,\theta_{[h,g]}(t))$ is unstable. Then, by \eqref{LZX},
\begin{equation*}
\Delta(\lambda):= \dfrac{1}{T}\int_0^T\bigg(r(t)-\lambda m_0(t)\theta_{[h,g]}(t)\bigg)dt>0.
\end{equation*}

By the first equation of \eqref{2.1}, we have
\begin{equation}\label{hd-1}
\dfrac{1}{u^0}\dfrac{du^0}{dt}=r(t)-\lambda m_0(t)w^0(t)-\mu a_0(t)u^0(t).
\end{equation}

Integrating two sides of \eqref{hd-1} over $(0,T)$, we have
\begin{equation}\label{hd-2}
\int_0^T(r(t)-\lambda m_0(t)w^0(t))dt=\int_0^T\mu a_0(t)u^0(t)dt.
\end{equation}

Then, we have
\begin{equation*}
\begin{aligned}
  \Delta(\lambda)&= \dfrac{1}{T}\int_0^T\bigg(r(t)-\lambda m_0(t)\theta_{[h,g]}(t)\bigg)dt\\
  &=\dfrac{1}{T}\int_0^T\mu a_0(t)u^0(t)dt+ \dfrac{1}{T}\int_0^T\lambda m_0(t)\bigg(w^0(t)-\theta_{[h,g]}(t)\bigg)dt\\
  &=\dfrac{1}{T}\int_0^Tu^0(t)\bigg(\mu a_0(t)-\la m_0(t)P_0(t)\bigg)dt,
\end{aligned}
\end{equation*}
where
\begin{equation*}
P_0(t):=\dfrac{\theta_{[h,g]}(t)-w^0(t)}{u^0(t)} > 0.
\end{equation*}

As in Step 1, we define $Q_i$ to be $Q_0$ when $(u_i(t), w_i(t))$ is replaced by $(u^0(t), w^0(t))$. Then, a direct calculation shows that
\begin{equation*}
\dfrac{d}{dt}\left(\frac{P_0}{Q_0}-1\right)+ \left(\frac{bw^0}{Q_0}+\la m_0u^0P_0\right)\left(\frac{P_0}{Q_0}-1\right)
\equiv u^0\frac{P_0}{Q_0}\big(b-\mu a_0+\la m_0P_0\big)>0,
\end{equation*}
which implies that $P_0(t)>Q_0(t)$ for all $t$ since $b-\mu a_0\geq0$.

Then, similar to \eqref{LHF}, we can define $\sigma_0$, which is given by 
\begin{equation*}
\begin{aligned}
\sigma_0:&=\frac{1}{T}\int_0^T u^0(t)(\la m_0(t)Q_0(t) -\mu a_0(t))\,dt=-\Delta(\la)+\frac{1}{T}\int_0^T \la u^0(t)m_0(t)(Q_0(t)-P_0(t))\,dt<0,
\end{aligned}
\end{equation*}
so that $\rho_0=e^{T\sigma_0}
<e^{-T\Delta(\lambda)}<1$. Thus, $(u^0(t), w^0(t))$ is locally exponentially asymptotically stable.

Suppose otherwise that two distinct positive $T$-periodic solutions exist. By their strict ordering, they can be labeled so that $ u_1(t)<u_2(t)$ and $w_1(t)>w_2(t)$ for every $t\in\R$. The preceding comparison argument yields $\sigma_1>0$ and $\sigma_2<0$. This is impossible since $\sigma_1<0$. Therefore, system \eqref{2.1} admits a unique positive $T$-periodic solution.
\end{proof}

The next example shows that the upper bounds of the multiplicity of the positive periodic solutions are sharp:
\begin{example}[Explicit bifurcation branches]
\label{ex:explicit-periodic-branches}
Take $T=2\pi$ and $\mu=\tfrac14$, and let $\lambda>0$ vary.
Set
\begin{equation*}
m_0(t)=1+\tfrac12\cos t,\qquad
a_0(t)=1+\tfrac12\sin t,\qquad
\beta(t)=2+\tfrac12\sin(2t),
\end{equation*}
and define
\begin{equation*}
\begin{aligned}
b(t)&=\beta(t)a_0(t),
r(t)=\tfrac54-\frac{a_0'(t)}{a_0(t)},
g(t)=2\beta(t)+\frac{m_0'(t)}{m_0(t)},
h(t)=\frac{3\beta(t)}{m_0(t)}.
\end{aligned}
\end{equation*}

Then, $(m_0)_{\mathrm{avg}}=(a_0)_{\mathrm{avg}}
=1$.
All coefficients are smooth, positive, and $T$-periodic, with
\begin{equation*}
r(t)\ge\tfrac14,\;g(t)\ge2,\;
b(t)\ge\tfrac32a_0(t)>\mu a_0(t).
\end{equation*}

The transformation $U=a_0(t)u$, $W=m_0(t)w$ converts
system~\eqref{2.1} into
\begin{equation}\label{eq:explicit-transformed-system}
U'=U\bigl(\tfrac54-\lambda W-\tfrac14U\bigr),\;
W'=\beta(t)\bigl(3-(2+U)W\bigr).
\end{equation}

In particular,
\begin{equation*}
\theta_{[h,g]}(t)=\frac{3}{2m_0(t)},\;
\lambda_0=\frac56.
\end{equation*}

The functions in \eqref{n1} are
$\phi_0(t)=1/a_0(t)$ and $\psi_0(t)=-3/[4m_0(t)]$.
Hence \eqref{mu0} gives
$\mu_0=\frac58>\mu=\frac14$.
Positive constant solutions of \eqref{eq:explicit-transformed-system}
satisfy
\begin{equation*}
W=\frac{3}{2+U},\; U^2-3U+12\lambda-10=0,
\end{equation*}
indicating that $U_\pm(\lambda):=\frac{3\pm\sqrt{49-48\lambda}}{2},
W_\pm(\lambda):=\frac{3}{2+U_\pm(\lambda)}$. Therefore, the original system has the following explicit branches
\begin{equation}\label{eq:explicit-periodic-branches}
\begin{aligned}
u_\pm(t;\lambda)&:=\frac{U_\pm(\lambda)}{a_0(t)},&
w_\pm(t;\lambda)&:=\frac{W_\pm(\lambda)}{m_0(t)}.
\end{aligned}
\end{equation}

The positive $\lq\lq+$\rq\rq branch is defined for $0<\lambda\le49/48$,
and the positive \lq\lq$-$\rq\rq branch for $5/6<\lambda\le49/48$.
Both components are nonconstant in $t$.
At $\lambda=5/6$, the \lq\lq$-$\rq\rq branch reaches the semitrivial state,
whereas the $\lq\lq+$\rq\rq branch remains positive.

To identify the existence threshold, let $(U,W)$ be any positive
$T$-periodic solution of \eqref{eq:explicit-transformed-system}.
Evaluation of the second equation at a minimum of $W$ gives
$W_{\min}\ge3/(2+U_{\max})$.
At a maximum point $t_0$ of $U$, we therefore have
\begin{equation*}
\frac{5-U_{\max}}4
=\lambda W(t_0)
\ge\frac{3\lambda}{2+U_{\max}},
\end{equation*}
and consequently
\begin{equation*}
\lambda\le
\frac{(5-U_{\max})(2+U_{\max})}{12}
=\frac{49}{48}-\frac{(U_{\max}-3/2)^2}{12}
\le\frac{49}{48}.
\end{equation*}

Since the explicit branches attain this bound, it follows that $\lambda_*=\frac{49}{48}>\lambda_0=\frac56$.
Their common endpoint is
\begin{equation*}
u_*(t)=\frac{3}{2a_0(t)},\;
w_*(t)=\frac{6}{7m_0(t)}.
\end{equation*}

It is the nondegenerate saddle-node of Lemma~\ref{le:saddle}.
Indeed, the explicit parametrization
\begin{equation*}
\lambda(U)=\frac{49}{48}-\frac{(U-3/2)^2}{12},
\;
\lambda'(3/2)=0,\; \lambda''(3/2)=-\frac16
\end{equation*}
exhibits the leftward fold.

By Theorem~\ref{thmUni} and
Corollary~\ref{cor:lambda0-dynamics}, these branches exhaust
the positive $T$-periodic solutions. Their number is
\begin{equation*}
\begin{cases}
1,&0<\lambda\le5/6,\;\text{or}\;\lambda=49/48,\\
2,&5/6<\lambda<49/48,\\
0,&\lambda>49/48.
\end{cases}
\end{equation*}

The upper branch is locally asymptotically stable for
$0<\lambda<\lambda_*$, whereas the lower branch is a hyperbolic
saddle for $\lambda_0<\lambda<\lambda_*$.
The semitrivial state is locally exponentially stable for
$\lambda>\lambda_0$ and unstable for $0<\lambda\le\lambda_0$.
Thus $(5/6,49/48)$ is the bistable interval.

At $\lambda=1$, the two solutions reduce to
\begin{equation*}
(u_-(t;1),w_-(t;1))
=\left(\frac1{a_0(t)},\frac1{m_0(t)}\right),\;
(u_+(t;1),w_+(t;1))
=\left(\frac2{a_0(t)},\frac3{4m_0(t)}\right),
\end{equation*}
recovering the original example and attaining the multiplicity
bound in Lemma~\ref{le3.6}.
\end{example}

\begin{lemma}\label{le:saddle}
Suppose that $b(t)\ge\mu a_0(t)$ for every $t\in[0,T]$. Then, the following conclusions hold true:
\begin{enumerate}
    \item If $\lambda_*>\lambda_0$, then system~\eqref{2.1} has a unique
positive $T$-periodic solution at $\lambda=\lambda_*$, denoted by
$(u_*,w_*)$. Moreover, $(\lambda_*,u_*,w_*)$ is a non-degenerate
saddle-node with respect to $\lambda$, and its local solution
branch bends toward smaller values of $\lambda$ than $\la_*$.
\item Suppose that there exists a $\bar\lambda\in(0,\la_*)$ such that at $\la=\bar\la$, system \eqref{2.1} has a positive periodic solution, denoted by $(\overline u,\overline w)$, and that the linearized system of \eqref{2.1} evaluated at $(\overline\lambda,\bar u,\overline w)$ has Floquet multiplier $1$. Then, $(\overline\lambda,\overline u,\overline w)$ is a non-degenerate saddle-node point
with respect to $\lambda$, and its local solution branch bends
toward smaller values of $\lambda$.
In particular, there exist $\delta>0$ and a neighborhood
$\mathcal U$ of $(\overline u,\overline w)$ in $X^2$ such that
system~\eqref{2.1} has no positive $T$-periodic solution in
$\mathcal U$ whenever
$\overline\lambda<\lambda<\overline\lambda+\delta$.
\end{enumerate} 
\end{lemma}

\begin{proof}
1.
{\bf \underline{Step 1}}: The existence of unique positive $T$-periodic solution.

Recall that $\lambda_*<\infty$.
By the definition of $\lambda_*$, there exists a sequence $\lambda_n\in\mathcal E_\mu $, such that $\lambda_n\to\lambda_*$ with corresponding positive $T$-periodic solutions $(u_n,w_n)$. The a priori estimates give $0<u_n(t)\le M_\mu $ and $ c_\mu\le w_n(t)\le \frac{h_{\max}}{g_{\mathrm{min}}}$, where $ M_\mu$ and $ c_\mu$ are defined in \eqref{LH}. Since $\{\lambda_n\}$ is bounded, system \eqref{2.1} also provides uniform bounds for $u_n'$ and $w_n'$.
By the Arzelà–Ascoli theorem, after passing to a subsequence, we have $ u_n\to u_*$ and $ w_n\to w_*$ uniformly on $[0,T]$. System \eqref{2.1} then implies uniform convergence of the derivatives. Consequently, $(u_n,w_n)\to(u_*,w_*)$ in $ X^2$, and $ F(\lambda_*,u_*,w_*)=\mathbf0$, $ u_*\ge0$ and $ w_*\ge c_\mu>0$.
We claim that $u_*\not\equiv0$. Otherwise, the second equation of \eqref{2.1} implies that $w_*=\theta_{[h,g]}$. For each $n$, dividing the first equation of \eqref{2.1} by $u_n$ and integrating over one period yields
\begin{equation*}
0= \int_0^T r(t)\,dt -\lambda_n\int_0^T m_0(t)w_n(t)\,dt -\mu\int_0^T a_0(t)u_n(t)\,dt. 
\end{equation*}

Passing to the limit gives $\int_0^T r(t)\,dt = \lambda_*\int_0^T m_0(t)\theta_{[h,g]}(t)\,dt $ and hence $\lambda_*=\lambda_0$, contrary to the assumption.
Thus, $u_*\not\equiv0$. The integrating factor formula for the first equation of \eqref{2.1} shows that $u_*$ is nowhere zero. Since $u_*\ge0$, it follows that $ u_*(t)>0$ for every $ t\in\R $.
Therefore, $(u_*,w_*)$ is a positive $T$-periodic solution at $\lambda=\lambda_*$.

We next prove uniqueness.
Suppose otherwise that there are two distinct positive $T$-periodic solutions $(u_1,w_1)$ and $(u_2,w_2)$ at $\lambda=\lambda_*$. By their strict ordering, they can be labeled so that $ u_1(t)<u_2(t)$ for every $ t\in\R $. The preceding stability comparison gives $\sigma_1>0$ and $\sigma_2<0$. In particular, all Floquet multipliers associated with $(u_2,w_2)$ lie strictly inside the unit disk. Thus, $1$ is not a Floquet multiplier of this solution. Set $L_2:=D_{(u,w)}F(\lambda_*,u_2,w_2): X^2\longrightarrow Y^2$. An element $(\phi,\psi)\in\ker L_2$ is a $T$-periodic solution of the variational system along $(u_2,w_2)$. A linear periodic system admits a nonzero $T$-periodic solution if and only if its monodromy matrix has the eigenvalue $1$. Therefore, $\ker L_2=\{\mathbf0\}$. By the Fredholm property established earlier, $L_2$ is a Fredholm operator of index zero. Hence $\operatorname{codim}\operatorname{Ran}L_2 =\dim\ker L_2=0$. Consequently, $L_2:X^2\to Y^2$ is an isomorphism.
The implicit function theorem therefore provides an $\varepsilon>0$ and a $C^1$ mapping $\lambda\longmapsto \bigl(\widetilde u(\lambda),\widetilde w(\lambda)\bigr) \in X^2$ with $|\lambda-\lambda_*|<\varepsilon$ such that $ F\bigl(\lambda,\widetilde u(\lambda), \widetilde w(\lambda)\bigr)=\mathbf0$, $\widetilde u(\lambda_*)=u_2$, and $\widetilde w(\lambda_*)=w_2$. Since $u_2,w_2$ are strictly positive continuous periodic functions, we have $(u_2)_{\mathrm{min}}>0$ and $(w_2)_{\mathrm{min}}>0$. By continuity of the solution branch in $X^2$, after reducing $\varepsilon$ if necessary, we obtain $\widetilde u(\lambda)(t)>0$ and $\widetilde w(\lambda)(t)>0$ for every $|\lambda-\lambda_*|<\varepsilon$ and every $t\in\R$.
In particular, the system admits a positive $T$-periodic solution whenever $\lambda_*<\lambda<\lambda_*+\varepsilon $, contradicting $\lambda_*=\sup\mathcal E_\mu $. Therefore, system \eqref{2.1} admits at most one positive $T$-periodic solution at $\lambda=\lambda_*$. Together with the existence established above, the uniqueness of the positive $T$-periodic solution is proved. 

{\bf \underline{Step 2}}: The nondegeneracy of the saddle-node bifurcation.

To write the linearized
system in cooperative form, we introduce $\phi(t):=\xi(t),
\;
\psi(t):=-\eta(t)$. Then, the transformed variational system evaluated at $(u_*(t), w_*(t))$ is given by
\begin{equation}\label{WJJ*}
\dfrac{d}{dt}\begin{pmatrix} \phi \\ \psi \end{pmatrix}
= B_*(t)\begin{pmatrix} \phi \\ \psi \end{pmatrix},
\end{equation}
where $B_*(t)$ is defined by replacing $(u_i(t), w_i(t))$ by $(u_*(t), w_*(t))$ in $B_i(t)$ in \eqref{WJJ}. Let $\Psi_*(t)$ be the fundamental solution matrix of \eqref{WJJ*} satisfying $\Psi_*(0)=I$.

Rewrite system \eqref{2.1} in the following abstract form
\begin{equation}\label{YQC}
\begin{cases}
\begin{aligned}
 &\dfrac{dX}{dt}=f(t,X,\lambda),\;t>0,\\
 &X(0)=X_0\in(0,\infty)\times(-\infty,0),
\end{aligned}
\end{cases}
\end{equation}
where $X_0:=(u(0),-w(0))^\mathsf{T}$, $X(t):=(u(t),-w(t))^\mathsf{T}$, and for $X=(X_1,X_2)^\mathsf{T}$,
\begin{equation*}
f(t,X,\lambda):=
\begin{pmatrix}
X_1\bigl(r(t)+\lambda m_0(t)X_2\bigr)-\mu a_0(t)X_1^2\\
-h(t)-g(t)X_2-b(t)X_1X_2
\end{pmatrix}.
\end{equation*}

Denote the corresponding solution of \eqref{YQC} by $X(t;X_0,\lambda)$. Define the Poincare map of \eqref{YQC} by $P(\la, X_0):=X(T; X_0, \la)$.

Since $X_*(t)=\begin{pmatrix}u_*(t)\\-w_*(t)\end{pmatrix}$ is the $T$-periodic solution of \eqref{YQC}, we have $X_{*,0}:=X_*(0)=X_*(T)$. Thus, $P(\la_*, X_{*,0})=X_{*,0}$. Then, $X_{*,0}$ is a fixed point of $P(\la_*, X_0)$ in $(0,\infty)\times(-\infty,0)$.

Define $G(\la, X_0):=P(\la, X_0)-X_0$,
where $\la\in(\la_0,+\infty)$ and $X_0\in(0,\infty)\times(-\infty,0)$. Clearly, $G(\la_*, X_{*,0})=0$.
Let $D_{X_0}P(\la, X_0)$ and $D_{\la}P(\la, X_0)$ be the Frechet derivatives of $P(\la, X_0)$ with respect to $X_0$ and $\la$ respectively.

{\bf Claim 1}: $D_{X_0}G(\la_*, X_{*,0})=\Psi_*(T)-I$.

Proof of Claim 1. It is clear that
\begin{equation}\label{YQC-2}
\begin{cases}
\begin{aligned}
 &\dfrac{dX(t;X_0,\la)}{dt}=f(t,X(t;X_0,\la),\lambda),\;t>0,\\
 &X(0;X_0,\la)=X_0.
\end{aligned}
\end{cases}
\end{equation}

Differentiating \eqref{YQC-2} with respect to $X_0$, sending $X_0=X_{*,0}$ and $\la=\la_*$, one has
\begin{equation}\label{YQC-4}
\begin{cases}
\begin{aligned}
 &\dfrac{d}{dt}\bigg(D_{X_0}X(t;X_{*,0},\la_*)\bigg)=D_Xf(t,X(t;X_{*,0},\la_*),\lambda_*)\bigg(D_{X_0}X(t;X_{*,0},\la_*)\bigg),\;t>0,\\
 &D_{X_0}X(0;X_{*,0},\la_*)=I.
\end{aligned}
\end{cases}
\end{equation}

Since $X(t;X_{*,0},\la_*)=X_*(t)$, \eqref{YQC-4} is equivalent to 
\begin{equation}\label{YQC-5}
\begin{cases}
\begin{aligned}
 &\dfrac{d}{dt}\bigg(D_{X_0}X(t;X_{*,0},\la_*)\bigg)=D_Xf(t,X_*(t),\lambda_*)\bigg(D_{X_0}X(t;X_{*,0},\la_*)\bigg),\;t>0,\\
 &D_{X_0}X(0;X_{*,0},\la_*)=I.
\end{aligned}
\end{cases}
\end{equation}

This suggests that $D_{X_0}X(t;X_{*,0},\la_*)$ is the solution matrix of 
\begin{equation}\label{YQC-6}
\begin{cases}
\begin{aligned}
 &\dfrac{d}{dt}Y(t)=B_*(t)Y(t),\;t>0,\\
 &Y(0)=I.
\end{aligned}
\end{cases}
\end{equation}

Since $\Psi_*(t)$ is also the solution matrix of \eqref{YQC-6}, by the uniqueness of the solution, we have $D_{X_0}X(t;X_{*,0},\la_*)\equiv \Psi_*(t)$ for all $t>0$. Thus, $D_{X_0}P(\la_*, X_{*,0})=\Psi_*(T)$, which proves Claim 1.

{\bf Claim 2}: Zero is a simple eigenvalue of $D_{X_0}G(\la_*, X_{*,0})$.

Proof of Claim 2. Set $M_*:=D_{X_0}P(\lambda_*,X_{*,0})=\Psi_*(T)$.
Suppose that $M_*-I$ is invertible. Applying the implicit function theorem to $G(\lambda,X_0)=P(\lambda,X_0)-X_0$
yields a local branch of fixed points defined for $\lambda$ on both sides of
$\lambda_*$. Since $X_{*,0}$ lies in the interior of $(0,\infty)\times(-\infty,0)$,
these fixed points remain in this region for $\lambda$ sufficiently close to
$\lambda_*$, and the corresponding periodic solutions in the original
variables remain strictly positive. Consequently, positive $T$-periodic
solutions exist for some $\lambda>\lambda_*$, contradicting the definition
of $\lambda_*$. Therefore, $\det(M_*-I)=0$ so that $1$ is an eigenvalue of $M_*$.

On the other hand, the previously established determinant formula gives
\begin{equation*}
d_*:=\det M_*
=
\exp\left(
-\int_0^T
\bigl[\mu a_0(t)u_*(t)+g(t)+b(t)u_*(t)\bigr]\,dt
\right)\in(0,1).
\end{equation*}

Since $M_*$ is a $2\times2$ matrix, its two eigenvalues are $1$ and $d_*\in(0,1)$.
Thus, $1$ is an algebraically simple eigenvalue and is the principal Floquet
multiplier. Consequently, $\sigma_*=0$ and the eigenvalues of $D_{X_0}G(\lambda_*,X_{*,0})$ are $0,d_*-1$.
In particular, $0$ is an algebraically simple eigenvalue of
$D_{X_0}G(\lambda_*,X_{*,0})$.

{\bf Claim 3}: $\operatorname{Ran}\;(D_{X_0}G(\la_*, X_{*,0}))=\{y\in\R^2: v_{\mathrm L}^{\mathsf T} y=0\}$, where $v_{\mathrm L}\gg0$ is a left eigenvector of $D_{X_0}P(\la_*, X_{*,0})$ corresponding to the eigenvalue $1$. That is., $v_{\mathrm L}^{\mathsf T} D_{X_0}P(\la_*, X_{*,0})=v_{\mathrm L}^{\mathsf T}$.

Proof of Claim 3. We first show that $\operatorname{Ran}\;(D_{X_0}G(\la_*, X_{*,0}))\subseteq\{y\in\R^2: v_{\mathrm L}^{\mathsf T} y=0\}$. Indeed, for any $y\in \operatorname{Ran}\;(D_{X_0}G(\la_*, X_{*,0}))$, there exists an $x\in\R^2$, such that $y=D_{X_0}G(\la_*, X_{*,0})x$. Then, 
\begin{equation*}
v_{\mathrm L}^{\mathsf T} y=v_{\mathrm L}^{\mathsf T} D_{X_0}G(\la_*, X_{*,0})x=v_{\mathrm L}^{\mathsf T}(D_{X_0}P(\la_*, X_{*,0})-I)x=v_{\mathrm L}^{\mathsf T} D_{X_0}P(\la_*, X_{*,0})x-v_{\mathrm L}^{\mathsf T} x=0,
\end{equation*}
implying that $y\in \{y\in\R^2: v_{\mathrm L}^{\mathsf T} y=0\}$ so that $\operatorname{Ran}\;(D_{X_0}G(\la_*, X_{*,0}))\subseteq\{y\in\R^2: v_{\mathrm L}^{\mathsf T} y=0\}$.

On the other hand, by Claim 2 and the rank--nullity theorem,
\begin{equation*}
\dim\operatorname{Ran}(D_{X_0}G(\la_*,X_{*,0}))
=1
=\dim\{y\in\R^2:v_{\mathrm L}^{\mathsf T} y=0\}.
\end{equation*}
This together with the above inclusion proves Claim 3.

{\bf Claim 4}: $D_\la G(\la_*, X_{*,0})\notin \operatorname{Ran}\;(D_{X_0}G(\la_*, X_{*,0}))$.

Proof of Claim 4. Differentiating two sides of \eqref{YQC} with respect to $\la$, sending $X_0=X_{*,0}$ and $\la=\la_*$, we have
\begin{equation}\label{YQC-8}
\begin{cases}
\begin{aligned}
 &\dfrac{d}{dt}\bigg(D_\la X(t;X_{*,0},\la_*)\bigg)=B_*(t)\bigg(D_\la X(t;X_{*,0},\la_*)\bigg)+D_\la f(t,X_*(t),\lambda_*) ,\;t>0,\\
 &D_\la X(0;X_{*,0},\la_*)=0.
\end{aligned}
\end{cases}
\end{equation}

Then, by variation of constants formula and sending $t=T$, we have
\begin{equation*}
\begin{split}
D_\la P(\la_*, X_{*,0})=&D_\la X(T;X_{*,0},\la_*)=\int_0^T\Psi_*(T)\Psi_*^{-1}(s)D_\la f(s, X_*(s),\la_*)ds\\
=&\int_0^T\Phi_*(T,s)D_\la f(s, X_*(s),\la_*)ds,
\end{split}
\end{equation*}
where $\Phi_*(T,s):=\Psi_*(T)\Psi_*^{-1}(s)$ for $0<s<T$. Since \eqref{WJJ*} is strongly cooperative, all entries of $\Phi_*(T,s)$ are strictly positive. Moreover, since $
D_\la f(s, X_*(s),\la_*)=(
-m_0(s)u_*(s)w_*(s),
0)^{\mathsf T}$, we have $D_\la P(\la_*, X_{*,0})<0$. Remember that $v_{\mathrm L}$ is the left eigenvector of $D_{X_0}P(\la_*, X_{*,0})$ such that all its components are positive. Then, $v_{\mathrm L}^{\mathsf T} D_\la P(\la_*, X_{*,0})<0$. Therefore, $D_\la G(\la_*, X_{*,0})\notin \operatorname{Ran}\;(D_{X_0}G(\la_*, X_{*,0}))$. This proves Claim 4. Then, $\operatorname{codim\;Ran}\;(D_{X_0}G(\la_*, X_{*,0}))=1$.

Then, since $G$ is $C^2$, the implicit function theorem and Claims 2--4 imply that the solutions of $G(\la, X_0)=0$ near $(\la_*, X_{*,0})$ form a $C^2$ curve $(\la(s), X_0(s))$, with 
\begin{equation*}
X_0(s)=(
u_*(0),-w_*(0))^{\mathsf T}+s(
c_0,
d_0)^{\mathsf T}+
(
z_1(s),
z_2(s)
)^{\mathsf T},
\end{equation*}
where $(c_0,d_0)^{\mathsf T}\gg0$ spans the kernel, $z_1(s)$ and $z_2(s)$ are twice continuously differentiable functions near $s=0$, and $\la(0)=\la_*$, $z_1(0)=z_2(0)=z_1'(0)=z_2'(0)=0$ and $(z_1(s), z_2(s))^{\mathsf T}\in Z$, where $Z$ is the complementary space of the kernel of $D_{X_0}G(\la_*, X_{*,0})$.

{\bf Claim 5}: $\la'(0)=0$ and $\la''(0)<0$. 

Proof of Claim 5. Since $G(\la(s), X_0(s))=0$, we have 
\begin{equation}\label{ZHDL-2}
\begin{split}
D_\lambda G(\lambda(s),X_0(s))\lambda'(s) + D_{X_0}G(\lambda(s),X_0(s))X_0'(s) =0. 
\end{split}
\end{equation}

Sending $s=0$ in \eqref{ZHDL-2}, we have 
\begin{equation}\label{ZHDL-3}
\begin{split}
D_\lambda G(\lambda_*,X_{*,0})\lambda'(0) + D_{X_0}G(\lambda_*,X_{*,0})\begin{pmatrix}
c_0\\
d_0
\end{pmatrix} =0. 
\end{split}
\end{equation}

Since $D_{X_0}G(\lambda_*,X_{*,0})\begin{pmatrix}
c_0\\
d_0
\end{pmatrix}=\begin{pmatrix}
0\\
0
\end{pmatrix}$, $D_\lambda G(\lambda_*,X_{*,0})\neq0$, by Claim 4, we have $\la'(0)=0$.

Differentiating \eqref{ZHDL-2} with respect to $s$, sending $s=0$, and using $\la'(0)=0$, we have
\begin{equation} \label{ZHDL-5}
\begin{aligned} 
& D_\lambda G(\lambda_*,X_{*,0})\,\lambda''(0)+ D_{X_0X_0}G(\lambda_*,X_{*,0})[v,v] + D_{X_0}G(\lambda_*,X_{*,0})\,X_0''(0)=0,
\end{aligned} 
\end{equation}
where $v:=(c_0,d_0)^{\mathsf T}$ satisfies $v_{\mathrm L}^{\mathsf T} v=1$. 

Multiplying \eqref{ZHDL-5} by the left eigenvector $v_{\mathrm L}^{\mathsf T}$ of $D_{X_0}P(\lambda_*,X_{*,0})$, we can obtain
\begin{equation} \label{ZHDL-6}
\begin{aligned} 
& v_{\mathrm L}^{\mathsf T} D_\lambda G(\lambda_*,X_{*,0})\,\lambda''(0)+ v_{\mathrm L}^{\mathsf T} D_{X_0X_0}G(\lambda_*,X_{*,0})[v,v]=0.
\end{aligned} 
\end{equation}

Therefore,
\begin{equation} \label{ZHDL-7}
\begin{aligned} 
& \lambda''(0)=-\dfrac{v_{\mathrm L}^{\mathsf T} D_{X_0X_0}G(\lambda_*,X_{*,0})[v,v]}{v_{\mathrm L}^{\mathsf T} D_\lambda G(\lambda_*,X_{*,0})}=-\dfrac{v_{\mathrm L}^{\mathsf T} D_{X_0X_0}P(\lambda_*,X_{*,0})[v,v]}{v_{\mathrm L}^{\mathsf T} D_\lambda P(\lambda_*,X_{*,0})}.
\end{aligned} 
\end{equation}

Along the branch of periodic solutions, define $M(s) := D_{X_0}P(\lambda(s),X_0(s))$. Let $\rho(s)$ denote the principal Floquet multiplier of $M(s)$, and let $e(s)$ be a corresponding right eigenvector satisfying $M(s)e(s)=\rho(s)e(s)$. At $s=0$, we have $M(0)=D_{X_0}P(\lambda_*,X_{*,0}), \;\rho(0)=1, \; e(0)=v$.

The left eigenvector satisfies
$v_{\mathrm L}^{\mathsf T} M(0)=v_{\mathrm L}^{\mathsf T}$.
Differentiating $M(s)e(s)=\rho(s)e(s)$ with respect to $s$, setting $s=0$, multiplying by $v_{\mathrm L}^{\mathsf T}$ and using
$v_{\mathrm L}^{\mathsf T} M(0)=v_{\mathrm L}^{\mathsf T}$, we can obtain
\begin{equation*}
v_{\mathrm L}^{\mathsf T} M'(0)v = \rho'(0)v_{\mathrm L}^{\mathsf T} v=\rho'(0). 
\end{equation*}

By $M(s) = D_{X_0}P(\lambda(s),X_0(s))$, we have $M'(0) = D_{\lambda X_0}^2P\,\lambda'(0) + D_{X_0X_0}^2P[X_0'(0),\,\cdot\,]$.

Since $\lambda'(0)=0, X_0'(0)=v$, 
we obtain $M'(0) = D_{X_0X_0}^2P[v,\,\cdot\,]$.
Applying this operator to $v$ yields $M'(0)v = D_{X_0X_0}P[v,v]$. Thus, $\rho'(0) = v_{\mathrm L}^{\mathsf T} D_{X_0X_0}P(\lambda_*,X_{*,0})[v,v]$.

Let $\sigma(s)$ denote the corresponding principal Floquet exponent.
Then $\rho(s)=e^{T\sigma(s)}$ and $\sigma(0)=0$, so that
\begin{equation*}
v_{\mathrm L}^\mathsf{T} D_{X_0X_0}^2P(\lambda_*,X_{*,0})[v,v]
=\rho'(0)=T\sigma'(0).
\end{equation*}

To determine the sign of $\sigma'(0)$, let
$(u(t;s),w(t;s))$ denote the corresponding periodic solution
in the original variables, and let
$(\phi(t;s),\psi(t;s))\gg0$ be a smoothly chosen
$T$-periodic Floquet eigenfunction of its cooperative
linearization.
Write $\phi(t)=\phi(t;0)$ and $\psi(t)=\psi(t;0)$,
with $(\phi(0),\psi(0))^{\mathsf T}=v$.
Since $\lambda'(0)=0$, uniqueness for the variational
equation gives $\partial_su(t;s)|_{s=0}=\phi(t)$ and $\partial_sw(t;s)|_{s=0}=-\psi(t)$.
Set $Q(t;s)=\psi(t;s)/\phi(t;s)$. The Floquet equations give
\begin{equation}\label{eq:fold-riccati}
\begin{aligned}
\partial_tQ(t;s)
={}&b(t)w(t;s)-\bigl[r(t)+g(t)-\lambda(s)m_0(t)w(t;s)
 +(b(t)-2\mu a_0(t))u(t;s)\bigr]Q(t;s)\\
&-\lambda(s)m_0(t)u(t;s)Q(t;s)^2.
\end{aligned}
\end{equation}

Let $Q(t)=Q(t;0)$, $R(t)=\left.\partial_sQ(t;s)\right|_{s=0}$ and $H(t)=R(t)/Q(t)$. Differentiating \eqref{eq:fold-riccati} at $s=0$ yields
\begin{equation}\label{eq:fold-H}
\frac{dH}{dt}
+\left(\frac{b(t)w_*(t)}{Q(t)}
       +\lambda_*m_0(t)u_*(t)Q(t)\right)H
=-2\phi(t)\bigl(b(t)-\mu a_0(t)+\lambda_*m_0(t)Q(t)\bigr).
\end{equation}

By $b(t)\ge\mu a_0(t)$, the right-hand side is strictly
negative, while the coefficient of $H$ is strictly positive.
Since $H$ is $T$-periodic, evaluating \eqref{eq:fold-H}
at a maximum of $H$ gives $H<0$, and hence $R<0$.

Integrating the logarithmic derivatives of $u(t;s)$ and
$\phi(t;s)$ over one period gives
\begin{equation*}
\sigma(s)=\frac1T\int_0^T
u(t;s)\bigl(\lambda(s)m_0(t)Q(t;s)-\mu a_0(t)\bigr)\,dt.
\end{equation*}

Moreover, the equations for $\phi$ and $u_*$ imply $\frac{d}{dt}(\phi(t)/u_*(t))
=\phi(t)\bigl(\lambda_*m_0(t)Q(t)-\mu a_0(t)\bigr)$. Therefore, by periodicity and $\lambda'(0)=0$,
\begin{equation*}
\begin{aligned}
\sigma'(0)
&=\frac1T\int_0^T
 \left[\phi(t)\bigl(\lambda_*m_0(t)Q(t)-\mu a_0(t)\bigr)
       +\lambda_*m_0(t)u_*(t)R(t)\right]\,dt\\
&=\frac1T\int_0^T\lambda_*m_0(t)u_*(t)R(t)\,dt<0.
\end{aligned}
\end{equation*}

Combining this with \eqref{ZHDL-7} and Claim 4, we obtain
$\lambda''(0)<0$.
Thus, the bifurcation around $(u_*(t),w_*(t))$ is
non-degenerate, and the local branch bends back toward
smaller values of $\lambda$. This proves part 1. 

2. Let $\overline\lambda>0$ and $(\overline u,\overline w)$ be
a positive $T$-periodic solution at $\lambda=\overline\lambda$ for which
$1$ is a Floquet multiplier. Set $\overline X_0=(\overline u(0),-\overline w(0))^\mathsf{T},
 \;
 \overline M=D_{X_0}P(\overline\lambda,\overline X_0)$.
The same definitions of $P$ and $G(\lambda,X_0)=P(\lambda,X_0)-X_0$
apply locally at $(\overline\lambda,\overline X_0)$.
By \eqref{ZHDL},
\begin{equation*}
 \det\overline M
 =
 \exp\left(
 -\int_0^T
 \bigl[\mu a_0(t)\bar u(t)+g(t)+b(t)\bar u(t)\bigr]\,dt
 \right)
 \in(0,1).
\end{equation*}

Since $1$ is an eigenvalue of $\overline M$,
the other eigenvalue is $\det\overline M\in(0,1)$.
Thus $1$ is algebraically simple and is the principal Floquet
multiplier. Let $v,v_{\mathrm L}\gg0$ be the corresponding right and left
eigenvectors, normalized by $v_{\mathrm L}^\mathsf{T} v=1$.
As in Claims~3 and~4,
\begin{equation*}
 \ker D_{X_0}G(\overline\lambda,\overline X_0)
 =\operatorname{span}\{v\},
 \;
 \operatorname{Ran}D_{X_0}G(\overline\lambda,\overline X_0)
 =\{y\in\mathbb R^2:v_{\mathrm L}^\mathsf{T} y=0\},
\end{equation*}
and
\begin{equation*}
 v_{\mathrm L}^\mathsf{T} D_\lambda G(\overline\lambda,\overline X_0)
 =
 v_{\mathrm L}^\mathsf{T} D_\lambda P(\bar\lambda,\overline X_0)<0.
\end{equation*}

Consequently,
$D_{(\lambda,X_0)}G(\overline\lambda,\overline X_0)$ has rank $2$.
The implicit function theorem therefore shows that all solutions
of $G(\lambda,X_0)=0$ sufficiently close to
$(\overline\lambda,\overline X_0)$ form a $C^2$ curve
$(\lambda(s),X_0(s))$, which can be parametrized so that $\lambda(0)=\overline\lambda,\;
 X_0(0)=\overline X_0,\;
 X_0'(0)=v,\;
 \lambda'(0)=0$.
The corresponding periodic solutions remain positive for small $|s|$.

Let $\sigma(s)$ be the principal Floquet exponent along this curve.
The calculation in Claim~5 applies with
$(\lambda_*,u_*,w_*)$ replaced by
$(\overline\lambda,\overline u,\overline w)$.
In particular, defining $Q$, $R$ and $H$ as in that calculation,
equation~\eqref{eq:fold-H} still has a strictly positive coefficient
of $H$ and a strictly negative right-hand side, since
$b(t)\ge\mu a_0(t)$ and $\overline\lambda>0$.
Hence $H<0$, so $R<0$, and
\begin{equation*}
 \sigma'(0)
 =
 \frac1T\int_0^T
 \overline\lambda m_0(t)\overline u(t)R(t)\,dt
 <0.
\end{equation*}

Using $v_{\mathrm L}^\mathsf{T} v=1$ and $\lambda'(0)=0$, the same differentiation
of the principal Floquet multiplier gives
\begin{equation*}
 v_{\mathrm L}^\mathsf{T} D_{X_0X_0}^2P(\overline\lambda,\overline X_0)[v,v]
 =T\sigma'(0)<0.
\end{equation*}
Therefore,
\begin{equation*}
 \lambda''(0)
 =
 -\frac{
 v_{\mathrm L}^\mathsf{T} D_{X_0X_0}^2P(\overline\lambda,\overline X_0)[v,v]
 }{
 v_{\mathrm L}^\mathsf{T} D_\lambda P(\overline\lambda,\overline X_0)
 }
 <0.
\end{equation*}

Thus every such positive periodic solution is a non-degenerate
saddle-node with respect to $\lambda$, and its local solution
curve bends toward smaller values of $\lambda$.
Indeed,
\begin{equation*}
 \lambda(s)
 =
 \overline\lambda+\frac12\lambda''(0)s^2+o(s^2)
 <\overline\lambda
 \;\text{for all sufficiently small }s\ne0.
\end{equation*}

Since this curve contains all nearby solutions of $G=0$,
a neighborhood of $(\overline\lambda,\overline X_0)$ contains no fixed points
of $P(\lambda,\cdot)$ with $\lambda>\overline\lambda$.
Equivalently, no positive $T$-periodic solutions sufficiently close
to $(\overline u,\overline w)$ exist on the right of this saddle-node.
\end{proof}

\begin{theorem}\label{th:3.9}
Suppose that $b(t)\ge\mu a_0(t)$ for every $t\in\R$ and that $\la_*>\la_0$ holds. Then, at $\la=\la_0$, the unique positive $T$-periodic solution $(u_2,w_2)$ is locally exponentially asymptotically stable with respect to system \eqref{2.1}.
\end{theorem}
\begin{proof}
Since $\lambda_0\in(0,\lambda_*)$, the previously established
existence result guarantees that system~\eqref{2.1} admits
at least one positive $T$-periodic solution at
$\lambda=\lambda_0$. Let $(u_2,w_2)$ be any such solution.

By subtracting the equation for $w_2$ from that for $\theta_{[h,g]}$,
we obtain
\begin{equation*}
(\theta_{[h,g]}-w_2)'+g(\theta_{[h,g]}-w_2)=bu_2w_2>0.
\end{equation*}

It is well-known that for every $t\in\R$, $0<w_2(t)<\theta_{[h,g]}(t)$.
Consequently, $P(t):=\frac{\theta_{[h,g]}(t)-w_2(t)}{u_2(t)}$
is a strictly positive $T$-periodic function.
By the definition of $\lambda_0$, we have
\begin{equation*}
\int_0^T
\bigl(r(t)-\lambda_0m_0(t)\theta_{[h,g]}(t)\bigr)\,dt=0.
\end{equation*}

On the other hand, dividing the equation for $u_2$ by
$u_2$ and integrating over one period yields
\begin{equation*}
\int_0^T
\bigl(r(t)-\lambda_0m_0(t)w_2(t)
-\mu a_0(t)u_2(t)\bigr)\,dt=0.
\end{equation*}

Subtracting these identities and using
$\theta_{[h,g]}-w_2=u_2P$, we obtain $\int_0^T
u_2(t)\bigl(\lambda_0m_0(t)P(t)-\mu a_0(t)\bigr)\,dt=0$.
Let $\rho$ denote the principal Floquet multiplier
associated with $(u_2,w_2)$, and define the principal
Floquet exponent by $\sigma:=\frac{1}{T}\log\rho$. As in the preceding analysis, let $(\phi,\psi)$ be a
strictly positive Floquet solution of the cooperative
variational system associated with $\rho$, and set $Q(t):=\psi(t)(\phi(t))^{-1}>0$.
Then $Q$ is $T$-periodic, and the previously derived
integral representation gives
\begin{equation*}
\sigma
=
\frac{1}{T}\int_0^T
u_2(t)\bigl(\lambda_0m_0(t)Q(t)-\mu a_0(t)\bigr)\,dt.
\end{equation*}

Define $Z(t):=P(t)/Q(t)-1$. The ratio identity established earlier remains valid
at $\lambda=\lambda_0$ and gives
\begin{equation*}
Z'
+\left(\frac{bw_2}{Q}+\lambda_0m_0u_2P\right)Z
=
u_2\frac{P}{Q}
\bigl(b-\mu a_0+\lambda_0m_0P\bigr).
\end{equation*}

Since $b-\mu a_0\ge0$, we have $Z(t)>0$, or equivalently, $P(t)>Q(t)$ for every $t\in \R$.
Combining this strict inequality with the preceding
integral identities, we obtain
\begin{equation*}
\begin{aligned}
\sigma
&=
\frac{1}{T}\int_0^T
u_2(t)\bigl(\lambda_0m_0(t)P(t)-\mu a_0(t)\bigr)\,dt+
\frac{1}{T}\int_0^T
\lambda_0m_0(t)u_2(t)\bigl(Q(t)-P(t)\bigr)\,dt
\\
&=
\frac{1}{T}\int_0^T
\lambda_0m_0(t)u_2(t)\bigl(Q(t)-P(t)\bigr)\,dt
<0,
\end{aligned}
\end{equation*}
indicating that $\rho=e^{T\sigma}<1$. Thus,
$(u_2,w_2)$ is locally exponentially asymptotically stable.

Suppose that two distinct positive $T$-periodic solutions exist at $\lambda=\lambda_0$. By the preceding ordering and stability comparison, the solution with the smaller population component is unstable. However, the argument above shows that every positive $T$-periodic solution at $\lambda=\lambda_0$ is locally exponentially asymptotically stable. This contradiction proves uniqueness.
\end{proof}

\begin{remark}
Under the hypotheses of Theorem \ref{th:3.9}, at $\lambda=\lambda_0$, the semitrivial periodic solution
$(0,\theta_{[h,g]})$ has a Floquet multiplier equal to $1$,
whereas all Floquet multipliers of the positive periodic
solution lie strictly inside the unit disk.
Thus, the criticality of the semitrivial solution at
$\lambda_0$ does not prevent the positive periodic
solution from remaining locally exponentially
asymptotically stable.
\end{remark}

So far, by Theorem \ref{3.2a} (local bifurcation), Theorem \ref{3.3a} (the unique bifurcation point), Theorem \ref{WY-P} (global bifurcation), Proposition \ref{Proorder} (order structure), Lemma \ref{le3.6} (at most two positive periodic solutions), Lemma \ref{le:saddle} (saddle-node bifurcation) and Theorem \ref{th:3.9} (stability), we can obtain the following results:
	\begin{theorem}\label{thmUni} Suppose that for any $t\in[0,T]$, $b(t)\ge \mu a_0(t)$. Let $\mu_0$ be defined in \eqref{mu0}. Then, the following conclusions hold true $($see Figure 1$)$:
\begin{enumerate}
\item Suppose that $\mu>\mu_0$ holds. Then, when $0<\lambda<\lambda_{0}$, system \eqref{2.1} has exactly one positive $T$-periodic solution, which is locally exponentially stable, while the semi-trivial $T$-periodic solution $(0,\theta_{[h,g]}(t))$ is unstable; when $\la>\la_0$, system \eqref{2.1} has no positive $T$-periodic solution, while the semi-trivial $T$-periodic solution $(0,\theta_{[h,g]}(t))$ is locally exponentially stable.
\item Suppose that $0<\mu<\mu_0$ holds. Then, there exists a $\la_*>\la_0$, such that
\begin{enumerate}
  \item[$($1$)$.] when $0<\lambda<\lambda_{0}$, system \eqref{2.1} has exactly one positive $T$-periodic solution, which is locally exponentially stable. Meanwhile, $(0,\theta_{[h,g]}(t))$ is unstable.
  \item[$($2$)$.] when $\lambda_{0}<\lambda<\lambda_{*}$, system \eqref{2.1} has exactly two positive $T$-periodic solutions: the one with larger $u$-component is locally exponentially stable, while the other with smaller $u$-component is unstable. Meanwhile, $(0,\theta_{[h,g]}(t))$ is locally exponentially asymptotically stable.
  \item[$($3$)$.] when $\la=\la_*$, system \eqref{2.1} has exactly one positive $T$-periodic solution, which is unstable, while the semi-trivial $T$-periodic solution $(0,\theta_{[h,g]}(t))$ is locally exponentially stable. 
  \item[$($4$)$.] when $\lambda>\lambda_{*}$, system \eqref{2.1} has no positive $T$-periodic solutions, while the semi-trivial $T$-periodic solution $(0,\theta_{[h,g]}(t))$ is locally exponentially stable. 
\end{enumerate}
\end{enumerate}
	\end{theorem}

\begin{proof}
For every $0<\lambda<\lambda_0$, Theorem~\ref{WY-P}
guarantees the existence of a positive $T$-periodic solution,
while Lemma~\ref{le3.6} gives its uniqueness and local
exponential asymptotic stability.

We shall also use the following compactness observation.
Let $\lambda_n\to\overline\lambda>0$, and let $(u_n,w_n)$ be
corresponding positive $T$-periodic solutions.
The a priori estimates in \eqref{LH} give uniform bounds
for $u_n,w_n$, with $w_n\ge c_\mu>0$.
Since $\{\lambda_n\}$ is bounded, system~\eqref{2.1} also
gives uniform bounds for their derivatives.
After passing to a subsequence, $(u_n,w_n)$ converges
uniformly on $[0,T]$ to a nonnegative periodic solution
$(\overline u,\overline w)$.
The equations then imply uniform convergence of the
derivatives, so the convergence holds in $X^2$.

If $\overline u$ vanishes at some time, the first equation
implies $\overline u\equiv0$, and hence
$\bar w=\theta_{[h,g]}$.
Passing to the limit in
\begin{equation*}
 \int_0^T r(t)\,dt
 =
 \lambda_n\int_0^T m_0(t)w_n(t)\,dt
 +\mu\int_0^T a_0(t)u_n(t)\,dt
\end{equation*}
then gives $\bar\lambda=\lambda_0$.
Consequently, if $\bar\lambda\ne\lambda_0$, the limiting
periodic solution is positive.

\textup{(i)} Suppose that $\mu>\mu_0$.
Assume, to the contrary, that system~\eqref{2.1} admits
a positive $T$-periodic solution $(\widehat u,\widehat w)$
at some $\widehat\lambda\ge\lambda_0$.
By the Step~4
of the proof of Theorem~\ref{WY-P}, for every
$0<\lambda<\widehat\lambda$, there exists a positive
$T$-periodic solution
$(\widetilde u_\lambda,\widetilde w_\lambda)$ satisfying $\widetilde u_\lambda(t)\ge\widehat u(t)>0$ for $t\in[0,T]$.

On the other hand, Theorem~\ref{3.2a} provides the existence of a local branch
of positive periodic solutions $(u(\cdot;s),w(\cdot;s))$
such that, for sufficiently small $s>0$, $0<\lambda(s)<\lambda_0$, $u(\cdot;s)\longrightarrow0$ as $s\downarrow0$. 
Since $\min_{t\in[0,T]}\widehat u(t)>0$, we obtain,
for all sufficiently small $s>0$, $u(t;s)<\widehat u(t)
 \le\widetilde u_{\lambda(s)}(t)$ for $t\in[0,T]$.
Thus, $(u(\cdot;s),w(\cdot;s))$ and
$(\widetilde u_{\lambda(s)},\widetilde w_{\lambda(s)})$
are two distinct positive periodic solutions at the same
parameter $\lambda(s)<\lambda_0$.
This contradicts Lemma~\ref{le3.6}.
Therefore, no positive periodic solution exists for
$\lambda\ge\lambda_0$, and $\lambda_*=\lambda_0$.

\textup{(ii)} Suppose that $0<\mu<\mu_0$.
By Theorem~\ref{3.2a}, positive periodic solutions exist
for $\lambda>\lambda_0$ sufficiently close to $\lambda_0$.
Hence $\lambda_*>\lambda_0$.
Theorem~\ref{th:3.9} therefore applies at $\lambda=\lambda_0$
and gives the unique positive periodic solution there.
Its local exponential asymptotic stability follows from
the negative principal Floquet exponent obtained in
the proof of that theorem.
At $\lambda=\lambda_*$, Lemma~\ref{le:saddle} gives a unique
positive periodic solution and a non-degenerate saddle-node
bending toward smaller values of $\lambda$.

We first show that no positive periodic solution at a
parameter $\overline\lambda\in(\lambda_0,\lambda_*)$ has
Floquet multiplier $1$.
Suppose otherwise, and let $(\overline u,\overline w)$ be such
a solution.
It must be the only positive periodic solution at
$\overline\lambda$: if another existed, Lemma~\ref{le3.6}
would imply that both solutions are hyperbolic,
a contradiction.
By Lemma~\ref{le:saddle}, $(\overline\lambda,\overline u,\overline w)$
is a non-degenerate saddle-node bending toward smaller
values of $\lambda$.
Thus no positive periodic solutions sufficiently close
to $(\overline u,\overline w)$ exist for $\lambda>\overline\lambda$
sufficiently close to $\overline\lambda$.

Choose $\lambda_n\in(\overline\lambda,\lambda_*)$ with
$\lambda_n\downarrow\overline\lambda$.
Theorem~\ref{WY-P} provides a positive periodic solution
at each $\lambda_n$.
By the compactness observation above, a subsequence
converges in $X^2$ to a positive periodic solution
at $\overline\lambda$.
Uniqueness forces this limit to be $(\overline u,\overline w)$,
contradicting the local absence of solutions on the
right of this saddle-node.
Therefore, every positive periodic solution with
$\lambda\in(\lambda_0,\lambda_*)$ has no Floquet
multiplier $1$.

Let $\mathcal J\subset(\lambda_0,\lambda_*)$ be the set
of parameters at which system~\eqref{2.1} has two distinct
positive $T$-periodic solutions.
The non-degenerate leftward saddle-node at $\lambda_*$
gives two positive periodic solutions for
$\lambda<\lambda_*$ sufficiently close to $\lambda_*$.
Hence $\mathcal J$ is nonempty.

At every parameter in $\mathcal J$, both solutions have
no Floquet multiplier $1$.
The implicit function theorem therefore continues them
as two distinct positive periodic solutions under small
changes of $\lambda$.
Thus $\mathcal J$ is relatively open in
$(\lambda_0,\lambda_*)$.

To prove relative closedness, let $\lambda_n\in\mathcal J$
satisfy
$\lambda_n\to\bar\lambda\in(\lambda_0,\lambda_*)$.
After passing to a common subsequence, the two
corresponding positive periodic solutions converge
in $X^2$ to positive periodic solutions at $\bar\lambda$.
These two limits cannot coincide.
Indeed, their common limit would have no Floquet
multiplier $1$, and the implicit function theorem
would give local uniqueness of the periodic solution
for each nearby parameter.
This contradicts the two distinct solutions at
$\lambda_n$ converging to that limit.
Therefore the limits are distinct and
$\bar\lambda\in\mathcal J$.
Hence $\mathcal J$ is relatively closed in
$(\lambda_0,\lambda_*)$.

Since $(\lambda_0,\lambda_*)$ is connected, we conclude that $\mathcal J=(\lambda_0,\lambda_*)$.
Together with the upper bound in Lemma~\ref{le3.6},
this proves that exactly two positive periodic solutions
exist for every $\lambda\in(\lambda_0,\lambda_*)$.
By Proposition~\ref{Proorder} and Lemma~\ref{le3.6},
they can be labeled so that $u_1<u_2$ and $w_1>w_2$,
with $(u_1,w_1)$ a hyperbolic saddle and $(u_2,w_2)$
locally exponentially asymptotically stable.
For $\lambda>\lambda_*$, nonexistence follows from
Theorem~\ref{WY-P}.

It remains to justify the instability of the positive
periodic solution at $\lambda=\lambda_*$.
Using the notation in the proof of Lemma~\ref{le:saddle},
with $v_{\mathrm L}^\mathsf{T} v=1$, the restriction of
$P(\lambda_*,\cdot)$ to its one-dimensional local center
manifold has the form
$a\mapsto a+\eta a^2+o(a^2)$, where
\begin{equation*}
 \begin{aligned}
 \eta
 &=
 \frac12v_{\mathrm L}^\mathsf{T}
 D_{X_0X_0}^2P(\lambda_*,X_{*,0})[v,v]
 =\frac{T}{2}\sigma'(0)<0.
 \end{aligned}
\end{equation*}

For sufficiently small negative $a$, the iterates strictly
decrease while they remain in a sufficiently small interval
around $0$, and must eventually leave that interval.
Since the periodic solution is strictly positive,
these nearby initial points also correspond to positive
states in the original variables.
Hence this periodic solution is not Lyapunov stable.

Finally, all the asserted stability properties of the
semitrivial periodic solution for $\lambda\ne\lambda_0$
follow from Theorem~\ref{3.1a}.
\end{proof}

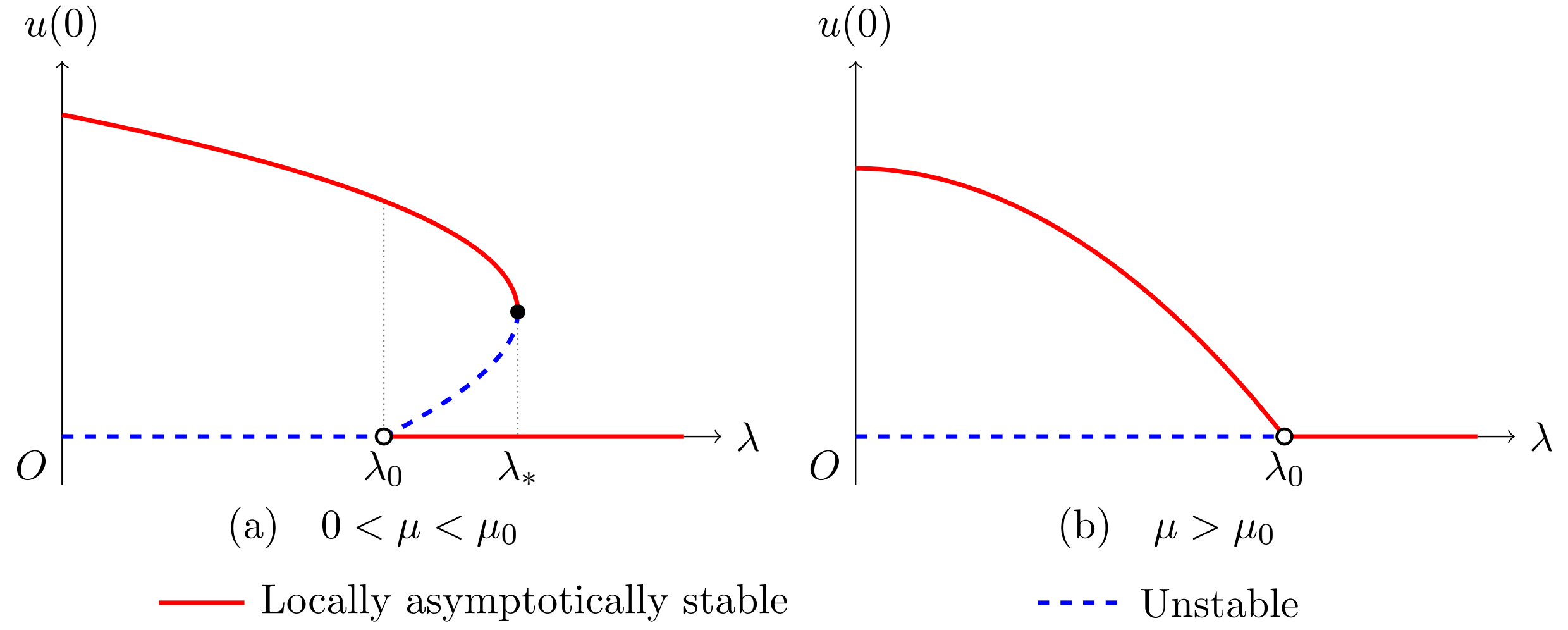
\begin{figure}[!t]
    \centering
    \resizebox{\linewidth}{!}{%
    \begin{tikzpicture}[
        stable/.style={red, very thick},
        unstable/.style={blue, very thick, dashed},
        guide/.style={gray, thin, densely dotted},
        bifpoint/.style={draw=black, fill=white, thick}
    ]
        \foreach \xoffset/\xcrit in {0/3,7.4/4}{
            \begin{scope}[shift={(\xoffset,0)}]
                \draw[->] (0,-0.45) -- (0,3.5) node[above] {$u(0)$};
                \node[below left] at (0,0) {$O$};
                \draw[unstable] (0,0) -- (\xcrit,0);
                \draw[stable] (\xcrit,0) -- (5.8,0);
                \draw[->] (5.8,0) -- (6.15,0) node[right] {$\lambda$};
                \node[below] at (\xcrit,0) {$\lambda_0$};
            \end{scope}
        }

        \coordinate (fold) at (4.2495,1.1623);
        \draw[guide] (3,0) -- (3,2.1962);
        \draw[guide] (fold) -- (4.2495,0) node[below,black] {$\lambda_*$};
        \draw[stable] (0,3)
            .. controls (3.0629,2.3874) and (4.2495,1.7749) .. (fold);
        \draw[unstable] (fold)
            .. controls (4.2495,0.7749) and (3.7749,0.3874) .. (3,0);
        \fill[black] (fold) circle (2pt);
        \draw[bifpoint] (3,0) circle (2pt);
        \node at (2.9,-0.85) {(a)\quad $0<\mu<\mu_0$};

        \begin{scope}[shift={(7.4,0)}]
            \draw[stable] (0,2.5) parabola (4,0);
            \draw[bifpoint] (4,0) circle (2pt);
            \node at (2.9,-0.85) {(b)\quad $\mu>\mu_0$};
        \end{scope}

        \draw[stable] (0.9,-1.55) -- (1.7,-1.55)
    node[right,black] {Locally asymptotically stable};
\draw[unstable] (9.1,-1.55) -- (9.9,-1.55)
    node[right,black] {Unstable};
    \end{tikzpicture}%
    }

    \caption{Schematic bifurcation diagrams for the nonnegative
    $T$-periodic solutions of the kinetic system~\eqref{2.1}
    under $b(t)\geq\mu a_0(t)$ for all $t$.
    The ordinate $u(0)$ is the population density at phase $t=0$.
    The horizontal branch represents the semitrivial periodic solution
    $(0,\theta_{[h,g]})$. An open circle marks this solution at
    $\lambda=\lambda_0$ in each panel.
    In (a), there is one positive periodic solution for
    $0<\lambda\leq\lambda_0$, two for $\lambda_0<\lambda<\lambda_*$,
    one at $\lambda=\lambda_*$, and none for $\lambda>\lambda_*$.
    In the bistable interval $(\lambda_0,\lambda_*)$, the semitrivial
    solution and the upper positive solution are locally exponentially
    stable, and the lower positive solution is a hyperbolic saddle.
    The filled dot marks the nondegenerate saddle-node, which is
    unstable in the sense of Lyapunov.
    In (b), the unique positive periodic solution is locally exponentially
    stable for $0<\lambda<\lambda_0$, and no positive periodic solution
    exists for $\lambda\geq\lambda_0$.
    At $\lambda=\lambda_0$, the semitrivial solution is unstable in (a)
    and globally asymptotically stable in (b), relative to $[0,\infty)^2$.}
    \label{Fig.1}
\end{figure}

Next, we shall show that the unique positive periodic solution, denoted by $(u^0(t), w^0(t))$, is also globally asymptotically stable. 
\begin{theorem}\label{th:3.12}
Suppose that $b(t)\ge\mu a_0(t)$ for every $t\in\mathbb R$
and that $0<\lambda<\lambda_0$.
Then the unique positive $T$-periodic solution $(u^0,w^0)$
of \eqref{2.1} is globally asymptotically stable relative to
$(0,\infty)\times[0,\infty)$.
\end{theorem}
	\begin{proof}
Clearly,
all solutions of system \eqref{2.1} with initial data in $P_X\times P_Y$ exist globally, are nonnegative
and bounded. If $u(0)>0$, then both components are strictly positive for all $t>0$.  If $u(0)=0$, then $u(t)\equiv 0$.
The non-diagonal partial derivatives of system \eqref{2.1} are (for $u,w>0$)
\begin{equation*}
\frac{\partial u'}{\partial w}
=-\lambda m_0(t)u<0,\;
\frac{\partial w'}{\partial u}
=-b(t)w<0,
\end{equation*}
indicating that it is a competitive system.  
Note that it is not cooperative in the usual sense, since the non-diagonal partial derivatives are negative.  
However, if we introduce the cone
\begin{equation*}
K=\{(\xi,\eta)\in\R^2:\xi\ge0,\ \eta\le0\},
\end{equation*}
then a new partial order can be established: 
\begin{equation*}
(u_1,w_1)\le_K(u_2,w_2)\;\text{if and only if}\; u_1\le u_2\; \text{and}\; w_1\ge w_2.
\end{equation*}

We shall use notation $\ll_K$ whenever both inequalities are strict. Let $S:\R_+^2\to\R_+^2,\; S(\xi)=\big(u(T;\xi),w(T;\xi)\big)^T$
 be the Poincar\'e map
associated with system~(3.1). 
Since system \eqref{2.1} is competitive, $S$ is continuous and
order-preserving with respect to $K$.

Note that $S(u(0),w(0))=(u(T),w(T))$. Regarding $u(T)$ and
$w(T)$ as functions of $(u(0),w(0))$ (see page~104 of \cite{Hess}),
we can write $u(T)=U(u(0),w(0))$ and $w(T)=W(u(0),w(0))$.
Then, $S(u(0),w(0))
=\bigl(U(u(0),w(0)),W(u(0),w(0))\bigr)$.

Recall from \eqref{e1} that the linearized system evaluated at
$(0,\theta_{[h,g]}(t))$ is given by
\begin{equation}\label{eq:39-linearization}
\frac{d}{dt}
\begin{pmatrix}\varphi\\ \psi\end{pmatrix}
=
\begin{pmatrix}
r(t)-\lambda m_0(t)\theta_{[h,g]}(t) & 0\\
-b(t)\theta_{[h,g]}(t) & -g(t)
\end{pmatrix}
\begin{pmatrix}\varphi\\ \psi\end{pmatrix}.
\end{equation}

Define
\begin{align*}
X&:=
\begin{pmatrix}
D_1U(0,\theta_{[h,g]}(0)) & D_2U(0,\theta_{[h,g]}(0))\\
D_1W(0,\theta_{[h,g]}(0)) & D_2W(0,\theta_{[h,g]}(0))
\end{pmatrix}
:=
\left.
\begin{pmatrix}
\dfrac{\partial U}{\partial u(0)}
& \dfrac{\partial U}{\partial w(0)}\\[6pt]
\dfrac{\partial W}{\partial u(0)}
& \dfrac{\partial W}{\partial w(0)}
\end{pmatrix}
\right|_{(u(0),w(0))=(0,\theta_{[h,g]}(0))}.
\end{align*}

The matrix $X$ is the fundamental matrix of
\eqref{eq:39-linearization}, normalized to the identity at $t=0$,
evaluated at $t=T$. Hence
\begin{align*}
D_1U(0,\theta_{[h,g]}(0))
&=\exp\left(
\int_0^T
\bigl[r(t)-\lambda m_0(t)\theta_{[h,g]}(t)\bigr]\,dt
\right),\\
D_2W(0,\theta_{[h,g]}(0))
&=\exp\left(-\int_0^T g(t)\,dt\right).
\end{align*}

Since $0<\lambda<\lambda_0$, the definition of $\lambda_0$ gives $\int_0^T
\bigl[r(t)-\lambda m_0(t)\theta_{[h,g]}(t)\bigr]\,dt>0$.
Thus, $D_1U(0,\theta_{[h,g]}(0))>1$. On the other hand,
$D_2W(0,\theta_{[h,g]}(0))<1$.

{\bf \underline{Step 1}}: Construct a strict sub-equilibrium of $S$.

We claim that there exist small $\tau_0>0$ and $\ep>0$ so that $(\tau_0,\theta_{[h,g]}(0)+\ep)\ll_K S(\tau_0,\theta_{[h,g]}(0)+\ep)$ or equivalently
\begin{equation}\label{NCXX}
\tau_0<U(\tau_0,\theta_{[h,g]}(0)+\ep),\;\theta_{[h,g]}(0)+\ep>W(\tau_0,\theta_{[h,g]}(0)+\ep).
\end{equation}

When $u(0)=0$, the first equation of (3.1) gives $u(t)\equiv0$.
Thus $U(0,M)=0$ for every $M\geq0$.
By continuity of $D_1U$, there exists $\epsilon_1>0$ such that,
for every $\epsilon\in(0,\epsilon_1)$,
\begin{equation}\label{eq:39-first-derivative}
\begin{aligned}
1
&<D_1U(0,\theta_{[h,g]}(0)+\epsilon)\\
&=\lim_{\tau\downarrow0}
\frac{
U(\tau,\theta_{[h,g]}(0)+\epsilon)
-U(0,\theta_{[h,g]}(0)+\epsilon)
}{\tau}=\lim_{\tau\downarrow0}
\frac{U(\tau,\theta_{[h,g]}(0)+\epsilon)}{\tau}.
\end{aligned}
\end{equation}

Then, for each such $\epsilon$, there exists
$\tau_1=\tau_1(\epsilon)>0$ such that for every $0<\tau\leq\tau_1$,
\begin{equation}\label{eq:39-first-coordinate}
\tau<U(\tau,\theta_{[h,g]}(0)+\epsilon).
\end{equation}

When $u(0)=0$ and $w(0)=\theta_{[h,g]}(0)$, periodicity gives $W(0,\theta_{[h,g]}(0))
=\theta_{[h,g]}(T)=\theta_{[h,g]}(0)$.
Since $D_2W(0,\theta[h,g](0))<1$, we have
\begin{equation}\label{eq:39-second-derivative}
1>D_2W(0,\theta_{[h,g]}(0))
=\lim_{\tau\downarrow0}
\frac{
W(0,\theta_{[h,g]}(0)+\tau)-\theta_{[h,g]}(0)
}{\tau}.
\end{equation}

Thus, there exists $\tau_2>0$ such that, for every
$0<\epsilon<\tau_2$ and $\tau>0$,
\begin{equation}\label{eq:39-second-coordinate}
\theta_{[h,g]}(0)+\epsilon
>W(0,\theta_{[h,g]}(0)+\epsilon)
>W(\tau,\theta_{[h,g]}(0)+\epsilon),
\end{equation}
where last inequality follows from the second equation of \eqref{2.1}.

Fix $0<\epsilon<\min\{\epsilon_1,\tau_2\}$ and choose $0<\tau_0<\min\{\tau_1,\delta(0)/2\}$,
where $\delta(t)$ is
the unique
positive $T$-periodic solution of the single equation $u'(t)=r(t)u(t)-\mu a_0(t)u(t)^2$. Then, 
\eqref{eq:39-first-coordinate} and
\eqref{eq:39-second-coordinate} imply \eqref{NCXX}. This proves claim, showing that $(\tau_0,\theta_{[h,\;g]}(0)+\ep)$ is a strict sub-equilibrium in the sense of Poincare map (see, for example, page~9 of \cite{Hess}).

{\bf \underline{Step 2}}: Construct a strict super-equilibrium of $S$.

We claim that $S(\delta(0),0)\ll_K (\delta(0),0)$ or equivalently
\begin{equation}\label{NCXX-2}
U(\delta(0),0)<\delta(0),\;W(\delta(0),0)>0.
\end{equation}

Since $w(0)=0$, but $w'(0)=h(0)>0$, for $t>0$, we have $w(t)>0$, showing that $W(\delta(0),0)>0$. Since $w(t)>0$, for $t>0$, by $u(t)<\delta(t)$, we have $U(\delta(0),0)=u(T)<\delta(T)=\delta(0)$.
Therefore, $(\delta(0),0)$ is a strict super-equilibrium.

{\bf \underline{Step 3}}: Choose $\tau_0<\delta(0)/2$ so that $(\tau_0,\theta_{[h,g]}(0)+\epsilon)\ll_K(\delta(0),0)$.

{\bf \underline{Step 4}}: Monotone iteration and the unique positive periodic solution.

Let $p_-:=(\tau_0,\theta_{[h,g]}(0)+\epsilon)$ and $p_+:=(\delta(0),0)$.
Since we already have $p_-\ll_K S(p_-)$, $S(p_+)\ll_K p_+$ and $p_-\ll_K p_+$,
by the monotonicity of $S$, we have 
\begin{equation*}
p_-\ll_K S^n(p_-)
\ll_K S^{n+1}(p_-)
\ll_K S^{n+1}(p_+)
\ll_K S^n(p_+)
\ll_K p_+.
\end{equation*}

Hence the two iteration sequences are monotone increasing and monotone decreasing with respect to \(K\), respectively.  
Since they remain in the compact order interval $[p_-,p_+]_K$, the limits exist: $p_-^\infty=\lim_{n\to\infty}S^n(p_-),
\;
p_+^\infty=\lim_{n\to\infty}S^n(p_+)$.
By continuity, we have $(p_-^\infty)=p_-^\infty,\;
S(p_+^\infty)=p_+^\infty$. Moreover, since the first coordinate of both limits is not less than $\tau_0>0$, while the second coordinate is strictly positive, both limits are positive fixed points.  
By the uniqueness of positive periodic solutions, we have $p_-^\infty=p_+^\infty=(u^0(0),w^0(0))$.

{\bf \underline{Step 5}}: The super-equilibrium of $S$ for larger \lq\lq$u(0)$\rq\rq. We claim that: for any $s\geq1$, $(s\delta(0),0)$ is also the super-equilibrium of $S$, or equivalently
\begin{equation}\label{NCXX-3}
S(s\delta(0),0)\ll_K(s\delta(0),0).  
\end{equation}

For any $\widehat s\geq1$, let
$\Phi(t;0,\widehat s\delta(0))$ be the unique solution of
\begin{equation*}
\begin{cases}
\dfrac{du}{dt}=r(t)u(t)-\mu a_0(t)u(t)^2,\; t>0,\\
u(0)=\widehat s\delta(0).
\end{cases}
\end{equation*}

Since $(\widehat s\delta)'
-\bigl[r(t)\widehat s\delta
-\mu a_0(t)(\widehat s\delta)^2\bigr]
=\mu a_0(t)\widehat s(\widehat s-1)\delta^2\geq0$, 
we have $\Phi(t;0,\widehat s\delta(0))\leq\widehat s\delta(t)$ for all $t\geq0$.
For the solution of (3.1) starting from
$(\widehat s\delta(0),0)$, we have $u(t)<\Phi(t;0,\widehat s\delta(0))$ and $w(t)>0$ for all $t>0$.
This proves \eqref{NCXX-3}.

By the same monotone-iteration argument, using
$(\tau_0,\theta_{[h,g]}(0)+\epsilon)$ as a lower bound, we obtain $S^n(\widehat s\delta(0),0)
\longrightarrow(u^0(0),w^0(0))$ in $\mathbb{R}^2$.

From step 1- step 5, it follows that the initial value already lies in the ordered interval
\begin{equation*}
(\tau_{0},\theta_{[h,g]}(0)+\epsilon)\ll_{K}(u(0),w(0))\ll_{K}(s\delta(0),0),
\end{equation*}
then the orbit converges to the unique positive periodic solution $(u^0(t), w^0(t))$.

{\bf \underline{Step 6}}: We claim that for any $u(0)>0$ and $w(0)\geq0$, the orbit still converges to the unique positive periodic solution $(u^0(t), w^0(t))$. Indeed, there exist at least $\widehat s\geq1$ such that
\begin{equation}\label{HX-1}
u(0)<\widehat s\delta(0),\;w(0)<\widehat s\theta_{[h,g]}(0).
\end{equation}

By $u(0)>0$ and $w(0)<\widehat s\theta_{[h,g]}(0)$, we have $(0,\widehat s\theta_{[h,\;g]}(0))\ll_K(u(0), w(0))$. On the other hand, by $u(0)<\widehat s\delta(0)$ and $w(0)\geq0$, we have $(u(0), w(0))\leq_K(\widehat s\delta(0),0)$. Thus, 
\begin{equation*}
(0,\widehat s\theta_{[h,g]}(0))\leq_K(u(0),w(0))\leq_{K}(\widehat s\delta(0),0).
\end{equation*}

Define $R(y):=W(0,y)$. Then, $R(\widehat s\theta_{[h,g]}(0))
\leq\widehat s\theta_{[h,g]}(0),\;R(\theta_{[h,g]}(0))=\theta_{[h,g]}(0)$, where we use the fact that
$w(t)=\widehat s\theta_{[h,g]}(t)$ is an upper solution
of $\frac{dw}{dt}=h-gw$. Since $R$ is monotone, by $R(\widehat s\theta_{[h,g]}(0))
\leq\widehat s\theta_{[h,g]}(0)$, we have $y_{n+1}\leq y_n$, where $y_n:=R^n(\widehat s\theta_{[h,g]}(0))$. Since $y_n\geq\theta_{[h,g]}(0)$, we have $y_n\rightarrow y_*$ for some $y_*\in\R$. Then, the continuity says that $R(y_*)=y_*$. Since $\theta_{[h,g]}(t)$ is the unique periodic solution of $\frac{dw}{dt}=h-gw$, we have $y_*=\theta_{[h,g]}(0)$. Thus, $R^n(\widehat s\theta_{[h,g]}(0))
\longrightarrow\theta_{[h,g]}(0)$ as $n\rightarrow+\infty$.
Then,
for every integer $n\geq1$,
\begin{equation}\label{eq:39-global-comparison}
\begin{aligned}
\bigl(0,R^n(\widehat s\theta_{[h,g]}(0))\bigr)
&=S^n(0,\widehat s\theta_{[h,g]}(0))\ll_K S^n(u(0),w(0))\ll_K S^n(\widehat s\delta(0),0)
\ll_K(\widehat s\delta(0),0),
\end{aligned}
\end{equation}
where the last inequality uses the fact that $\widehat s\delta(t)$ is the upper solution of $\frac{du}{dt}=r(t)u(t)-\mu a_0(t)u(t)^2$. 

Since $R^n(\widehat s\theta_{[h,g]}(0))
\longrightarrow\theta_{[h,g]}(0)$, there exists $N_1>0$ such that $R^{N_1}(\widehat s\theta_{[h,g]}(0))<\theta_{[h,g]}(0)+\ep$ for sufficiently small $\ep>0$. Since $\bigl(0,R^{N_1}(\widehat s\theta_{[h,g]}(0))\bigr)\ll_K S^{N_1}(u(0),w(0))$, we have $w(N_1T)\leq R^{N_1}(\widehat s\theta_{[h,g]}(0))$ so that $w(N_1T)<\theta_{[h,g]}(0)+\ep$. Thus, $w(N_1T)
\leq R^{N_1}(\widehat s\theta_{[h,g]}(0))
<\theta_{[h,g]}(0)+\epsilon$.

Since $u(N_1T)>0$, we may decrease $\tau_0$, if necessary,
so that $0<\tau_0<
\min\{\tau_1,\delta(0)/2,u(N_1T)\}$.

The preceding sub-equilibrium construction and convergence
argument remain valid for this smaller $\tau_0$.
Consequently, $(\tau_0,\theta_{[h,g]}(0)+\epsilon)
\ll_K S^{N_1}(u(0),w(0))
\ll_K(\widehat s\delta(0),0)$.
Applying $S^k$ to these inequalities and letting $k\to\infty$,
we obtain $S^n(u(0),w(0))
\longrightarrow(u^0(0),w^0(0))$ in $\mathbb{R}^2$.

Finally, periodicity of the coefficients and continuous
dependence on initial data, uniformly on $[0,T]$, imply
\begin{equation*}
\sup_{0\leq s\leq T}
\left(
|u(nT+s)-u^0(s)|+|w(nT+s)-w^0(s)|
\right)\longrightarrow0.
\end{equation*}

By periodicity of $(u^0(t),w^0(t))$, it follows that $\lim_{t\to\infty}
\left(|u(t)-u^0(t)|+|w(t)-w^0(t)|\right)=0$.
Together with the stability established in Lemma~\ref{le3.6},
this proves the asserted global asymptotic stability.
\end{proof}

Finally, we shall show that when $\la>\la_*$, the semi-trivial $T$-periodic solution $(0,\theta_{[h,g]}(t))$ is also globally asymptotically stable.
\begin{theorem}\label{th3.13}
Suppose that $\la>\la_*$ holds. Then, $(0,\theta_{[h,g]}(t))$ is globally asymptotically stable with respect to system \eqref{2.1}.
\end{theorem}
\begin{proof}
Fix any initial value $(u_{\mathrm{in}},w_{\mathrm{in}})\in[0,\infty)^2$ and choose
\begin{equation*}
R>\max\left\{
(u_{\mathrm{in}})_{\mathrm{max}},(w_{\mathrm{in}})_{\mathrm{max}},\,
\bigg(\frac{r(t)}{\mu a_0(t)}\bigg)_{\mathrm{max}},\,
\bigg(\frac{h(t)}{g(t)}\bigg)_{\mathrm{max}}
\right\}.
\end{equation*}

The vector field on the boundary shows that
$[0,R]^2$ is positively invariant.
Hence, setting $p_-=(0,R)$ and $p_+=(R,0)$, we have
$p_-\le_K S(p_-)$ and $S(p_+)\le_K p_+$.

By the order-preserving property of $S$, the sequences
$\{S^n(p_-)\}$ and $\{S^n(p_+)\}$ are respectively
nondecreasing and nonincreasing in the competitive order.
Both remain in $[0,R]^2$ and therefore converge.
By continuity of $S$, their limits are fixed points of $S$.

For $\lambda>\lambda_*$, Theorem~\ref{WY-P}
excludes positive $T$-periodic solutions.
Since $h(t)>0$, the only nonnegative $T$-periodic
solution is consequently $(0,\theta_{[h,g]}(t))$.
Thus both limiting fixed points equal $(0,\theta_{[h,g]}(0))$.
Moreover, $S^n(p_-)\le_K S^n(u_{\mathrm{in}},w_{\mathrm{in}})\le_K S^n(p_+)$ so that $S^n(u_{\mathrm{in}},w_{\mathrm{in}})\longrightarrow(0,\theta_{[h,g]}(0))$.

Periodicity of the coefficients and continuous dependence
on initial data, uniformly over one period, now give
\begin{equation*}
\sup_{s\in[0,T]}
\left(
u(nT+s)+|w(nT+s)-\theta_{[h,g]}(s)|
\right)\longrightarrow0.
\end{equation*}

Hence $(0,\theta_{[h,g]}(t))$ attracts every solution with
nonnegative initial data.
Finally, since $\lambda>\lambda_*\geq\lambda_0$,
local asymptotic stability follows from
Theorem \ref{3.1a}, completing the proof.
\end{proof}

We complete the classification in Theorem~\ref{thmUni}
by considering the critical parameter $\lambda=\lambda_0$.

\begin{corollary}[Dynamics at the invasion threshold]
\label{cor:lambda0-dynamics}
Assume that $b(t)\ge\mu a_0(t)$ for every $t\in\mathbb R$
and that $\lambda=\lambda_0$.
\begin{enumerate}[label=\textup{(\roman*)},leftmargin=2.5em]
\item
If $\mu>\mu_0$, then system~\eqref{2.1} has no positive
$T$-periodic solution.
The semitrivial solution $(0,\theta_{[h,g]})$ is the only
nonnegative $T$-periodic solution and is globally
asymptotically stable relative to $[0,\infty)^2$.

\item
If $0<\mu<\mu_0$, then system~\eqref{2.1} has exactly one
positive $T$-periodic solution $(u^0,w^0)$.
This solution is locally exponentially asymptotically stable
and globally asymptotically stable relative to
$(0,\infty)\times[0,\infty)$.
The semitrivial solution $(0,\theta_{[h,g]})$ is unstable
relative to $[0,\infty)^2$ and attracts every solution
with $u(0)=0$ and $w(0)\ge0$.
\end{enumerate}
\end{corollary}

\begin{proof}
Let $S_\lambda$ denote the time-$T$ map of \eqref{2.1}.
Fix $0<\lambda_1<\lambda_2$ and $\xi\in[0,\infty)^2$,
and let $(u,w)$ be the solution at $\lambda_2$
with initial value $\xi$.
Along this solution,
\begin{equation*}
\begin{aligned}
u'
&=u(r-\lambda_1m_0w-\mu a_0u)
  -(\lambda_2-\lambda_1)m_0uw\le u(r-\lambda_1m_0w-\mu a_0u),\\
w'&=h-(g+bu)w.
\end{aligned}
\end{equation*}

Thus, $(u,w)$ is a subsolution at $\lambda_1$
in the competitive order.
Comparison with the solution at $\lambda_1$
from the same initial value gives
$ S_{\lambda_2}\xi\le_K S_{\lambda_1}\xi.$
Since both maps preserve the competitive order,
induction yields $S_{\lambda_2}^n\xi\le_K S_{\lambda_1}^n\xi$ for $n\ge0$.

Let $(\lambda(s),u_s,w_s)$ denote the positive local branch
given by Theorem~\ref{3.2a}, and set $p_s=(u_s(0),w_s(0))^\mathsf{T},
 \;
 e=(0,\theta(0))^\mathsf{T}$.
Then, $S_{\lambda(s)}p_s=p_s$ and $p_s\to e$
as $s\downarrow0$.
For
\begin{equation*}
 R>\max\left\{
 \frac{r_{\mathsf{max}}}{\mu(a_0)_{\mathsf{min}}},\frac{h_{\mathsf{max}}}{g_{\mathsf{min}}}
 \right\},
\end{equation*}
the rectangle $[0,R]^2$ is positively invariant
for every $\lambda>0$.
It contains $e$ and, for sufficiently small $s>0$, also $p_s$.
Its lower and upper endpoints in the competitive order are $p_-=(0,R)^\mathsf{T},
 \;
 p_+=(R,0)^\mathsf{T}$
respectively.

\textup{(i)}
Suppose that $\mu>\mu_0$.
Then, $0<\lambda(s)<\lambda_0$ for sufficiently small $s>0$.
For every $\xi\in[0,R]^2$ and $n\ge0$, $S_{\lambda_0}^n p_-
 \le_K S_{\lambda_0}^n\xi
 \le_K S_{\lambda(s)}^n\xi
 \le_K S_{\lambda(s)}^n p_+$.

On the invariant boundary $u=0$, the difference $w-\theta_{[h,g]}$
satisfies $(w-\theta_{[h,g]})'=-g(t)(w-\theta_{[h,g]})$.
Consequently,
\begin{equation*}
 S_{\lambda_0}^n p_- -e
 =
 \exp\left(-n\int_0^T g(t)\,\mathrm dt\right)(p_--e)
 \longrightarrow0.
\end{equation*}

For each sufficiently small $s>0$, Theorem~\ref{th:3.12}
applies at $\lambda=\lambda(s)$.
Since $p_+$ has positive first component, it gives $S_{\lambda(s)}^n p_+\longrightarrow p_s$ as $n\to\infty$.
Applying the preceding order bounds componentwise yields
\begin{equation*}
 \limsup_{n\to\infty}
 \sup_{\xi\in[0,R]^2}
 \bigl\|S_{\lambda_0}^n\xi-e\bigr\|_\infty
 \le \|p_s-e\|_\infty.
\end{equation*}

Letting $s\downarrow0$, we obtain uniform convergence
to $e$ on $[0,R]^2$.
Since $R$ can be chosen arbitrarily large, every nonnegative
initial value has iterates converging to $e$.
In particular, $e$ is the only nonnegative fixed point
of $S_{\lambda_0}$, so $(0,\theta)$ is the only nonnegative
$T$-periodic solution.

We next verify Lyapunov stability.
Given $\varepsilon>0$, choose $N$ such that
\begin{equation*}
 \bigl\|S_{\lambda_0}^n\xi-e\bigr\|_\infty<\varepsilon
 \;
 \text{for every }n\ge N
 \text{ and }\xi\in[0,R]^2.
\end{equation*}

For $0\le n<N$, each map $S_{\lambda_0}^n$ is continuous
at $e$ and fixes $e$.
Thus there exists $\delta>0$ such that the same estimate
holds for every $0\le n<N$ whenever
$\xi\in[0,\infty)^2$ and $\|\xi-e\|_\infty<\delta$.
Here $\delta$ is also chosen small enough that these
initial values belong to $[0,R]^2$.
This proves Lyapunov stability of $e$ for the time-$T$ map.

By $T$-periodicity and continuous dependence uniformly
over one period, the convergence of the iterates implies
$\lim_{t\to\infty}
 \bigl(u(t)+|w(t)-\theta_{[h,g]}(t)|\bigr)=0$
for every nonnegative initial value.
The same continuous-dependence argument transfers
Lyapunov stability from the time-$T$ map to the periodic
solution of \eqref{2.1}.
Therefore $(0,\theta)$ is globally asymptotically stable
relative to $[0,\infty)^2$.

\textup{(ii)}
Suppose that $0<\mu<\mu_0$.
The local branch satisfies $\lambda(s)>\lambda_0$
for sufficiently small $s>0$, so $\lambda_*>\lambda_0$.
By Theorem~\ref{th:3.9} and the Floquet calculation in
its proof, at $\lambda=\lambda_0$ there exists a unique
positive $T$-periodic solution $(u^0,w^0)$, which is locally
exponentially asymptotically stable.
Write $S=S_{\lambda_0}$.

Fix $\xi=(u_0,w_0)^\mathsf{T}$ with $u_0>0$ and $w_0\ge0$,
and choose $R$ as above sufficiently large that
$\xi\in[0,R]^2$.
Let $(u,w)$ be the solution from $\xi$ at $\lambda=\lambda_0$.
Since $u(t)>0$, to obtain $e\ll_K S^N\xi$ it suffices
to find an integer $N\ge1$ such that $w(NT)<\theta(0)$.

Set $d=w-\theta_{[h,g]}$.
By \eqref{2.1} and \eqref{n1},
\begin{equation*}
 d'=-gd-buw,
 \;
 \left(\log\frac{u}{\phi_0}\right)'
 =-\lambda_0m_0d-\mu a_0u.
\end{equation*}

Suppose that $d(t)\ge0$ for all $t\ge0$.
Then $w\ge\theta_{[h,g]}\ge(\theta_{[h,g]})_{\mathrm{min}}>0$, and integration
of the first identity gives
\begin{equation*}
 g_{\mathrm{min}}\int_0^t d(\tau)\,\mathrm d\tau
 +b_{\mathrm{min}}(\theta_{[h,g]})_{\mathrm{min}}\int_0^t u(\tau)\,\mathrm d\tau
 \le d(0)-d(t)\le d(0).
\end{equation*}

Thus $d,u\in L^1(0,\infty)$.
Since $m_0$ and $a_0$ are bounded,
\begin{equation*}
 \int_0^\infty
 \bigl(\lambda_0m_0(t)d(t)+\mu a_0(t)u(t)\bigr)\,\mathrm dt
 <\infty.
\end{equation*}

The second identity therefore gives a finite real limit
for $\log(u/\phi_0)$.
Hence $u/\phi_0$ tends to a positive limit.
Since $(\phi_0)_{\mathrm{min}}>0$, this contradicts
$u\in L^1(0,\infty)$.

Consequently, $d$ is negative at some time and remains
negative thereafter, because $d'=-bu\theta_{[h,g]}<0$ whenever $d=0$.
We may therefore choose $N\ge1$ such that $w(NT)<\theta_{[h,g]}(NT)=\theta_{[h,g]}(0)$
and hence $e\ll_K S^N\xi$. Since $p_s\to e$, we may choose $s>0$ sufficiently small
that $p_s\ll_K S^N\xi\le_K p_+$.
Parameter comparison gives $p_s=S_{\lambda(s)}p_s\le_K Sp_s$
while positive invariance gives $Sp_+\le_K p_+$.
Since $S$ preserves the competitive order, $S^n p_s\le_K S^{n+N}\xi\le_K S^n p_+$ for $n\ge0$.

The lower sequence is nondecreasing and the upper sequence
is nonincreasing in this order.
Both remain in $[0,R]^2$, so their limits exist and are
fixed points of $S$ by continuity.

Each limiting fixed point has first component at least
$u_s(0)>0$.
Its second component must also be positive:
otherwise $h>0$ would imply $w(T)>0$ for the solution
starting from that fixed point, contradicting $w(T)=w(0)=0$.
Thus both limits correspond to positive periodic solutions.
By uniqueness, they both equal
$ p^0=(u^0(0),w^0(0))^\mathsf{T}$.
It follows that $S^n\xi\to p^0$.

By $T$-periodicity and continuous dependence uniformly
over one period, this convergence implies
$\lim_{t\to\infty}
 \bigl(|u(t)-u^0(t)|+|w(t)-w^0(t)|\bigr)=0$.

Together with local exponential asymptotic stability,
this proves that $(u^0,w^0)$ is globally asymptotically
stable relative to $(0,\infty)\times[0,\infty)$.

On the invariant boundary $u=0$, the scalar equation
$w'=h-gw$ gives
\begin{equation*}
 w(t)-\theta_{[h,g]}(t)
 =
 \bigl(w(0)-\theta_{[h,g]}(0)\bigr)
 \exp\left(-\int_0^t g(\tau)\,\mathrm d\tau\right)
 \longrightarrow0.
\end{equation*}

Finally, the semitrivial solution is unstable relative
to $[0,\infty)^2$.
Indeed, initial values $(\eta,\theta_{[h,g]}(0))^\mathsf{T}$ with
arbitrarily small $\eta>0$ have iterates converging
to $p^0\ne e$.
Hence these iterates eventually leave the fixed
neighborhood $\left\{x\in[0,\infty)^2:
 \|x-e\|_\infty<\tfrac12\|p^0-e\|_\infty\right\}$
which proves the asserted instability.
\end{proof}

Tables 1 and 2 summarize the main results of this section:
\begin{table}[htbp]
    \caption{The backward bifurcation ($\mu>\mu_0$): Existence, multiplicity, and stability.}
    \label{tab:periodic-dynamics}   
\begin{tabularx}{0.95\linewidth}
    {l c >{\raggedright\arraybackslash}X}
    \toprule
    Parameter range
    & Positive periodic solutions
    & Dynamical properties \\
    \midrule

    $0<\lambda<\lambda_0$
    & Unique
    & Globally asymptotically stable \\
    $\lambda\geq\lambda_0$
    & None
    &$(0,\theta_{[h,g]})$ is globally asymptotically stable \\

    \bottomrule
\end{tabularx}
\end{table}

 \begin{table}[htbp]
    \caption{The forward bifurcation ($0<\mu<\mu_0$): Existence, multiplicity, and stability.}
    \label{tab:periodic-dynamics-forward}   
\begin{tabularx}{0.95\linewidth}
    {l c >{\raggedright\arraybackslash}X}
    \toprule
    Parameter range
    & Positive periodic solutions
    & Dynamical properties \\
    \midrule

    $0<\lambda\leq\lambda_0$
    & Unique
    & Globally asymptotically stable \\

    $\lambda_0<\lambda<\lambda_*$
    & Exactly two
    & One is stable while the other is unstable \\

    $\lambda=\lambda_*$
    & Unique (critical)
    & Nondegenerate saddle-node bifurcation, and is unstable in the Lyapunov sense.
\\

    $\lambda>\lambda_*$
    & None
    &$(0,\theta_{[h,g]})$ is globally asymptotically stable \\
    \bottomrule
\end{tabularx}
\end{table}

\begin{remark}
In a separate and forthcoming paper \cite{WY4}, we shall study the stability of the spatially homogeneous periodic solutions with respect to the periodic reaction-diffusion population-toxicant system. We shall show that whenever the periodic solution is stable in ODE system, it must also be stable in the reaction-diffusion system with classical diffusions. This suggests that classical diffusions can never trigger Turing instability of the periodic solutions as studied in \cite{SY1, SY2, SY3, SY4, WY1, WY2, WY3, Yi}. However, we shall show that the periodic solution could become unstable when cross-diffusions also come to play a role in the system,
which indicates that it is a cross-diffusion induced Turing instability.
\end{remark}

		\section{Time-periodic traveling waves}
In this section, we investigate time-periodic traveling wave
solutions of system \eqref{1-1} connecting two distinct
nonnegative $T$-periodic solutions of the corresponding kinetic
system \eqref{2.1}. We seek solutions of the form
\begin{equation*}
(u(t,x),w(t,x))
=
(X(t,x-ct),Y(t,x-ct)),
\end{equation*}
where $c\in\mathbb{R}$ is a constant wave speed to be determined
and $z:=x-ct$ is the moving coordinate. The profile functions
$X$ and $Y$ satisfy
\begin{equation}\label{ABC}
\begin{aligned}
&(X(t+T,z),Y(t+T,z))
  =(X(t,z),Y(t,z)),
  && (t,z)\in\mathbb{R}^2,\\
&\lim_{z\to\pm\infty}
  (X(t,z),Y(t,z))
  =(u_{\pm}(t),w_{\pm}(t)),
  && \text{uniformly for }t\in[0,T],
\end{aligned}
\end{equation}
where $(u_{-},w_{-})$ and $(u_{+},w_{+})$ are the two distinct
nonnegative $T$-periodic solutions of system \eqref{2.1}
connected by the wave.

\subsection{The monostable case}

\subsubsection{Existence of the periodic traveling wave solutions}
Suppose that $b(t)\geq\mu a_0(t)$ holds for $t\in[0,T]$, and that $0<\la<\la_0$ so that system \eqref{2.1} has a unique positive $T$-periodic solution. 
By Theorem~\ref{thmUni}, the spatially homogeneous system associated
with \eqref{1-1} has exactly two nonnegative $T$-periodic solutions,
\begin{equation*}
    (u_+(t),w_+(t)):=(u^0(t),w^0(t)),\;
    (u_-(t),w_-(t)):=(0,\theta_{[h,g]}(t)).
\end{equation*}

We seek periodic traveling waves connecting these two solutions.
Since $0<w^0(t)<\theta_{[h,g]}(t)$, following \cite{ZR}, we set
\begin{equation}\label{111}
    U(t,z):=\frac{X(t,z)}{u^0(t)},\;
    W(t,z):=\frac{\theta_{[h,g]}(t)-Y(t,z)}{\theta_{[h,g]}(t)-w^0(t)}.
\end{equation}

Substituting \eqref{111} into \eqref{1-1}, subject to \eqref{ABC}, gives
\begin{equation}\label{xbj6}
\begin{cases}
    U_t=d_1(t)U_{zz}+cU_z
    +U\bigl[\mu a_0(t)u^0(t)(1-U)
        -\lambda m_0(t)(\theta_{[h,g]}(t)-w^0(t))(1-W)\bigr],\\
    W_t=d_2(t)W_{zz}+cW_z
    +\dfrac{b(t)u^0(t)\theta_{[h,g]}(t)}{\theta_{[h,g]}(t)-w^0(t)}U
    -b(t)u^0(t)UW
    -\dfrac{b(t)u^0(t)w^0(t)}{\theta_{[h,g]}(t)-w^0(t)}W,\\
    (U(t+T,z),W(t+T,z))=(U(t,z),W(t,z)),\\
    \displaystyle\lim_{z\to-\infty}(U(t,z),W(t,z))=(0,0),\;
    \displaystyle\lim_{z\to+\infty}(U(t,z),W(t,z))=(1,1).
\end{cases}
\end{equation}

Hereafter, $F_1(t,U,W)$ and $F_2(t,U,W)$ denote the reaction terms in
the first and second equations of \eqref{xbj6}, respectively.
All spatial limits of periodic profiles are understood uniformly
for $t\in[0,T]$.

\begin{definition}[cf.~\cite{ZR}]
Let $I,\Gamma\subseteq\R$ be intervals. Consider
\begin{equation}\label{fangcheng}
    \frac{\partial u_i}{\partial t}
    =d_i(t)\frac{\partial^2u_i}{\partial z^2}
      +c_i(t)\frac{\partial u_i}{\partial z}
      +f_i(t,u_1,\ldots,u_n),\; i=1,\ldots,n,
\end{equation}
where $d_i,c_i$ are continuous, $d_i(t)\ge\omega>0$, and $f_i$
is continuous in $t$ and continuously differentiable in its state
variables. A function
$\mathbf w=(w_1,\ldots,w_n)\in C^{1,2}(I\times\Gamma,\R^n)$
is a regular supersolution if
\begin{equation*}
    d_i(t)w_{i,zz}+c_i(t)w_{i,z}+f_i(t,\mathbf w)-w_{i,t}\le0,
    \;i=1,\ldots,n.
\end{equation*}

It is a regular subsolution if these inequalities are reversed.
\end{definition}

\begin{definition}[cf.~\cite{ZR}]
A continuous vector-valued function $\mathbf v$ is an irregular
supersolution of \eqref{fangcheng} if it is the componentwise minimum
of finitely many regular supersolutions. An irregular subsolution
is defined by the componentwise maximum of finitely many regular
sub-solutions. We call a continuous, locally Lipschitz function a
generalized super-solution or sub-solution if the corresponding
differential inequalities hold in the distributional sense.
\end{definition}

\begin{theorem}[Existence and critical speed of monostable fronts]
\label{thm:monostable-front-existence}
Assume that the coefficients satisfy the standing positivity,
$T$-periodicity, and H\"older continuity assumptions, and that
\begin{equation*}
  b(t)\ge\mu a_0(t),\;
  d_1(t)\equiv d_1>0,\;
  0<d_2(t)\le d_1
  \;\text{for all }t\in\R.
\end{equation*}
Assume that
\begin{equation}\label{xbjcanshu}
  0<\lambda<\min\{\lambda_0,\lambda_1\},\;
  \lambda_1=
  \frac{\mu(a_0)_{\min}(r_{\min}+g_{\min})}
       {(m_0)_{\max}(\theta_{[h,g]})_{\max}
        \bigl(b_{\max}+\mu(a_0)_{\min}\bigr)}.
\end{equation}
Let $(u^0,w^0)$ be the unique positive $T$-periodic solution of
\eqref{2.1}, and set
\begin{equation*}
  \Theta=\theta_{[h,g]}-w^0,\;
  \kappa=(r-\lambda m_0\theta_{[h,g]})_{\mathrm{avg}}>0,\;
  c^*=-2\sqrt{d_1\kappa}.
\end{equation*}
For every $c\le c^*$, system~\eqref{1-1} admits a traveling wave
$(X(t,x-ct),Y(t,x-ct))$ with a $T$-periodic profile satisfying
$X_z>0$, $Y_z<0$, and
\begin{equation*}
  \lim_{z\to-\infty}(X(t,z),Y(t,z))=(0,\theta_{[h,g]}(t)),
  \lim_{z\to+\infty}(X(t,z),Y(t,z))=(u^0(t),w^0(t)),
\end{equation*}
uniformly for $t\in[0,T]$. For $c>c^*$, there is no $T$-periodic
front with these uniform end limits whose profile satisfies
\begin{equation*}
  0\le X(t,z)\le u^0(t),\;
  w^0(t)\le Y(t,z)\le\theta_{[h,g]}(t)
  \;\text{for all }(t,z)\in\R^2.
\end{equation*}
\end{theorem}

\begin{proof}
Theorem~\ref{WY-P} and Lemma~\ref{le3.6}(3) give existence and
uniqueness of $(u^0,w^0)$, since $0<\lambda<\lambda_0$ and
$b\ge\mu a_0$. The difference $\Theta$ satisfies
$\Theta'+g\Theta=bu^0w^0>0$, so $\Theta>0$ by periodicity.
We work with the normalized system~\eqref{xbj6}.
Averaging $(u^0)'/u^0=r-\lambda m_0w^0-\mu a_0u^0$ gives
$(\mu a_0u^0-\lambda m_0\Theta)_{\mathrm{avg}}=\kappa$.
Define the positive $T$-periodic weights $\phi$ and $\psi$ by
\begin{equation}\label{ME}
  \phi'=(\mu a_0u^0-\lambda m_0\Theta-\kappa)\phi,\;
  \phi(0)=1,
\end{equation}
\begin{equation}\label{ME2}
  \psi'+\left(\frac{bu^0w^0}{\Theta}+\kappa\right)\psi
  =\frac{bu^0\theta_{[h,g]}}{\Theta}\phi.
\end{equation}

The coefficient in \eqref{ME} has zero mean, and the damping and
forcing in \eqref{ME2} are positive. Thus both weights are well
defined. The kinetic equations give
\begin{equation*}
  q'+(r+g-\lambda m_0\theta_{[h,g]})q=b\theta_{[h,g]},\;
  q=\frac{\Theta\psi}{u^0\phi}.
\end{equation*}

By \eqref{xbjcanshu},
$r_{\min}+g_{\min}-\lambda(m_0)_{\max}(\theta_{[h,g]})_{\max}>0$.
Evaluating the equation at a maximum of $q$ yields
\begin{equation*}
  \lambda(m_0)_{\max}\max_t q(t)
  \le
  \frac{\lambda(m_0)_{\max}b_{\max}(\theta_{[h,g]})_{\max}}
       {r_{\min}+g_{\min}-\lambda(m_0)_{\max}(\theta_{[h,g]})_{\max}}
  <\mu(a_0)_{\min}.
\end{equation*}

Consequently,
\begin{equation}\label{phsi}
  \lambda m_0\Theta\psi<\mu a_0u^0\phi
  \;\text{for all }t\in\R.
\end{equation}

\emph{Existence for $c<c^*$.}
For $V=(V_1,V_2)$, set
\begin{equation*}
  \mathcal R_i[V]
  =d_i(t)V_{i,zz}+cV_{i,z}+F_i(t,V_1,V_2)-V_{i,t},
  \;i=1,2.
\end{equation*}

Whenever $d_1B''+cB'+\kappa B=0$, direct substitution gives
\begin{equation}\label{eq:weighted-residuals}
\begin{aligned}
  \mathcal R_1[(B\phi,B\psi)]
  &=B^2\phi\bigl(\lambda m_0\Theta\psi-\mu a_0u^0\phi\bigr),\\
  \mathcal R_2[(B\phi,B\psi)]
  &=(d_2(t)-d_1)B''\psi-bu^0B^2\phi\psi.
\end{aligned}
\end{equation}

Fix $c<c^*$ and let $\lambda_c$ be the smaller root of
$p_c(s)=d_1s^2+cs+\kappa$, so that
\begin{equation*}
  \lambda_c=\frac{-c-\sqrt{c^2-4d_1\kappa}}{2d_1}>0.
\end{equation*}

Taking $B=e^{\lambda_c z}$ gives $B''>0$, so both residuals are
nonpositive by \eqref{phsi} and $d_2(t)\le d_1$. Set
\begin{equation*}
  \overline U=\min\{1,\phi B\},\;
  \overline W=\min\{1,\psi B\}.
\end{equation*}

Where a component is below $1$, truncating the other component
preserves the supersolution inequality because
$\partial_W F_1=\lambda m_0\Theta U\ge0$ for $U\ge0$ and
$\partial_U F_2=bu^0(\theta_{[h,g]}/\Theta-W)>0$ for $W\le1$.
On the saturated regions,
\begin{equation*}
\begin{aligned}
  F_1(t,1,\overline W)
    &=-\lambda m_0\Theta(1-\overline W)\le0,\\
  F_2(t,\overline U,1)
    &=\frac{bu^0w^0}{\Theta}(\overline U-1)\le0.
\end{aligned}
\end{equation*}

Each truncated component is continuous and its spatial derivative
jumps by $-\lambda_c$ at its truncation curve. Hence
$\overline V=(\overline U,\overline W)$ is a distributional
supersolution.

Choose
\begin{equation*}
  0<\varepsilon<
  \min\left\{\lambda_c,\frac{\sqrt{c^2-4d_1\kappa}}{d_1}\right\},
  \;\vartheta=-p_c(\lambda_c+\varepsilon)>0.
\end{equation*}

Set
\begin{equation*}
  \underline V=(\underline U,0),\;
  \underline U=\delta\phi e^{\lambda_c z}[1-e^{\varepsilon z}]_+,
\end{equation*}
where
\begin{equation*}
  0<\delta\le
  \min\left\{1,\|\phi\|_\infty^{-1},
                   \frac{\vartheta}{\|\mu a_0u^0\phi\|_\infty}\right\}.
\end{equation*}

Then $\underline V\le\overline V$. On $z<0$,
\begin{equation*}
\begin{aligned}
  \mathcal R_1[\underline V]
  &=\delta\vartheta\phi e^{(\lambda_c+\varepsilon)z}
    -\mu a_0u^0\underline U^2\ge\delta\phi e^{(\lambda_c+\varepsilon)z}
    \bigl(\vartheta-\delta\mu a_0u^0\phi
                    e^{(\lambda_c-\varepsilon)z}\bigr)\ge0.
\end{aligned}
\end{equation*}

On $z>0$ this residual vanishes, and at $z=0$ the spatial derivative
of $\underline U$ jumps upwards by $\delta\varepsilon\phi(t)$.
The second residual is
$F_2(t,\underline U,0)=(bu^0\theta_{[h,g]}/\Theta)\underline U\ge0$.
Thus $\underline V$ is a distributional subsolution.

Let $P_c$ denote the time-$T$ map of the normalized equations in
the frame $z=x-ct$. Comparison on the invariant square $[0,1]^2$
and time periodicity give
\begin{equation*}
  P_c\overline V(0,\cdot)\le\overline V(0,\cdot),\;
  P_c\underline V(0,\cdot)\ge\underline V(0,\cdot).
\end{equation*}

The sequence $P_c^n\overline V(0,\cdot)$ therefore decreases to a
limit $V_0\ge\underline V(0,\cdot)$. Parabolic interior estimates
give locally uniform convergence. Continuity of $P_c$ in the
compact-open topology on the invariant order interval gives
$P_cV_0=V_0$. Evolving $V_0$ yields a $T$-periodic classical
profile $V=(U,W)$ between the two barriers. Since the evolution
preserves order and commutes with spatial translations, the spatial
monotonicity of $\overline V$ passes to $V$.

The upper bound gives $V(t,-\infty)=(0,0)$ uniformly in $t$.
For each $z$, choose $\zeta<\min\{z,0\}$. Then
$U(t,z)\ge U(t,\zeta)\ge\underline U(t,\zeta)>0$.
If $W$ attained zero, its equation at that space-time minimum
would contradict $F_2(t,U,0)>0$. At each spatial end, monotonicity
and parabolic compactness of spatial translates show that the
limit is a spatially homogeneous $T$-periodic solution.
By the kinetic classification and \eqref{111}, the only such
solutions in $[0,1]^2$ are $(0,0)$ and $(1,1)$. Since $U$ is
positive and nondecreasing in $z$, the right limit is $(1,1)$.
Dini's theorem gives uniform convergence for $t\in[0,T]$.

By parabolic regularity, $V_z\ge0$ solves the cooperative linearized
system. If either component of $V_z$ vanished at a point, the scalar
strong minimum principle would force that component to vanish on
the whole line at an earlier time. This contradicts the distinct
end values of the corresponding profile component. Hence $U_z,W_z>0$.
Uniform interior estimates give $V\in C_b^{1,2}(\R^2;\R^2)$.
Returning to $(X,Y)=(u^0U,\theta_{[h,g]}-\Theta W)$ gives the asserted
front for $c<c^*$.

\emph{Existence at $c=c^*$.}
Take $c_n\uparrow c^*$ with $c_n<c^*$ and translate the profiles
$V_n=(U_n,W_n)$ so that $U_n(0,0)=1/2$. The diffusivities
$d_1$ and $d_2(t)$ are the same for every $n$, and
$\min_{t\in[0,T]}d_2(t)>0$. Since the speeds are bounded and the
profiles take values in $[0,1]^2$, the parabolic interior estimates
are uniform in $n$ on compact cylinders. A subsequence converges
in $C^{1,2}_{\mathrm{loc}}$ to a $T$-periodic solution $V=(U,W)$
at speed $c^*$. The limit is nondecreasing in $z$ and satisfies
$U(0,0)=1/2$. Its spatial end limits are homogeneous periodic
states by the spatial-translate argument above. At $t=0$ the first
component of the left limit is at most $1/2$, and that of the
right limit is at least $1/2$. The only possible end states are
therefore $(0,0)$ on the left and $(1,1)$ on the right.
Uniformity in $t$ and strict positivity of $U_z,W_z$ follow as
above. Transformation~\eqref{111} gives the critical front.

\emph{Nonexistence for $c>c^*$.}
Suppose that a front with the stated end limits exists at speed
$c>c^*$ and that its normalized profile $(U,W)$ takes values in
$[0,1]^2$. The first equation and the strong maximum principle
give $U>0$, since $U(t,+\infty)=1$. Put
\begin{equation*}
  H(z)=\frac{1}{T}\int_0^T\frac{U(t,z)}{\phi(t)}\;dt,\;
  c_0=\min\{c,0\}.
\end{equation*}

Then, $H>0$ and $H(z)\to0$ as $z\to-\infty$. Since $c>c^*$,
we may choose $0<\varepsilon<\kappa-c_0^2/(4d_1)$. The uniform
left-end limit gives $\mu a_0u^0 U(t,z)\le\varepsilon$ for all $t$
on some half-line $z\le Z$. Divide the first profile equation by
$\phi$, use \eqref{ME}, and average over one period. On $z\le Z$,
this gives
\begin{equation*}
\begin{aligned}
  d_1H''+cH'+(\kappa-\varepsilon)H
  &=\frac{1}{T}\int_0^T\frac{U}{\phi}
    \bigl(\mu a_0u^0U-\lambda m_0\Theta W-\varepsilon\bigr)\;dt\\
  &\le0.
\end{aligned}
\end{equation*}

In particular,
\begin{equation*}
  \bigl(e^{cz/d_1}H'(z)\bigr)'
  \le-\frac{\kappa-\varepsilon}{d_1}e^{cz/d_1}H(z)<0
  \;\text{for }z\le Z.
\end{equation*}

Since $H(-\infty)=0<H(Z)$, the mean value theorem gives a point
$z_1<Z$ with $H'(z_1)>0$. The last inequality implies
$e^{cz/d_1}H'(z)\ge e^{cz_1/d_1}H'(z_1)>0$ for every $z\le z_1$.
Thus $H'>0$ on this half-line, and $c_0\le c$ gives $d_1H''+c_0H'+(\kappa-\varepsilon)H\le0$ for $z\le z_1$.

Set
\begin{equation*}
  v(z)=e^{c_0z/(2d_1)}H(z),\;
  \omega=\sqrt{\frac{\kappa-\varepsilon}{d_1}
                    -\frac{c_0^2}{4d_1^2}}>0.
\end{equation*}

Then, $v>0$ and $v''+\omega^2v\le0$ on $(-\infty,z_1]$. Hence
\begin{equation*}
  \left(\arctan\frac{v'}{\omega v}\right)'
  =\frac{\omega\bigl(vv''-(v')^2\bigr)}
         {\omega^2v^2+(v')^2}
  \le-\omega.
\end{equation*}

Integrating over an interval of length greater than $\pi/\omega$
in $(-\infty,z_1]$ contradicts the range of the arctangent.
This proves the nonexistence assertion.
\end{proof}

\subsubsection{Uniqueness of the periodic traveling wave solutions}
	
Throughout this subsection, assume the hypotheses of
Theorem~\ref{thm:monostable-front-existence} with constant
$0<d_2\le d_1$, and fix $c\le c^*$. At $c=c^*$ we use the
double root $\lambda_{c^*}=-c^*/(2d_1)$. We consider classical
profiles of \eqref{xbj6} taking values in $[0,1]^2$. The end
conditions and the strong maximum principle, applied to the
differences from the two constant states, give $0<U,W<1$.
Following the sliding argument of \cite{ZR}, we first determine
how a spatial shift changes the leading term at the left end.

\begin{lemma}[Asymptotics at the left end]\label{lem:uni-tail}
Let $\iota=0$ for $c<c^*$ and $\iota=1$ for $c=c^*$. Let $\chi_c$
be the positive $T$-periodic solution of
\begin{equation}\label{eq:uni-chi}
    \chi_c'
    +\left(\frac{bu^0w^0}{\Theta}+\kappa+(d_1-d_2)\lambda_c^2\right)\chi_c
    =\frac{bu^0\theta_{[h,g]}}{\Theta}\phi.
\end{equation}
For each profile $(U,W)$ there is a constant $k>0$ such that,
uniformly for $t\in[0,T]$ as $z\to-\infty$,
\begin{equation}\label{eq:uni-tail}
\begin{aligned}
    \frac{(U,W)(t,z)}{|z|^\iota e^{\lambda_c z}}
    &\longrightarrow k(\phi(t),\chi_c(t)),\;\;
    \frac{(U_z,W_z)(t,z)}{|z|^\iota e^{\lambda_c z}}
    \longrightarrow \lambda_c k(\phi(t),\chi_c(t)).
\end{aligned}
\end{equation}
\end{lemma}

\begin{proof}
The forcing and damping in \eqref{eq:uni-chi} are positive, so the
periodic solution exists, is unique, and is positive. We use the
period mean $H$ of $U/\phi$ as in the proof of
Theorem~\ref{thm:monostable-front-existence}. The first profile
equation is scalar and linear in $U$ once its bounded coefficient
is evaluated along the profile. The parabolic Harnack inequality
and time periodicity therefore give
$C^{-1}H(z)\le U(t,z)/\phi(t)\le CH(z)$. By \eqref{ME},
\begin{equation*}
    d_1H''+cH'+\kappa H=f(z),\;
    f(z)=\frac1T\int_0^T\frac{U}{\phi}
             \bigl(\mu a_0u^0 U-\lambda m_0\Theta W\bigr)\;dt.
\end{equation*}

The uniform left-end limit gives $f/H\to0$. Moving $(f/H)H$ to
the left gives a homogeneous linear equation whose limiting
characteristic roots are both at least $\lambda_c>0$.
Backward variation of constants and Gronwall's inequality give
$H+|H'|=O(e^{\eta z})$ for every $0<\eta<\lambda_c$.
Indeed, for any $\eta<\eta'<\lambda_c$ the backward propagator
of the limiting equation decays at rate $\eta'$, including in the
double-root case, and $|f/H|$ is arbitrarily small far to the left.

The second equation gives the scalar inequality
\begin{equation*}
    W_t-d_2W_{zz}-cW_z+\frac{bu^0w^0}{\Theta}W
    \le\frac{bu^0\theta_{[h,g]}}{\Theta}U.
\end{equation*}

Since $d_2\lambda_c^2+c\lambda_c
=-\kappa-(d_1-d_2)\lambda_c^2<0$, the operator on the left,
applied to $e^{s z}$, is bounded below by a positive multiple of
$e^{s z}$ for $s$ near $\lambda_c$, uniformly in $t$.
Choose $\lambda_c/2<\eta<\lambda_c$ in this neighborhood.
Comparison with a sufficiently large multiple of $e^{\eta z}$ on
a left half-line gives $W=O(e^{\eta z})$. Here the multiple is
chosen to dominate $W$ at the finite boundary, and both functions
tend to zero at $-\infty$. Thus $f=O(e^{2\eta z})$.
Variation of constants now yields, for some $\varepsilon>0$,
\begin{equation*}
    H(z)=
    \begin{cases}
      k e^{\lambda_c z}+O(e^{(\lambda_c+\varepsilon)z}),&c<c^*,\\
      (-kz+\ell)e^{\lambda_c z}
          +O(e^{(\lambda_c+\varepsilon)z}),&c=c^*.
    \end{cases}
\end{equation*}
Here $\lambda_c+\varepsilon<2\eta$ and, for $c<c^*$, it is also
smaller than the larger characteristic root. Positivity gives
$k\ge0$. Harnack's inequality transfers these upper bounds to $U$.
The same scalar comparison transfers them to $W$, after decreasing
$\varepsilon$ if needed. In the double-root case the operator
applied to $(-z)e^{\lambda_c z}$ is bounded below by a positive
multiple of $|z|e^{\lambda_c z}$ far to the left. In particular,
if $k=0$, then $U+W=O(e^{(\lambda_c+\varepsilon)z})$ for $c<c^*$
and $U+W=O(e^{\lambda_c z})$ for $c=c^*$.

We show that $k>0$ using the two weights in \eqref{eq:weighted-residuals}.
On $z\le0$ take
\begin{equation*}
    B(z)=
    \begin{cases}
       m e^{\lambda_c z},&c<c^*,\\
       (m-z)e^{\lambda_c z},&c=c^*.
    \end{cases}
\end{equation*}

Choose $m>2/\lambda_c$ large enough that
$m\min_{t\in[0,T]}\min\{\phi(t),\psi(t)\}>1$.
Then $d_1B''+cB'+\kappa B=0$, $B'>0$, and $B''\ge0$ on $z\le0$.
Truncate $B(\phi,\psi)$ componentwise at $1$ there and extend it
by $(1,1)$ on $z\ge0$. Denote the resulting pair by $S$.
By \eqref{phsi}, \eqref{eq:weighted-residuals}, and the truncation
argument in the existence proof, $S$ is a nondecreasing supersolution.

Suppose $k=0$. For each $L>0$ the preceding bounds give some
$\sigma<0$ with $(U,W)(t,\sigma)\ll S(t,\sigma-L)$ for all $t$.
For $c<c^*$ this follows from the faster exponential decay of
$U+W$. At $c=c^*$ it follows from the factor $m+L-z$, which tends
to infinity as $z\to-\infty$ for fixed $L$.
We claim that $(U,W)(t,z)\le S(t,z-L)$ for $z\ge\sigma$.
To see this, compare first with $S(t,z-L+s)$ for large $s\ge0$,
when the latter equals $(1,1)$ on the half-line, and decrease $s$
to the least admissible shift. The order is strict at $\sigma$,
and the shifted supersolution equals $(1,1)$ beyond a common finite
right boundary. Thus a positive least shift would give an interior
contact by compactness and continuity. At a contact the touching
component of $S$ is strictly below $1$ and hence smooth.
Cooperativity makes its nonnegative difference from the wave a
scalar parabolic supersolution with bounded zeroth-order coefficient.
At a contact with smallest spatial coordinate, the strong minimum
principle therefore gives equality also at nearby points to its left,
a contradiction. This proves the claim even when the two components
reach $1$ at different locations.
Evaluating at $z=0$ and letting $L\to\infty$ gives $U(0,0)=0$.
Thus $k>0$.

Finally, for any $z_j\to-\infty$, translate the profile by $z_j$
and divide by $|z_j|^\iota e^{\lambda_c z_j}$. Interior
parabolic estimates give a subsequential limit
$(\widetilde U,\widetilde W)(t,s)$, locally together with its
first spatial derivatives. It solves the system linearized at
$(0,0)$, is bounded componentwise by $C e^{\lambda_c s}$, and the
period mean of $\widetilde U/\phi$ is $k e^{\lambda_c s}$.
The bounded function $e^{-\lambda_c s}\widetilde U/\phi$ solves
the heat equation with constant drift $2d_1\lambda_c+c$.
The heat-kernel gradient estimate over a time interval of length
$nT$ bounds its spatial derivative by $C(nT)^{-1/2}$.
Letting $n\to\infty$ and using the period mean gives
$\widetilde U=k e^{\lambda_c s}\phi$.
By \eqref{eq:uni-chi}, the bounded difference
$e^{-\lambda_c s}\widetilde W-k\chi_c$ solves a heat equation
with constant drift and zeroth-order coefficient
$d_2\lambda_c^2+c\lambda_c-bu^0w^0/\Theta\le-\kappa$.
Comparison over $nT$ bounds its norm by $C e^{-\kappa nT}$, so it
vanishes. Every subsequential limit is thus the same.
Evaluation at $s=0$ proves both limits in \eqref{eq:uni-tail}.
\end{proof}

\begin{lemma}[Comparison at the positive end]\label{lem:uni-right}
There exists $\delta>0$ such that, if two bounded entire solutions
of the profile equations take values in $[1-\delta,1]^2$ on
$z\ge R$ and are ordered at $z=R$ for all $t$, then they are
ordered on the whole right half-line.
\end{lemma}

\begin{proof}
For the function $q$ used in the existence proof, the kinetic
equations give
\begin{equation*}
    \left(q-\frac{\Theta}{u^0}\right)'
    +(r+g-\lambda m_0\theta_{[h,g]})
       \left(q-\frac{\Theta}{u^0}\right)
    =(b-\mu a_0)\Theta+\lambda m_0\frac{\Theta^2}{u^0}>0.
\end{equation*}

The coefficient on the left has positive mean
$\kappa+g_{\mathrm{avg}}$. Hence the periodic solution satisfies
$\Theta/u^0<q$. Together with \eqref{phsi}, this gives
$\lambda m_0\Theta<\mu a_0u^0$. The reaction Jacobian at $(1,1)$
therefore has the uniformly negative row sums
\begin{equation}\label{eq:mono-right-row-sums}
    -\mu a_0u^0+\lambda m_0\Theta<0,\;
    -bu^0<0.
\end{equation}

By continuity, for some $\delta,\gamma>0$ the Jacobian is cooperative
and its row sums are at most $-\gamma$ throughout $[1-\delta,1]^2$.
The difference of the two solutions satisfies a linear system whose
matrix is the average of these Jacobians along the segment joining
their values. For any initial time $\tau$, the vector
$-C e^{-\gamma(t-\tau)}(1,1)$ is a subsolution of this system.
Choose $C$ larger than the uniform bound on the difference.
Comparison on $z\ge R$ and passage to the limit $\tau\to-\infty$
give the asserted order.
\end{proof}

\begin{theorem}[Uniqueness up to spatial translation]\label{cor:uni-model}
For each $c\le c^*$, the periodic front of
Theorem~\ref{thm:monostable-front-existence} is unique up to
translation among fronts with the same ordered end states whose
normalized profiles take values in $[0,1]^2$. Every such front
satisfies $X_z>0$ and $Y_z<0$.
\end{theorem}

\begin{proof}
Let $V_1,V_2$ be any two normalized profiles of speed $c$, and let
$k_1,k_2$ be their coefficients in \eqref{eq:uni-tail}.
Writing $s_0=\lambda_c^{-1}\log(k_2/k_1)$, we have, for $i=1,2$,
\begin{equation*}
    \frac{(V_1)_i(t,z+s)}{(V_2)_i(t,z)}
    \longrightarrow e^{\lambda_c(s-s_0)}
    \;\text{as }z\to-\infty
\end{equation*}
uniformly in $t$ for each fixed $s$. This includes $c=c^*$,
since $|z+s|/|z|\to1$.

Fix $s_1>s_0$. We first obtain strict order on a common left
half-line for every $s\ge s_1$. By \eqref{eq:uni-tail}, both
components of $V_1$ are increasing on $z\le L_0$ for some $L_0$.
On $z\ge L_0$, they have a strictly positive lower bound by
periodicity, positivity, and the uniform right limit. Choose $L$
so far to the left that on $z\le L$ both components of $V_2$ are
below this bound and $V_1(t,z+s_1)\gg V_2(t,z)$. If
$z+s\le L_0$, monotonicity on the left gives the strict order
at shift $s$. If $z+s>L_0$, the lower bound gives it.

Choose $R>L$ so that $V_2(t,z)$ and $V_1(t,z+s)$ lie in the
neighborhood of Lemma~\ref{lem:uni-right} for all $z\ge R$,
$s\ge s_1$. Thus global order at any such shift is equivalent
to order on the compact strip $[0,T]\times[L,R]$.
It holds for all sufficiently large shifts by the uniform right
limit of $V_1$. The set of ordered shifts is closed in
$[s_1,\infty)$. At any ordered shift, the strict inequality on the
left and the strong minimum principle for each component of the
cooperative difference system give strict inequality on the strip.
The positive minimum gap there persists under small changes of
shift. Thus the set is relatively open as well. Connectedness gives
$V_1(t,z+s_1)\ge V_2(t,z)$ everywhere. Letting $s_1\downarrow s_0$
gives this inequality at $s_0$. Interchanging the profiles gives
the reverse inequality, since the corresponding shift is $-s_0$.
Hence $V_1(t,z+s_0)=V_2(t,z)$.

Every profile is therefore a translate of the strictly increasing
normalized profile constructed in
Theorem~\ref{thm:monostable-front-existence}. Returning to the
original variables by \eqref{111} gives the result.
\end{proof}

\subsubsection{Convergence to a prescribed translate}

\begin{theorem}[Uniform convergence to the translate selected by the left tail]
\label{thm:monostable-stability}
Under the hypotheses of Theorem~\ref{thm:monostable-front-existence},
assume in addition that $d_2$ is constant and fix $c<c^*$.
Let $(X,Y)$ be the profile of the front of speed $c$ constructed in
that theorem, or any spatial translate of this profile.
Let $(u,w)$ solve \eqref{1-1} with bounded continuous initial data
satisfying
\begin{equation*}
  0\le u_{\mathrm{in}}(x)\le u^0(0),\;
  w^0(0)\le w_{\mathrm{in}}(x)\le\theta_{[h,g]}(0)
  \;\text{for all }x\in\R.
\end{equation*}
Suppose that, for some $z_0\in\R$,
\begin{equation*}
  |u_{\mathrm{in}}(x)-X(0,x+z_0)|
  +|w_{\mathrm{in}}(x)-Y(0,x+z_0)|
  =o(e^{\lambda_c x})
  \;\text{as }x\to-\infty,
\end{equation*}
and that
\begin{equation*}
  \liminf_{x\to+\infty}u_{\mathrm{in}}(x)>0,\;
  \limsup_{x\to+\infty}w_{\mathrm{in}}(x)<\theta_{[h,g]}(0).
\end{equation*}
Then
\begin{equation*}
  \lim_{t\to\infty}\sup_{x\in\R}
  \bigl(|u(t,x)-X(t,x-ct+z_0)|
       +|w(t,x)-Y(t,x-ct+z_0)|\bigr)=0.
\end{equation*}
The limiting shift is unique and is given by
\begin{equation*}
  z_0=\frac{1}{\lambda_c}\log\frac{k}{K},\;
  k=\lim_{x\to-\infty}
    \frac{e^{-\lambda_c x}u_{\mathrm{in}}(x)}{u^0(0)\phi(0)},\;
  K=\lim_{x\to-\infty}
    \frac{e^{-\lambda_c x}X(0,x)}{u^0(0)\phi(0)}.
\end{equation*}
\end{theorem}

\begin{proof}
Write $\boldsymbol U=(U,W)^{\mathsf T}$ for the normalized profile
in \eqref{111} and set $e_c(t)=(\phi(t),\chi_c(t))^{\mathsf T}$.
By \eqref{eq:uni-tail}, as $z\to-\infty$, $e^{-\lambda_c z}\boldsymbol U(t,z)\longrightarrow K e_c(t)$ uniformly for $t\in[0,T]$,
with $K>0$. A translation by $z_0$ multiplies this coefficient by
$e^{\lambda_c z_0}$. The left-tail condition at $t=0$ therefore
gives $k=Ke^{\lambda_c z_0}>0$ and the stated formula for $z_0$.

Normalize $(u,w)$ by \eqref{111} and express the resulting solution
$v(t,z)$ in the coordinate $z=x-ct+z_0$. Then $v$ satisfies the
evolution equations in \eqref{xbj6}, takes values in $[0,1]^2$, and
satisfies $v(0,z)-\boldsymbol U(0,z)=o(e^{\lambda_c z})$ as
$z\to-\infty$.

\emph{Preservation of the left tail.}
A spatial translate of the truncated supersolution constructed in
the proof of Theorem~\ref{thm:monostable-front-existence} dominates
$v(0,\cdot)$ by the left-tail condition and the bound
$v(0,\cdot)\le\mathbf 1$. Hence, for some $C>0$ and all $t\ge0$,
\begin{equation*}
  v(t,z)\le
  \min\bigl\{\mathbf 1,\;
    Ce^{\lambda_c z}(\phi(t),\psi(t))^{\mathsf T}\bigr\},
\end{equation*}
where the minimum is componentwise. Let $H=v-\boldsymbol U$, write
$F=(F_1,F_2)^{\mathsf T}$ for the reaction vector in \eqref{xbj6},
and set
\begin{equation*}
  A(t,z)=\int_0^1 D_vF\bigl(t,\boldsymbol U(t,z)+sH(t,z)\bigr)\;ds,\;
  D=\operatorname{diag}(d_1,d_2).
\end{equation*}

Then $\mathcal L H=0$, where
$\mathcal L H=H_t-DH_{zz}-cH_z-AH$. The off-diagonal entries of $A$
are nonnegative. Since the reactions are quadratic, the preceding
bound and \eqref{eq:uni-tail} give
\begin{equation*}
  A(t,z)=D_vF(t,\mathbf 0)+O(e^{\lambda_c z})
  \;\text{as }z\to-\infty,
\end{equation*}
uniformly for $t\ge0$.

For $s>0$ write $p_s(t,z)=e^{sz}e_c(t)$. By \eqref{ME} and
\eqref{eq:uni-chi}, $p_{\lambda_c}$ solves the system linearized
at $\mathbf 0$, so $\mathcal Lp_{\lambda_c}=O(e^{2\lambda_c z})$.
Since $c<c^*$, we have $2d_1\lambda_c+c<0$. Choose
$\lambda_c<a<2\lambda_c$ such that $d_1(a+\lambda_c)+c<0$. Then
\begin{equation*}
  \frac{(\mathcal Lp_a)_i}{(p_a)_i}
  =-(a-\lambda_c)\bigl(d_i(a+\lambda_c)+c\bigr)
    +O(e^{\lambda_c z}),\; i=1,2.
\end{equation*}

As $d_i\le d_1$, both ratios are bounded below by a positive constant
on some half-line $z\le L$, uniformly in $t$. For each $\eta>0$,
the function $\eta p_{\lambda_c}+C_\eta p_a$ is consequently a
supersolution there for all sufficiently large $C_\eta$, since
$a<2\lambda_c$. The initial matching gives domination of $\pm H(0,z)$
by $\eta p_{\lambda_c}(0,z)$ sufficiently far to the left.
Increasing $C_\eta$ gives domination on the rest of the initial
half-line and at $z=L$ for all $t\ge0$. Comparison, followed by
division by $e^{\lambda_c z}$ and passage first to $z\to-\infty$
and then to $\eta\downarrow0$, yields
\begin{equation}\label{eq:stability-left-tail}
  \lim_{z\to-\infty}\sup_{t\ge0}
  e^{-\lambda_c z}|v(t,z)-\boldsymbol U(t,z)|=0.
\end{equation}

\emph{Convergence at the right end.}
For $0\le s\le1$, the reactions satisfy
\begin{equation*}
  F(t,s\mathbf 1)=s(1-s)
  \begin{pmatrix}
    \mu a_0u^0-\lambda m_0\Theta\\
    bu^0
  \end{pmatrix}
  \ge\gamma s(1-s)\mathbf 1
\end{equation*}
for some $\gamma>0$, by \eqref{eq:mono-right-row-sums}.
By \eqref{eq:uni-tail} and \eqref{eq:stability-left-tail}, we may
choose $L$ sufficiently negative that $\inf_{t\ge0}\min_i v_i(t,L)>0$.
The right-tail hypothesis gives a positive lower bound for both
components of $v(0,\cdot)$ on a right half-line. On $[0,1]^2$ we have
$F_i(t,v)\ge-Cv_i$. Comparison with the scalar heat equations with
drift $c$ and decay rate $C$ therefore gives
$\inf_{z\ge L}\min_i v_i(T,z)>0$. Indeed, the heat evolution of the
indicator of a right half-line is positive and increasing in $z$ at
time $T$. Choose $0<m<1$ below both lower bounds. The constant
$m\mathbf 1$ is a subsolution, so $v(t,z)\ge m\mathbf 1$ for $t\ge T$
and $z\ge L$.

Given sequences $t_j\to+\infty$ and $z_j\to+\infty$, pass to a
subsequence along which $t_j$ converges modulo $T$. Parabolic interior
estimates give a locally uniform limit of $v(t+t_j,z+z_j)$.
This entire solution of the time-shifted system lies between
$m\mathbf 1$ and $\mathbf 1$. For each $S>0$, compare it from
time $-S$ with $s(t)\mathbf 1$, where $s'=\gamma s(1-s)$ and
$s(-S)=m$. Letting $S\to\infty$ shows that the limit at $(0,0)$
equals $\mathbf 1$. Thus
\begin{equation}\label{eq:stability-right-end}
  v(t,z)\longrightarrow\mathbf 1
  \;\text{as both }t\to+\infty\text{ and }z\to+\infty.
\end{equation}

\emph{Identification of the limiting profile.}
Let $P_c$ be the period map in the moving frame and let $\Omega$
consist of the locally uniform limits of $v(n_jT,\cdot)$ with
$n_j\to\infty$. Parabolic compactness and continuity of $P_c$ give
$\Omega\ne\varnothing$ and $P_c\Omega=\Omega$. For the latter
equality, advancing a convergent subsequence by one period gives
$P_c\Omega\subseteq\Omega$, and extracting a subsequence one period
earlier gives the reverse inclusion.

Let $\underline v$ and $\overline v$ be the pointwise componentwise
infimum and supremum of $\Omega$. Local equicontinuity gives their
continuity. By \eqref{eq:stability-left-tail} and
\eqref{eq:stability-right-end}, both agree with
$\boldsymbol U(0,\cdot)$ up to $o(e^{\lambda_c z})$ at $-\infty$
and tend to $\mathbf 1$ at $+\infty$.
Order preservation and $P_c\Omega=\Omega$ imply $P_c\underline v\le\underline v,\;
  P_c\overline v\ge\overline v$.  
The two sequences of iterates are monotone and bounded in $[0,1]^2$.
By parabolic compactness and continuity, they converge locally
uniformly to fixed points $v_-^*$ and $v_+^*$ of $P_c$, respectively.

The evolutions from $\underline v$ and $\overline v$ satisfy the same
initial tail conditions as $v$. Hence the estimates
\eqref{eq:stability-left-tail} and \eqref{eq:stability-right-end}
apply to both evolutions. Passing to the limit along their period
iterates and using continuous dependence over $[0,T]$, we obtain
periodic profiles through $v_-^*$ and $v_+^*$ with the prescribed
end states and left-tail coefficient $K$. By
Theorem~\ref{cor:uni-model}, both are spatial translates of
$\boldsymbol U$. A shift by $\sigma$ changes $K$ to
$Ke^{\lambda_c\sigma}$, so both shifts are zero.

Finally, for any $V\in\Omega$ and $n\ge1$, the equality
$P_c\Omega=\Omega$ gives $W_n\in\Omega$ such that $P_c^nW_n=V$.
Applying $P_c^n$ to $\underline v\le W_n\le\overline v$ gives $P_c^n\underline v\le V\le P_c^n\overline v$.
Letting $n\to\infty$ yields $V=\boldsymbol U(0,\cdot)$. Thus
$v(nT,\cdot)\to\boldsymbol U(0,\cdot)$ locally uniformly.
By periodicity and continuous dependence over one period,
$v(t,\cdot)-\boldsymbol U(t,\cdot)\to0$ locally uniformly as
$t\to\infty$. The two tail estimates and the uniform end limits
of $\boldsymbol U$ give uniform convergence on $\R$.
Returning to the original variables proves the asserted limit.
If two shifts gave this limit, evaluation at $t=nT$ and $x=cnT$
would give equal values of $X(0,\cdot)$ at those shifts.
Strict monotonicity of $X(0,\cdot)$ gives their equality.

\emph{Dependence of the limiting shift on the left tail.}
Fix $s\ne0$ and write $\boldsymbol U_s(t,z)=\boldsymbol U(t,z+s)$.
For $R>0$, choose a continuous function $0\le\rho_R\le1$ equal to
$1$ on $(-\infty,-R-1]$ and to $0$ on $[-R,\infty)$. The normalized
initial data
\begin{equation*}
  v_{0,R}(z)=\rho_R(z)\boldsymbol U_s(0,z)
             +(1-\rho_R(z))\boldsymbol U(0,z)
\end{equation*}
satisfy $\|v_{0,R}-\boldsymbol U(0,\cdot)\|_C\to0$ as $R\to\infty$,
since both profiles tend to $\mathbf 0$ at $-\infty$. For each $R$,
the data agree with $\boldsymbol U_s$ on the left and with
$\boldsymbol U$ on the right. Theorem~\ref{thm:monostable-stability}
therefore gives, in the frame $z=x-ct$,
\begin{equation*}
  \lim_{n\to\infty}\|v_R(nT,\cdot)-\boldsymbol U(0,\cdot)\|_C
  =\|\boldsymbol U_s(0,\cdot)-\boldsymbol U(0,\cdot)\|_C>0,
\end{equation*}
where $v_R$ is the solution with initial value $v_{0,R}$.
Thus, when the left-tail coefficient is allowed to vary, a fixed
translate is Lyapunov unstable in the uniform norm.
\end{proof}
	\subsection{The bistable case}		

\subsubsection{Existence of a bistable front}

Throughout the bistable case, assume that $b(t)>\mu a_0(t)$,
$0<\mu<\mu_0$ and $\lambda_0<\lambda<\lambda_*$.
The diffusivities $d_1(t),d_2(t)$ are positive and $T$-periodic.
By Theorem~\ref{thmUni} and Lemma~\ref{le3.6}, the states
$(0,\theta_{[h,g]})$ and $(u_2,w_2)$ are locally exponentially
stable, and $(u_1,w_1)$ is a hyperbolic saddle between them in
the competitive order.

Set $\Theta_2=\theta_{[h,g]}-w_2$ and normalize a state $(u,w)$
as $(u/u_2,(\theta_{[h,g]}-w)/\Theta_2)$. The two stable states
become $\mathbf0$ and $\mathbf1$, and the intermediate state becomes
\begin{equation*}
    \alpha(t)=\left(\frac{u_1(t)}{u_2(t)},
       \frac{\theta_{[h,g]}(t)-w_1(t)}{\Theta_2(t)}\right)^{\mathsf T}.
\end{equation*}

With $D(t)=\operatorname{diag}(d_1(t),d_2(t))$, the normalized
evolution and profile equations are, respectively,
\begin{equation}\label{xbj202}
    v_t=D(t)v_{xx}+F(t,v),
\end{equation}
\begin{equation}\label{xbj600}
    \boldsymbol U_t=D(t)\boldsymbol U_{zz}+c\boldsymbol U_z
                        +F(t,\boldsymbol U),
\end{equation}
where the two components of $F$ are
\begin{equation*}
\begin{aligned}
 F_1(t,U,W)&=U\bigl[\mu a_0u_2(1-U)-\lambda m_0\Theta_2(1-W)\bigr],\\
 F_2(t,U,W)&=bu_2\left(\frac{\theta_{[h,g]}}{\Theta_2}U
                    -UW-\frac{w_2}{\Theta_2}W\right).
\end{aligned}
\end{equation*}

\begin{theorem}[Existence of a bistable front]\label{thm:bistable-existence}
For some $c\in\R$, system~\eqref{1-1} admits a front with
$T$-periodic profile $(X,Y)$ connecting $(0,\theta_{[h,g]})$
at $-\infty$ to $(u_2,w_2)$ at $+\infty$, uniformly in $t$.
Moreover, $X_z>0$ and $Y_z<0$ on $\R^2$.
\end{theorem}

\begin{proof}
We apply \cite[Theorem~3.3]{FZ}, following the verification for
periodic cooperative systems in \cite[Section~6.1]{FZ}.
On $[0,1]^2$ the off-diagonal derivatives satisfy
\begin{equation*}
    \partial_W F_1=\lambda m_0\Theta_2 U\ge0,\;
    \partial_U F_2=bu_2(\theta_{[h,g]}/\Theta_2-W)>0.
\end{equation*}

Comparison with the two constant solutions makes $C_{\mathbf1}$
invariant. The solution maps $Q_t$ of \eqref{xbj202} form a
$T$-periodic semiflow. Its period map $Q_T$ preserves order and
commutes with spatial translations and reflection. Continuous
dependence gives its continuity in the compact-open topology, and
parabolic interior estimates give relative compactness of its image.
Its only spatially constant fixed points are
$\mathbf0,\alpha(0),\mathbf1$.

Let $J_-(t)=D_vF(t,\mathbf0)$ and $J_+(t)=D_vF(t,\mathbf1)$.
The periodic normalization preserves the Floquet multipliers.
Thus the evolution matrices $\Phi_\pm(t,s)$ of $y'=J_\pm(t)y$
are nonnegative and decay exponentially as $t-s\to+\infty$,
uniformly in $s$. The vectors
\begin{equation}\label{eq:bistable-end-weights}
    p^\pm(t)=\int_{-\infty}^t\Phi_\pm(t,s)\mathbf1\;ds,\;
    (p^\pm)'-J_\pm p^\pm=\mathbf1
\end{equation}
are strictly positive and $T$-periodic. For small $\delta>0$,
$\delta p^-(t)$ and $\mathbf1-\delta p^+(t)$ are a strict
supersolution and a strict subsolution of the kinetic equations,
respectively, by Taylor expansion. Comparison over one period gives
the one-sided strong stability required at both endpoints.
There is only one intermediate fixed point.

It remains to check counter-propagation. For the displacements
$y=\pm(v-\alpha(t))$, the reaction terms are
$G_\pm(t,y)=\pm[F(t,\alpha(t)\pm y)-F(t,\alpha(t))]$.
Both have Jacobian $J(t)=D_vF(t,\alpha(t))$ at zero.
The two off-diagonal entries of $J(t)$ are strictly positive,
and the saddle has a Floquet multiplier greater than one.
The principal Floquet exponent $\gamma$ is therefore positive
and there is a positive periodic vector $\varphi$ satisfying
$\varphi'=J\varphi-\gamma\varphi$. Taylor expansion along this vector gives
\begin{equation*}
    G_\pm(t,s\varphi(t))\ge s\bigl(J(t)\varphi(t)-(\gamma/2)\varphi(t)\bigr)
    \;\text{for all }t\text{ and all sufficiently small }s\ge0.
\end{equation*}

Choose $k>0$ with $2k^2\max_{i,t}d_i(t)<\gamma/2$. Let $H(x)$
equal $0$ for $x\le0$, $\sin^2(kx)$ for $0<x<\pi/(2k)$, and
$1$ thereafter. On the transition interval,
\begin{equation*}
    d_i(t)H''+(\gamma/2)H
      =2d_i(t)k^2\cos^2(kx)
        +\bigl(\gamma/2-2d_i(t)k^2\bigr)\sin^2(kx)
\end{equation*}
has a uniform positive lower bound. Hence some $\nu>0$ gives
$d_i(t)H''-\nu H'+(\gamma/2)H\ge0$ on the whole line in the
distributional sense, since $H'$ is continuous. It follows that
$\delta\varphi(t)H(x+\nu t)$ is a subsolution for both displaced
equations when $\delta>0$ is small.

Let $P$ be either displaced period map. Its derivative on constant
states satisfies $DP(0)\varphi(0)=e^{\gamma T}\varphi(0)$.
For small $\delta>0$ the iterates of $\delta\varphi(0)$ therefore
increase to the only nonzero constant fixed point, the upper
endpoint of the displaced interval. For $f(x)=\delta\varphi(0)H(x)$
and integers $n>m\ge1$,
comparison and translation invariance give $P^n f(x)\ge (P^m f)(x+(n-m)\nu T)$.
For fixed $m$, $(P^m f)(+\infty)=P^m[\delta\varphi(0)]$ by compact-open
continuity. The argument on the right tends to $+\infty$ uniformly
for $x\ge-sn$ whenever $0<s<\nu T$. Letting first $n$ and then
$m$ tend to infinity gives convergence to the positive endpoint
on that half-line. The step data defining the two spreading speeds
in \cite{FZ} dominate a translate of $f$ after decreasing $\delta$
and reflecting the lower displaced system. Thus, $c_-^*(\alpha(0),\mathbf1)\ge\nu T,\;
    c_+^*(\mathbf0,\alpha(0))\ge\nu T$.
These are displacements per period. Their sum is positive.

The cited theorem now gives a nondecreasing periodic profile
$\boldsymbol U=(U,W)^{\mathsf T}$ of \eqref{xbj600} with uniform
end limits $\mathbf0,\mathbf1$. Its spatial derivative solves a
cooperative linear system. If either component vanished somewhere,
the scalar strong minimum principle would make that component
identically zero at an earlier time, although its integral over
$\R$ equals one by the end conditions. Thus $U_z,W_z>0$. The original profile is
$(X,Y)=(u_2U,\theta_{[h,g]}-\Theta_2 W)$, as asserted.
\end{proof}

\subsubsection{Stability and uniqueness of the bistable front}

\begin{theorem}[Stability and uniqueness]\label{thm:bistable-stability}
The front of Theorem~\ref{thm:bistable-existence} is Lyapunov stable
in the uniform norm in its moving frame, relative to the rectangle
$[0,u_2(t)]\times[w_2(t),\theta_{[h,g]}(t)]$.
There exists $\varepsilon>0$ such that the following holds.
Let $(u,w)$ solve \eqref{1-1} with bounded continuous initial data
in this rectangle at $t=0$, and let $v_0$ be their normalization.
If, componentwise,
\begin{equation*}
    \limsup_{x\to-\infty}v_0(x)\ll\varepsilon\mathbf1,\;
    \liminf_{x\to+\infty}v_0(x)\gg(1-\varepsilon)\mathbf1,
\end{equation*}
then for some $s\in\R$,
\begin{equation*}
\lim_{t\to\infty}\sup_{x\in\R}
    \bigl(|u(t,x)-X(t,x-ct+s)|+|w(t,x)-Y(t,x-ct+s)|\bigr)=0.
\end{equation*}
Every $T$-periodic front in this rectangle with the same ordered
end states has speed $c$ and is a spatial translate of $(X,Y)$.
\end{theorem}

\begin{proof}
We work in the moving frame and use the comparison argument of
\cite{BW}. Let $v(t,z)=Q_t[v_0](z+ct)$, and write
$\boldsymbol U_s(t,z)=\boldsymbol U(t,z+s)$.
Choose a smooth cutoff $0\le\chi\le1$ equal to zero for $z\le-1$
and to one for $z\ge1$. Using \eqref{eq:bistable-end-weights}, set
\begin{equation*}
    p(t,z)=(1-\chi(z))p^-(t)+\chi(z)p^+(t).
\end{equation*}
Its components have a common positive lower bound.

\emph{Comparison with shifted profiles.}
For sufficiently small $\beta>0$, the vector
\begin{equation*}
   p_t-D(t)p_{zz}-cp_z-D_vF(t,\boldsymbol U)p-\beta p
\end{equation*}
is at least $\mathbf1/2$ outside a bounded interval, by
\eqref{eq:bistable-end-weights} and the uniform end limits.
On the remaining compact strip each component of $\boldsymbol U_z$
has a positive minimum over one period. Choose $\sigma>0$ so that
adding $\sigma\beta\boldsymbol U_z$ gives a lower bound of
$\mathbf1/2$ everywhere. For arbitrary $\xi_\pm\in\R$, put
\begin{equation*}
    q(t)=\delta e^{-\beta t},\;
    z_\pm=z+\xi_\pm\pm\sigma(\delta-q(t)),\;
    w^\pm(t,z)=\boldsymbol U(t,z_\pm)\pm q(t)p(t,z_\pm).
\end{equation*}

Substituting into \eqref{xbj600} and Taylor expansion give
\begin{equation*}
   \pm\bigl[w^\pm_t-D(t)w^\pm_{zz}-cw^\pm_z-F(t,w^\pm)\bigr]
       \ge (q/2-Cq^2)\mathbf1.
\end{equation*}

The remainder is uniform since $p,p_z$ are bounded and $F$ is
quadratic with bounded coefficients. Thus $w^+$ and $w^-$ are
upper and lower solutions for $0<\delta\le\delta_0$ sufficiently small.
They can be compared with $v$ even where they leave the square.
Indeed, for either barrier $y$, split $F_1(t,y)-F_1(t,v)$ at
$(v_1,y_2)$ and $F_2(t,y)-F_2(t,v)$ at $(y_1,v_2)$.
The off-diagonal coefficients are then
$\lambda m_0\Theta_2 v_1\ge0$ and
$bu_2(\theta_{[h,g]}/\Theta_2-v_2)>0$.

Taking $\xi_\pm=s$ brackets every datum sufficiently close to
$\boldsymbol U_s(0,\cdot)$. Boundedness of $p$ and
$\boldsymbol U_z$ gives a uniform error at most $C\delta$ for all
$t\ge0$. This proves Lyapunov stability of every translate.
Next fix $0<\delta\le\delta_0$ and choose $\varepsilon>0$ with
$2\varepsilon<\delta\inf_{i,t,z}p_i(t,z)$. The tail conditions
allow $\xi_-$ sufficiently negative and $\xi_+$ sufficiently
positive to give $w^-(0,\cdot)\le v_0\le w^+(0,\cdot)$.
Indeed, on the left $v_0\le\varepsilon\mathbf1$ and on the
right $v_0\ge(1-\varepsilon)\mathbf1$, while on the intervening
interval $\boldsymbol U_{\xi_-}$ approaches $\mathbf0$ and
$\boldsymbol U_{\xi_+}$ approaches $\mathbf1$ as the shifts are enlarged in magnitude.
Comparison therefore gives some $a>0$ such that
\begin{equation}\label{eq:bistable-trapping}
    \boldsymbol U_{-a}(t,z)-Cq(t)\mathbf1
       \le v(t,z)\le\boldsymbol U_a(t,z)+Cq(t)\mathbf1.
\end{equation}

\emph{Convergence to one translate.}
Let $\Omega$ consist of the locally uniform limits of
$v(t+n_jT,z)$ for $n_j\to\infty$. Parabolic compactness makes
$\Omega$ a nonempty compact family of entire solutions, invariant
under time translations by integer multiples of $T$. By
\eqref{eq:bistable-trapping}, every $V\in\Omega$ lies between
$\boldsymbol U_{-a}$ and $\boldsymbol U_a$. In particular all these
solutions and all shifts $|s|\le a$ approach their end states uniformly.

On either spatial tail, an order between two such entire solutions
at the finite boundary persists throughout the half-line. Indeed,
the averaged reaction Jacobian $A(t,z)$ of their difference is
cooperative and satisfies $(p^\pm)'-A p^\pm\ge\mathbf1/2$
sufficiently far out on the corresponding tail. For small $\rho>0$,
$-C e^{-\rho(t-\tau)}p^\pm(t)$ is a subsolution of the difference
equation. Comparison from time $\tau$ and then $\tau\to-\infty$
give the asserted order. Both finite boundaries can be chosen
uniformly for this family.

Let $s_*$ be the largest $s\in[-a,a]$ such that
$\boldsymbol U_s\le V$ for all $V\in\Omega$.
If $s_*=a$, every limit equals $\boldsymbol U_a$. Otherwise,
some $V\in\Omega$ must touch $\boldsymbol U_{s_*}$ on the closed
strip between the two finite boundaries. Indeed, in the absence of
contact the gap there has a positive minimum in both components,
by compactness of $\Omega$ and reduction of time modulo $T$.
A small increase of $s_*$ would preserve order on the strip and
hence on both tails, contradicting maximality. At contact the
strong comparison principle gives equality at all earlier times.
Indeed, the off-diagonal derivatives along the segment between the solutions
are positive because $V_1\ge U(t,z+s_*)>0$. Forward uniqueness
then gives $V=\boldsymbol U_{s_*}$ everywhere.

Thus along some sequence $n_j\to\infty$, $v(n_jT,\cdot)$ converges
to $\boldsymbol U_{s_*}(0,\cdot)$ locally uniformly. The bounds in
\eqref{eq:bistable-trapping} give convergence in $\|\cdot\|_C$.
Lyapunov stability of this translate and time periodicity give
convergence for all $t\to\infty$. The normalization and its inverse
have uniformly bounded linear parts, so both stability conclusions
hold in the original variables.

Finally, apply attraction to another normalized front
$\widetilde{\boldsymbol U}$ of speed $\tilde c$ with the stated ends.
For some $s$, evaluation at $t=nT$ gives $\bigl\|\widetilde{\boldsymbol U}
       (0,\cdot+(c-\tilde c)nT)-\boldsymbol U_s(0,\cdot)\bigr\|_C
       \longrightarrow0$.
If $\tilde c\ne c$, the first profile at $z=0$ tends to an endpoint,
whereas $\mathbf0\ll\boldsymbol U(0,s)\ll\mathbf1$. Thus $\tilde c=c$.
The profiles then agree up to the same shift at $t=0$, and uniqueness
of the evolution gives the assertion for every $t$.
\end{proof}

\section{Concluding remarks}

The analysis of spatially homogeneous periodic solutions provides the basis for the two front constructions in this paper. It identifies the stable positive end state in each regime and, in the bistable case, the unique intermediate unstable state whose Floquet mode is used to verify the counter-propagation condition.

Li and Wang \cite{LW} studied a population–toxicant system on a bounded domain with spatially heterogeneous, time-periodic toxicant input. For the associated spatially homogeneous system, they identified an explicit mortality interval on which at least two positive periodic solutions coexist. For their choice of kinetic coefficients, our invasion threshold $\lambda_0$ reduces to $m_*=\alpha r/\bar h$, and their condition $\beta r>\alpha$ has a bifurcation interpretation: the positive branch emerging from the toxicant-only state $E_0$ extends toward higher mortality. Under the structural condition $b(t)\geq\mu a_0(t)$, we trace this branch to its turning point. When $0<\mu<\mu_0$, exactly two positive periodic states exist for every $\lambda\in(\lambda_0,\lambda_*)$. The state with the smaller population component is a hyperbolic saddle, and the one with the larger population component is locally exponentially stable. They coalesce at a nondegenerate saddle-node at $\lambda_*$. Thus $\lambda_0$ marks the loss of linear invasibility, while $\lambda_*$ marks the upper limit of persistence of a positive periodic state.

The periodic competition fronts studied by Zhao and Ruan \cite{ZR} and Bao and Wang \cite{BW} connect two semitrivial periodic states. In the present system, the positive toxicant input precludes a population-only state. In both propagation regimes, the front therefore connects $E_0$ to a positive periodic state whose identity is determined by the kinetic bifurcation diagram. In the monostable regime, the unique positive state supplies one end of the front. Under the hypotheses of Theorem \ref{thm:monostable-front-existence}, a comparison estimate for the population and the toxicant deficit shows that the invasion exponent at $E_0$ determines the critical speed. In the bistable regime, the front connects $E_0$ to the stable positive state with the larger population component. The exact multiplicity result leaves a single intermediate periodic state, and its unstable Floquet mode yields positive lower bounds for the two spreading speeds in the counter-propagation condition of Fang and Zhao \cite{FZ}. In this way, the global bifurcation analysis identifies both the states joined by the bistable front and the intermediate state needed to prove its existence.

\end{document}